\documentclass[11pt]{article}

\usepackage[T1]{fontenc}
\usepackage[utf8]{inputenc}
\usepackage{lmodern}
\usepackage[a4paper,margin=28mm]{geometry}
\usepackage{amsmath,amssymb,amsthm,mathtools,bm}
\usepackage{enumitem,booktabs,tabularx,array}
\usepackage{microtype}
\usepackage{xcolor}

\usepackage[numbers,square,sort&compress]{natbib}
\definecolor{surveyblue}{RGB}{25,63,105}
\usepackage[colorlinks=true,linkcolor=surveyblue,citecolor=surveyblue,urlcolor=surveyblue]{hyperref}
\usepackage{aliascnt}
\newtheorem{theorem}{Theorem}[section]
\numberwithin{equation}{section}
\newaliascnt{lemma}{theorem}
\newtheorem{lemma}[lemma]{Lemma}
\aliascntresetthe{lemma}
\newaliascnt{proposition}{theorem}
\newtheorem{proposition}[proposition]{Proposition}
\aliascntresetthe{proposition}
\newaliascnt{corollary}{theorem}
\newtheorem{corollary}[corollary]{Corollary}
\aliascntresetthe{corollary}
\newaliascnt{fact}{theorem}
\newtheorem{fact}[fact]{Fact}
\aliascntresetthe{fact}
\theoremstyle{definition}
\newaliascnt{definition}{theorem}

\aliascntresetthe{definition}
\newaliascnt{example}{theorem}
\newtheorem{example}[example]{Example}
\aliascntresetthe{example}
\newaliascnt{assumption}{theorem}

\aliascntresetthe{assumption}
\theoremstyle{definition}
\newaliascnt{remark}{theorem}
\newtheorem{remark}[remark]{Remark}
\aliascntresetthe{remark}
\usepackage[nameinlink,noabbrev]{cleveref}
\crefname{theorem}{Theorem}{Theorems}
\Crefname{theorem}{Theorem}{Theorems}
\crefname{enumi}{assumption}{assumptions}
\Crefname{enumi}{Assumption}{Assumptions}
\crefname{fact}{fact}{facts}
\Crefname{fact}{Fact}{Facts}
\crefname{assumption}{assumption}{assumptions}
\Crefname{assumption}{Assumption}{Assumptions}
\usepackage{subfiles}
\DeclarePairedDelimiterXPP\pk[1]{\mathbb{P}}\{ \}{}{ #1}
\DeclarePairedDelimiterXPP\E[1]{\mathbb{E}}\{ \}{}{ #1}
\newcommand{\R}{\mathbb R}
\newcommand{\N}{\mathbb N}

\newcommand{\1}{\bm 1}
\newcommand{\0}{\bm 0}
\newcommand{\ind}{\mathbf 1}

\newcommand{\Corr}{\operatorname{Corr}}
\newcommand{\Cov}{\operatorname{Cov}}
\newcommand{\Var}{\operatorname{Var}}
\newcommand{\diag}{\operatorname{diag}}
\newcommand{\Id}{\operatorname{Id}}

\newcommand{\Leb}{\operatorname{Leb}}

\newcommand{\tr}{\operatorname{tr}}

\newcommand{\cH}{\mathcal H}
\newcommand{\cC}{\mathcal C}
\newcommand{\cT}{\mathcal T}
\newcommand{\cD}{\mathcal D}
\newcommand{\cK}{\mathcal K}
\newcommand{\cS}{\mathcal S}

\allowdisplaybreaks[2]
\hypersetup{
  pdftitle={Exact asymptotics for Gaussian extremes: scalar methods and vector extensions},
  pdfauthor={Krzysztof Debicki; Enkelejd Hashorva; Tomasz Rolski},
  pdfsubject={Working survey on scalar and vector Gaussian extremes}
}

\usepackage{graphicx,tikz}
\title{Exact asymptotics for Gaussian extremes:\\scalar methods and vector extensions}
\author{Krzysztof D\k{e}bicki \and Enkelejd Hashorva \and Tomasz Rolski}
\date{\today}
\begin{document}
\maketitle
\begin{abstract}
We review recent developments in the theory of extremes of Gaussian
processes and fields, with emphasis on exact asymptotics for probabilities of simultaneous
high excursions of vector-valued fields on compact sets. Starting from
the scalar double-sum method, we explain the role of the generalised
variance in localising simultaneous excursions and how a quadratic
programme identifies the essential coordinates on which to condition. We derive
exact asymptotics for nonstationary fields whose generalised variance
attains its maximum on a face of a cube, allowing different localisation
and correlation scales in the normal directions and nonadditive local
dependence. The stationary case and the case of a unique maximum at a
corner are included. For processes with an affine trend we derive joint
conditional limits for the first passage time and the maximum excess,
and characterise when their limits are independent.

We also derive two expectation representations for the asymptotic
constants associated with a class of excursion functionals, one based
on simultaneous sojourn times and the other of Dieker--Yakir type.
We show that the estimator of Dieker--Yakir type has strictly smaller
variance whenever the constant is positive.
For the classical Pickands constant $\cH_\alpha$, we establish
$\cH_\alpha^\alpha/\alpha\to e^3/2$ as $\alpha\downarrow0$ and
prove its differentiability at $\alpha=1$ with
$\cH'_1=-\gamma_{\rm E}$, where $\gamma_{\rm E}$ is the
Euler--Mascheroni constant.
\end{abstract}

\tableofcontents
\section{Introduction}\label{sec:1}

The purpose of this survey is to review some recent developments in the
theory of extremes of Gaussian processes and fields, with particular
emphasis on the extension of classical scalar results to the
vector-valued setting. We also present several new results on exact
asymptotics of high excursion probabilities and on the constants
appearing in these asymptotics. Let $X(t), t\in\cK$, be a
centred $\R^d$-valued Gaussian field on a nonempty compact set
$\cK\subset\R^\nu$ and let $b\in\R^d$ have at least one positive
coordinate. We study
\begin{equation}\label{eq:1}
 \pk*{\exists t\in\cK:X(t)>ub},\qquad u\to\infty.
\end{equation}
Throughout, Gaussian processes and fields are assumed to have almost
surely continuous sample paths, and vector inequalities are understood
componentwise. For $d=1$, \eqref{eq:1} is the tail probability of the
supremum of a Gaussian field (after rescaling the threshold). For $d>1$,
we require all coordinates to exceed their respective thresholds at
the same parameter value. Such simultaneous excursions should be distinguished from joint
exceedances of the componentwise suprema, where the thresholds may
be exceeded at different parameter values \cite{ZX2017}.

High excursion probabilities occur in a wide range of applications.
In queueing and storage models they are related to the probability
of a large workload or a buffer overflow \cite{DeR02,HP2004Storage},
and in insurance to the probability of ruin of one or several
risk processes \cite{Deb02,DHJR,BDK,DJN}.
In statistical inference the distribution of the maximum of a
Gaussian or asymptotically Gaussian field is important, for instance,
in the analysis of scan statistics and the evaluation of significance
levels for tests based on a supremum \cite{SY2000,NSY2008,Yakir2013}.
In spatial and environmental applications, one may be interested in
the occurrence of extreme values of several quantities at a common
location or time. It is then natural to consider simultaneous
excursions rather than extremes of the individual components.

In the scalar case two features of the field determine the exact
asymptotics. The first is the behaviour of its variance, which determines
where a high excursion is likely to occur. As recalled in
Section~\ref{sec:2}, if $\sigma_*^2=\max_{t\in\cK}\Var(X(t))>0$, then
\[
 \lim_{u\to\infty}\frac{1}{u^2}
 \ln\pk*{\sup_{t\in\cK}X(t)>u}=-\frac{1}{2\sigma_*^2}.
\]
The second is the local dependence structure, which determines the
scale on which nearby exceedances belong to the same excursion cluster.
To derive the exact asymptotics one needs to take both features
into account.
In the stationary case the essential steps of this analysis are given
by Pickands' double-sum method \cite{Pickands1969,Piterbarg1996}.
The parameter set is partitioned into small blocks, the excursion
probability on one block is evaluated by conditioning, and the
probabilities of joint excursions on distinct blocks are controlled.
When the variance is not constant, one must also localise the
excursions near the set of maximum variance. Comparing the localisation
and correlation scales leads to the three classical regimes for a
process with a unique point of maximum variance
\cite{PiP79,Piterbarg1996,DHL2017RegularVariation}.
We review these arguments in \Cref{sec:2}, including locally stationary
processes, processes with trend and Gaussian fields. For various
extensions of the classical results in the scalar case we refer to
\cite{Husler1990,HP1999,BDHJ18,Piterbarg2024Manifolds,DeP25}.
Related problems include extremes of chi and chi-square processes
\cite{PS2004,KPS2004}. For geometric approaches to extremes of smooth
Gaussian fields and recent results on conjunction probabilities and
excursion clusters, see \cite{AT2007,AW2009,Cheng2024Variance,Pham2023,CHS2026}.

In the vector-valued case the role of the scalar variance is played by
the generalised variance, which takes into account both the thresholds
and the covariance structure of the field. Suppose that the covariance
matrix $\Sigma(t)=\Cov(X(t))$ is positive definite for every $t\in\cK$.
The generalised variance is $1/q(t)$, where
\[
 q(t)=\min_{x\ge b}x^\top\Sigma(t)^{-1}x .
\]
Among all scalar projections $a^\top X(t)$ with $a\ge\bm0$ and
$a^\top b=1$, the smallest variance is
\[
 \frac{1}{q(t)}=\min_{\substack{a\ge\bm0\\a^\top b=1}}a^\top\Sigma(t)a.
\]
For each fixed $t\in\cK$ and $u>0$, the projection of smallest
variance minimises the upper bound $\pk*{a^\top X(t)>u}$ for
$\pk*{X(t)>ub}$ over all such $a$. By \Cref{thm:2} we have
\[
 \lim_{u\to\infty}\frac{1}{u^2}
 \ln\pk*{\exists t\in\cK:X(t)>ub}
 =-\frac12\min_{t\in\cK}q(t).
\]
Thus the minimisers of $q$ determine the region in which simultaneous
high excursions concentrate. The coordinates with positive
coefficients in the projection of smallest variance are called
essential coordinates \cite{HH2003,DKMR2010,DHW2020}.
They determine the exponential decay of the Gaussian orthant
probability at a fixed point. To estimate the probability
of a simultaneous excursion on a small block, we condition on the
values of the essential coordinates of $X(t_0)$, where $t_0$ is a
chosen point in or near the block.
The other coordinates may affect the Gaussian orthant probability
at that point, but under suitable local assumptions their contribution
cancels when we divide the block excursion probability by the
point probability. In \Cref{sec:9} we derive a multidimensional
Pickands lemma which makes this reduction precise and provides the
local estimates needed in the double-sum method.

For exact asymptotics of simultaneous excursions of vector-valued
Gaussian processes and fields we refer to
\cite{DHJT2015,DHW2020,Ievlev2024,IK2025,DHM2026}.
In \Cref{sec:31} we use this approach to derive exact asymptotics
for stationary and nonstationary vector-valued Gaussian fields on
bounded domains. Our main nonstationary result concerns fields for
which the generalised variance attains its maximum on a face of a
cube. The localisation and correlation scales can differ in the
directions normal to the face, and the local covariance expansion
need not be additive in the parameter coordinates. This setting
includes the stationary case and the case of a unique maximiser at a
corner. We also study the effect of an affine trend and derive joint
conditional limits for the location of a simultaneous excursion and
the maximum excess above the thresholds. In particular, for processes with an affine trend
we identify when the limiting first passage time and excess are
independent.

The local conditioning argument underlying these results can also
be used to study more general functionals of high excursions
\cite{DHL,INS2026}. For instance, rather than asking whether a
simultaneous excursion occurs on a small block, one may ask whether
the volume of the excursion set, suitably rescaled, exceeds a
prescribed value. The local asymptotics then involve a sojourn
functional of the limiting field instead of a supremum functional.
The study of high excursions via sojourn times goes back to Berman
\cite{Berman1974,Berman1985,Berman1992}. Recent extensions cover
processes with trend and scalar and vector-valued Gaussian fields
\cite{DLM2020,DHLM2023,DHM2026}.
A similar approach applies to Parisian excursions
\cite{DHJParisian2015} and functionals measuring the integrated
excess above the threshold. In particular, these problems lead
to constants analogous to those in the asymptotics of excursion
probabilities. The common structure of these constants motivates
the results of \Cref{sec:18}.

A second theme of the survey is the study of asymptotic constants.
Their importance extends beyond the exact asymptotics of high
excursions of Gaussian fields. Generalised Pickands constants
determine the scale of the limiting distribution of the normalised
suprema of stationary max-stable processes over expanding intervals.
In discrete time they correspond to the extremal index
\cite{DEH2017GPC,DH2020PS}. They also arise in the study of extremes
of L\'evy processes \cite{DH2020PS}. The finite-interval functional
used in Section~\ref{sec:2} to define the classical Pickands constant
is a Wills functional, which connects the theory with convex geometry
\cite{Vitale1996}.
The study of Pickands constants is also closely related to that
of Piterbarg constants, which involve a similar functional with
an additional drift term \cite{BDR2022PS}.
The classical definitions of Pickands-type constants, as limits
of functionals of Gaussian fields on expanding domains, are not
always convenient for either theoretical analysis or simulation.
In \Cref{sec:18} we use a shift-invariant measure on the paths of the
limiting field to derive two expectation representations for a common
class of constants. These include constants associated with supremum,
sojourn, integral, Choquet and Parisian functionals. The first
estimator $\eta$ is based on the reciprocal of the simultaneous sojourn
time. The second estimator $\xi$ extends the Dieker--Yakir representation
\cite{DY2014}, see also \cite{Hashorva2026Particles,DHM2024Berman}.
We prove that $\E*{\eta\mid\xi}=\xi$ and that
$\Var(\xi)<\Var(\eta)$ whenever the constant is positive.

In Section~\ref{sec:PS} we return to the classical scalar Pickands
constant $\cH_\alpha$, $\alpha\in(0,2]$. We review comparison results
and bounds, discuss simulation and prove that
\[
 \lim_{\alpha\downarrow0}\frac{\cH_\alpha^\alpha}{\alpha}
 =\frac{e^3}{2},
 \qquad
 \cH'_1=-\gamma_{\rm E},
\]
where $\gamma_{\rm E}$ is the Euler--Mascheroni constant.
The first limit refines the logarithmic asymptotics of \cite{Shao1996}.
The second identity establishes differentiability at the Brownian
parameter and confirms the prediction in \cite{DRW2017PS}, see also
\cite{BDR2022PS}.
For numerical aspects of Pickands constants we refer to
\cite{DMR2003,DY2014,BisewskiJasnovidov2025}.

Throughout, we write $\R_+=[0,\infty)$, $\bm0$ and $\bm1$ for the
vectors of zeros and ones of the required dimension, and $\Id$ for
the identity matrix.
For a symmetric matrix $M$, the relations $M\succ0$ and $M\succeq0$
denote positive definiteness and positive semidefiniteness, respectively.
\section{Scalar Gaussian extremes and the double-sum method}\label{sec:2}

Let $\varphi$ and $\Psi$ denote the density and the survival function
of a standard normal random variable, respectively. We shall use
$\Psi(u)\sim\varphi(u)/u$ as $u\to\infty$.

For a centred Gaussian field $X(t), t\in\cK$, on a nonempty compact
set $\cK\subset\R^\nu$, set
\[
 M_{\cK}=\sup_{t\in\cK}X(t),\qquad
 m_{\cK}=\E*{M_{\cK}},\qquad
 \sigma_*^2=\max_{t\in\cK}\Var(X(t))>0 .
\]
Evaluation at a point of maximum variance yields a lower bound for
$\pk*{M_{\cK}>u}$. For the upper bound we use the Borell--TIS
inequality, see Theorem~2.1.1 of \cite{AT2007}.

\begin{lemma}\label{lem:2}
Let $G(t), t\in D$, be a centred separable Gaussian field with
$M_D=\sup_{t\in D}G(t)<\infty$ almost surely. If
$\sigma_D^2=\sup_{t\in D}\Var(G(t))>0$, then $\sigma_D^2$ and $m_D=\E*{M_D}$ are finite and for $r\ge0$ we have
\begin{equation}\label{eq:29}
 \pk*{M_D>m_D+r}\le e^{-r^2/(2\sigma_D^2)} .
\end{equation}
\end{lemma}

The finiteness of $\sigma_D^2$ also follows directly, since otherwise
$\pk*{M_D>u}\ge1/2$ for every $u>0$.

Since $X$ has continuous paths on $\cK$, for $u\ge m_{\cK}$
we obtain from \eqref{eq:29}
\[
 \Psi(u/\sigma_*)\le\pk*{M_{\cK}>u}
 \le e^{-(u-m_{\cK})^2/(2\sigma_*^2)} .
\]
Taking logarithms and dividing by $u^2$ yields
\begin{equation}\label{eq:2}
 \lim_{u\to\infty}\frac{\ln\pk*{M_{\cK}>u}}{u^2}
 =-\frac1{2\sigma_*^2}.
\end{equation}
In particular, the excursion probability on any fixed closed subset
of $\cK$ disjoint from the variance maximisers is exponentially
smaller. To obtain the exact asymptotics we study the process near
these maximisers.

We shall use the following consequence of Dudley's entropy bound
(Theorem~1.3.3 of \cite{AT2007}) and \Cref{lem:2}.

\begin{fact}\label[fact]{fact:2}
Let $\mathcal G$ be a family of centred Gaussian fields on a nonempty
compact set $D\subset\R^\ell$. If for some $C,\gamma>0$
and each $G\in\mathcal G$ there is a $t_*\in D$ such that
\[
 \E*{|G(t)-G(s)|^2}\le C\|t-s\|^\gamma,\qquad s,t\in D,
 \qquad \Var(G(t_*))\le C,
\]
then $\mathcal G$ is tight in $C(D)$ and for every $a>0$ we have
\[
 \sup_{G\in\mathcal G}\E*{e^{a\sup_{t\in D}|G(t)|}}<\infty .
\]
For fixed $\ell$ this bound is uniform over sets $D$ with a common diameter bound.
\end{fact}

\begin{proof}
The canonical metric is bounded by $C^{1/2}\|t-s\|^{\gamma/2}$,
and hence the covering numbers are at most $C_1\varepsilon^{-2\ell/\gamma}$
for $0<\varepsilon\le1$. For $G(t)-G(s)$ with $\|t-s\|\le r$,
the canonical metric is bounded by the sum of the two marginal
metrics and the standard deviations by $C^{1/2}r^{\gamma/2}$.
Applying Dudley's bound with a product covering, we obtain for small $r>0$
\[
 \sup_{G\in\mathcal G}\E*{\sup_{\substack{s,t\in D\\\|s-t\|\le r}}|G(t)-G(s)|}
 \le C_2\int_0^{C_3r^{\gamma/2}}\sqrt{\ln(C_4/\varepsilon)} d\varepsilon ,
\]
where the upper bound tends to zero as $r\downarrow0$.
The variance bound at $t_*$ and the increment bound yield a uniform
variance bound on $D$. Together with the preceding estimate this proves
tightness. Applying Dudley's bound to the increments over $D\times D$
and using $\E*{|G(t_*)|}\le\sqrt C$ yields a uniform bound on
$\E*{\sup_{t\in D}|G(t)|}$. We now apply \eqref{eq:29} to $G$ and
$-G$ and integrate the resulting tail bound.
\end{proof}

For $\R^m$-valued fields with fixed $m$ we apply \Cref{fact:2}
coordinatewise. The exponential moment bound for $\sup_{t\in D}\|G(t)\|$
follows from $\|x\|\le\sqrt m\max_{1\le i\le m}|x_i|$.

\subsection{Pickands' theorem}\label{sec:4}

Let $X(t), t\in\R$, be a centred stationary Gaussian process with
unit variance. Suppose that its correlation function
$r(t)=\E*{X(0)X(t)}$ satisfies
\begin{equation}\label{eq:6}
 r(t)=1-a|t|^\alpha+o(|t|^\alpha),\qquad t\to0,
 \qquad a>0,\quad \alpha\in(0,2].
\end{equation}
For $H\in(0,1]$ let $B_H(t), t\in\R$, be a standard two-sided
fractional Brownian motion with covariance
\begin{equation}\label{eq:3}
 \Cov(B_H(s),B_H(t))
 =\tfrac12\bigl(|s|^{2H}+|t|^{2H}-|t-s|^{2H}\bigr).
\end{equation}
For $H=1$ we have $B_1(t)=tN$ with $N$ standard normal.
For $t\in\R$ and $S>0$ set
\begin{equation}\label{eq:4}
 W_\alpha(t)=\sqrt{2}B_{\alpha/2}(t)-|t|^\alpha,\qquad
 \cH_\alpha(S)=\E*{\sup_{t\in[0,S]}e^{W_\alpha(t)}} .
\end{equation}

\begin{proposition}\label{prop:scalar-H}
For $\alpha\in(0,2]$ the limit defining Pickands' constant
$\cH_\alpha$ exists and we have
\begin{equation}\label{eq:5}
 \cH_\alpha=\lim_{S\to\infty}\frac{\cH_\alpha(S)}S
 =\inf_{S>0}\frac{\cH_\alpha(S)}S\in(0,\infty).
\end{equation}
Moreover, $\cH_\alpha(S)=S\cH_\alpha+O(1)$ as $S\to\infty$.
\end{proposition}

The explicit values $\cH_1=1$ and $\cH_2=1/\sqrt\pi$ are classical
\cite{Piterbarg1996}.

\begin{theorem}\label{thm:1}
If \eqref{eq:6} holds and $r(t)<1$ for $t\in(0,T]$,
where $T>0$ is fixed, then as $u\to\infty$ we have
\begin{equation}\label{eq:7}
 \pk*{\sup_{t\in[0,T]}X(t)>u}
 \sim T a^{1/\alpha}\cH_\alpha u^{2/\alpha}\Psi(u).
\end{equation}
\end{theorem}

\textit{Proof of \Cref{prop:scalar-H,thm:1}.}
We use the double-sum method \cite{Pickands1969,Piterbarg1996}.
In \Cref{sec:31} we use the same method, with the multidimensional
Pickands lemma of \Cref{sec:9} in place of the scalar lemma in
step~\textbf{B}.

\textbf{A. Partition of the interval.}
For fixed $S>0$ set
\begin{equation}\label{eq:8}
 \delta(u)=a^{-1/\alpha}u^{-2/\alpha},\qquad
 n=\left\lceil\frac{T}{S\delta(u)}\right\rceil .
\end{equation}
For $1\le k\le n$ let $I_k=[(k-1)S\delta(u),kS\delta(u)]\cap[0,T]$
and $A_k=\{\sup_{t\in I_k}X(t)>u\}$. Set
\[
 \cS_1(u)=\sum_{k=1}^n\pk*{A_k},\qquad
 \cS_2(u)=\sum_{1\le k<j\le n}\pk*{A_k\cap A_j}.
\]
The Bonferroni inequalities yield
\begin{equation}\label{eq:13}
 \cS_1(u)-\cS_2(u)
 \le \pk*{\sup_{t\in[0,T]}X(t)>u}\le\cS_1(u).
\end{equation}

\textbf{B. Conditioning on the left endpoint.}
The choice of $\delta(u)$ ensures that
$\lim_{u\to\infty}u^2(1-r(\delta(u)t))=|t|^\alpha$
uniformly on compact intervals. Only the local condition
\eqref{eq:6} is needed for Pickands' lemma.

\begin{lemma}\label{lem:n1}
If \eqref{eq:6} holds, then for each $S>0$ we have
\begin{equation}\label{eq:12}
 \lim_{u\to\infty}
 \frac{\pk*{\sup_{t\in[0,S\delta(u)]}X(t)>u}}{\Psi(u)}
 =\int_{\R}e^z\pk*{\sup_{t\in[0,S]}W_\alpha(t)>z} dz
 =\cH_\alpha(S).
\end{equation}
\end{lemma}

\begin{proof}
Set $r_u(h)=r(\delta(u)h)$ for $h\in\R$ and
$\eta_u(t)=u(X(\delta(u)t)-r_u(t)X(0))$ for $t\in[0,S]$.
The process $\eta_u$ is independent of $X(0)$.
Conditioning on $X(0)=u-z/u$ yields
\[
 \frac{\pk*{\sup_{t\in[0,S\delta(u)]}X(t)>u}}{\varphi(u)/u}
 =\int_{\R}e^{z-z^2/(2u^2)}
 \pk*{\exists t\in[0,S]:\eta_u(t)>u^2(1-r_u(t))+r_u(t)z} dz .
\]
By \eqref{eq:6}, for $s,t\in[0,S]$ we have
\[
 \lim_{u\to\infty}\Cov(\eta_u(s),\eta_u(t))
 =\lim_{u\to\infty}u^2\bigl(r_u(t-s)-r_u(s)r_u(t)\bigr)
 =|s|^\alpha+|t|^\alpha-|t-s|^\alpha .
\]
For all large $u$ the increment variance is at most
$2u^2(1-r_u(t-s))\le C|t-s|^\alpha$. Since $\eta_u(0)=0$,
\Cref{fact:2} yields tightness and hence
$\eta_u\Rightarrow\sqrt2 B_{\alpha/2}$ in $C([0,S])$.
The integrand therefore converges to that in \eqref{eq:12} at every
continuity point $z$ of the distribution of $\sup_{t\in[0,S]}W_\alpha(t)$.
For $z<0$ it is bounded by $e^z$. For $z\ge0$ and
all large $u$ we have $\inf_{t\in[0,S]}r_u(t)\ge1/2$, and hence
\Cref{fact:2} bounds the integrand by
\[
 e^z\pk*{\sup_{t\in[0,S]}\eta_u(t)>z/2}
 \le e^{-z}\E*{e^{4\sup_{t\in[0,S]}\eta_u(t)}}\le C e^{-z}.
\]
Dominated convergence and $\Psi(u)\sim\varphi(u)/u$ yield the first
equality in \eqref{eq:12}. The second follows by Tonelli's theorem.
\end{proof}

\textbf{C. The single sum.}
By stationarity all full intervals have the same excursion
probability. The last interval contributes at most this probability,
and hence \eqref{eq:12} yields for fixed $S$ as $u\to\infty$
\begin{equation}\label{eq:201}
 \cS_1(u)\sim\frac{T}{S\delta(u)}\cH_\alpha(S)\Psi(u).
\end{equation}

\textbf{D. The double sum.}
We take $S\in\N$ and divide each $I_k$ into intervals of length
$\delta(u)$, allowing a shorter last interval. Number the resulting
intervals consecutively from the left and denote them by $J_i$.
For $J_i,J_{i+l}$ with $l\ge1$ and distance at most a sufficiently
small fixed $\varepsilon>0$, we claim that
\begin{equation}\label{eq:pair}
 \pk*{\sup_{s\in J_i}X(s)>u,\ \sup_{t\in J_{i+l}}X(t)>u}
 \le C\Psi(u)e^{-c(l-1)^\alpha},
\end{equation}
where $C,c>0$ are independent of $i,l,S$ and all large $u$.

Indeed, the event on the left implies that $Y(s,t)=(X(s)+X(t))/2$
exceeds $u$ somewhere on $Q=J_i\times J_{i+l}$. Let $Y_0$ be the
value of $Y$ at a point of maximum variance on $Q$ and set
$\sigma^2=\Var(Y_0)$. Since $(l-1)\delta(u)\le t-s\le
\varepsilon+2\delta(u)$ on $Q$, \eqref{eq:6} yields
\[
 \tfrac12\le\sigma^2=\max_{(s,t)\in Q}\frac{1+r(t-s)}2
 \le 1-cu^{-2}(l-1)^\alpha .
\]
Set $\rho(s,t)=\Cov(Y(s,t),Y_0)/\sigma^2$ and
$V=u\sup_{(s,t)\in Q}|Y(s,t)-\rho(s,t)Y_0|$.
By maximality of $\sigma^2$ we have $|\rho(s,t)|\le1$ on $Q$, and hence
$\sup_{(s,t)\in Q}Y(s,t)\le |Y_0|+V/u$. The residual $Y-\rho Y_0$ is independent of $Y_0$,
vanishes at the chosen point and has increment variances bounded by
those of $Y$. Thus, in units of $\delta(u)$, \eqref{eq:6} yields the
increment bound of \Cref{fact:2} for $u(Y-\rho Y_0)$ on the unit square,
extending the last interval by constancy if needed. Hence
$\E*{e^{2V}}\le C$ uniformly. Integrating
$\varphi(t)\le\varphi(x)e^{x(x-t)}$ over $t\ge x-y$ yields
$\Psi(x-y)\le e^{xy}\varphi(x)/x$ for $x>0$. Thus we obtain
\[
 \pk*{\sup_{(s,t)\in Q}Y(s,t)>u}
 \le 2\E*{\Psi\left(\frac u\sigma-\frac{V}{u\sigma}\right)}
 \le \frac{2\sigma\varphi(u/\sigma)}{u}\E*{e^{V/\sigma^2}} .
\]
The bounds on $\sigma^2$ now imply \eqref{eq:pair}.

For each $l\ge1$ at most $l$ pairs $J_i,J_{i+l}$ straddle any
given boundary between successive $I_k$.
Since $n-1\le T/(S\delta(u))$, nearby pairs contribute at most
\[
 C(n-1)\Psi(u)\sum_{l=1}^\infty l e^{-c(l-1)^\alpha}
 \le C_1\frac{T\Psi(u)}{S\delta(u)}
\]
to $\cS_2(u)$, with $C_1$ independent of $S$.
On $\{(s,t)\in[0,T]^2:|s-t|\ge\varepsilon\}$ the maximum variance
of $Y$ is strictly less than one. By \eqref{eq:29} the remaining
pairs contribute $o(\Psi(u))$ in total since their number grows
at most polynomially in $u$.

Set $R_u=\delta(u)\pk*{\sup_{t\in[0,T]}X(t)>u}/(T\Psi(u))$.
The upper bound in \eqref{eq:13} holds for every real block length.
Combining \eqref{eq:201} with the double-sum bound, we obtain for each $S\in\N$
\[
 \frac{\cH_\alpha(S)-C_1}S
 \le\liminf_{u\to\infty}R_u
 \le\limsup_{u\to\infty}R_u
 \le\inf_{s>0}\frac{\cH_\alpha(s)}s .
\]
The outer bounds differ by at most $C_1/S$. Hence $R_u$ converges
to the infimum, say $\cH_\alpha$, and
$0\le\cH_\alpha(S)-S\cH_\alpha\le C_1$ for integer $S$.
Rounding $S$ up and using monotonicity yields the upper bound
$C_1+\cH_\alpha$ for real $S>0$.

If $\cH_\alpha=0$, monotone convergence implies
$\E*{\sup_{t\ge0}e^{W_\alpha(t)}}<\infty$.
Since $W_\alpha(n)/n^\alpha\to-1$ in probability, dominated convergence yields
$\E*{e^{W_\alpha(n)}}\to0$, contradicting $\E*{e^{W_\alpha(n)}}=1$.

Finally, a process satisfying the assumptions of \Cref{thm:1}
exists for every $\alpha\in(0,2]$. Indeed, by \eqref{eq:3} we have
\[
 e^{-a|t-s|^\alpha}
 =\E*{e^{i\sqrt{2a} B_{\alpha/2}(t)}
              \overline{e^{i\sqrt{2a} B_{\alpha/2}(s)}}},
 \qquad s,t\in\R.
\]
Thus $r(t)=e^{-a|t|^\alpha}$ is a stationary correlation function,
and the local increment bound ensures the existence of a continuous modification of the
corresponding Gaussian process.\qed

\subsection{Nonstationary extensions}

\paragraph{Locally stationary processes.}
Let $X(t), t\in[0,T]$, be a centred Gaussian process with unit
variance and correlation $r(s,t)<1$ for $s\ne t$. Suppose that
for some $\alpha\in(0,2]$ and a positive continuous function $a$
on $[0,T]$ we have
\[
 1-r(t,t+h)=a(t)|h|^\alpha+o(|h|^\alpha),\qquad h\to0,
\]
uniformly for $t,t+h\in[0,T]$. This is local stationarity in the
sense of Berman \cite{Berman1974}. Set $A(t)=\int_0^t a(s)^{1/\alpha} ds$.
For $Y(v)=X(A^{-1}(v))$, $v\in[0,A(T)]$, the mean value theorem yields
\[
 1-\Corr(Y(v),Y(v+h))\sim |h|^\alpha,\qquad h\to0,
\]
uniformly for $v,v+h\in[0,A(T)]$. Thus step~\textbf{B} applies along
any sequence of left endpoints of full blocks, with the same limit.
The estimate in step~\textbf{D} is uniform as well. Summing as in
step~\textbf{C} yields the locally stationary case of
\cite{Husler1990,Bra94}. As $u\to\infty$ we obtain
\[
 \pk*{\sup_{t\in[0,T]}X(t)>u}
 \sim \cH_\alpha u^{2/\alpha}\Psi(u)\int_0^T a(t)^{1/\alpha} dt .
\]
For an extension to variable $\alpha$ see \cite{DeK08}.

\begin{example}
For $0<H<1$ and $T>1$ the process $X_H(t)=B_H(t)/t^H$,
$t\in[1,T]$, has unit variance. By \eqref{eq:3} we have
\[
 1-\Corr(X_H(s),X_H(t))
 =\frac{|t-s|^{2H}-(t^H-s^H)^2}{2s^Ht^H}.
\]
Thus $\alpha=2H$ and $a(t)=1/(2t^{2H})$, whence as $u\to\infty$
we obtain
\[
 \pk*{\sup_{t\in[1,T]}X_H(t)>u}
 \sim 2^{-1/(2H)}(\ln T)\cH_{2H}u^{1/H}\Psi(u).
\]
\end{example}

\paragraph{A unique point of maximum variance.}
Let $X(t), t\in[0,T]$, be a centred Gaussian process whose standard
deviation $\sigma$ attains its unique maximum at $t_0$, with
$\sigma(t_0)=1$. Suppose that
\begin{align}
 1-\sigma(t_0+h)&\sim c_\sigma |h|^\beta,
       &&c_\sigma,\beta>0,\label{eq:14}\\
 1-\Corr(X(s),X(t))&\sim a|t-s|^\alpha,
       &&a>0,\quad\alpha\in(0,2].\label{eq:15}
\end{align}
Here $h\to0$ with $t_0+h\in[0,T]$ and the equivalence in
\eqref{eq:15} holds uniformly as distinct $s,t$ tend to $t_0$.
The localisation and correlation scales are, respectively,
\begin{equation}\label{eq:16}
 \ell(u)=c_\sigma^{-1/\beta}u^{-2/\beta},\qquad
 \delta(u)=a^{-1/\alpha}u^{-2/\alpha}.
\end{equation}
Indeed, for each fixed $s$ such that $t_0+s\ell(u)\in[0,T]$ for
all large $u$, \eqref{eq:14} implies
\begin{equation}\label{eq:202}
 \lim_{u\to\infty}\frac{\pk*{X(t_0+s\ell(u))>u}}{\Psi(u)}
 =e^{-|s|^\beta}.
\end{equation}

Set $D=\R$ if $0<t_0<T$ and $D=[0,\infty)$ otherwise, reversing
time for $t_0=T$. For $\lambda>0$ define the Piterbarg constant by
\[
 \mathcal P_\alpha^\lambda(D)
 =\E*{\sup_{s\in D}e^{W_\alpha(s)-\lambda|s|^\alpha}} .
\]
The ratio $\ell(u)/\delta(u)$ tends to infinity, a positive constant
or zero according as $\alpha<\beta$, $\alpha=\beta$ or $\alpha>\beta$.

Outside a fixed neighbourhood of $t_0$ the excursion probability
is exponentially smaller than $\Psi(u)$ by \eqref{eq:29}. Within
that neighbourhood, taken sufficiently small, \eqref{eq:15} bounds
the increment variance of $X/\sigma$ by $C|t-s|^\alpha$.
For integers $k\ge0$, on the part where
$k\ell(u)\le |t-t_0|<(k+1)\ell(u)$ we have
$u/\sigma(t)\ge u+ck^\beta/u$ by \eqref{eq:14}.
Cover this part by at most $C(1+\ell(u)/\delta(u))$ intervals of
length at most $\delta(u)$. Regress $X/\sigma$ on its value at
one endpoint of each interval. As in step~\textbf{D}, the probability
of an excursion on that interval is at most
\[
 2\E*{\Psi\bigl(u+(ck^\beta-V)/u\bigr)}
 \le C\Psi(u)e^{-ck^\beta},
\]
where $V$ is $u$ times the supremum of the absolute regression
residual and $\E*{e^V}$ is uniformly bounded by \Cref{fact:2}.
Summing over $k\ge M$ thus yields a negligible contribution on the
scale $(1+\ell(u)/\delta(u))\Psi(u)$ as $M\to\infty$.

Uniformly for bounded $s$ in the rescaled domain we have
\[
 \frac{u}{\sigma(t_0+s\ell(u))}
 =u+\frac{|s|^\beta}{u}+o(1/u).
\]
For $\alpha<\beta$ the threshold varies by $o(1/u)$ on each block
of length $S\delta(u)$ in this region, and \eqref{eq:202} yields the
weights in the Riemann sum. For $\alpha=\beta$ the substitution
$t=t_0+s\delta(u)$ yields the additional drift
$-(c_\sigma/a)|s|^\alpha$ in step~\textbf{B}. For $\alpha>\beta$ we have
$u^2\ell(u)^\alpha\to0$ and hence the Gaussian part in step~\textbf{B}
vanishes on the scale $\ell(u)$ and the point probability at $t_0$
is asymptotically exact.

Thus only a local increment bound is needed. Theorem~1 of
\cite{PiP79} treats the cases $\alpha\ne\beta$. For all three
regimes see \cite{Piterbarg1996} and, under the local assumptions
above, Theorem~2.1 and Remark~2.2(i) of \cite{DHL2017RegularVariation}.
As $u\to\infty$ we have
\begin{equation}\label{eq:203}
 \pk*{\sup_{t\in[0,T]}X(t)>u}
 \sim\Psi(u)
 \begin{cases}
 \displaystyle
 \cH_\alpha\frac{\ell(u)}{\delta(u)}
       \int_D e^{-|s|^\beta} ds, & \alpha<\beta,\\[5pt]
 \mathcal P_\alpha^{c_\sigma/a}(D), & \alpha=\beta,\\[2pt]
 1, & \alpha>\beta .
 \end{cases}
\end{equation}
The integral in \eqref{eq:203} equals
$\Gamma(1+1/\beta)$ at an endpoint and $2\Gamma(1+1/\beta)$
at an interior maximum.

\begin{example}
For fractional Brownian motion $B_H$ with $0<H<1$ and fixed $T>0$
we have as $u\to\infty$
\[
 \pk*{\sup_{t\in[0,T]}B_H(t)>u}
 \sim \Psi(u/T^H)
 \begin{cases}
 \displaystyle \frac{\cH_{2H}}{2H}
 \left(\frac{u}{\sqrt{2}T^H}\right)^{1/H-2},&0<H<1/2,\\[5pt]
 2,&H=1/2,\\[2pt]
 1,&1/2<H<1 .
 \end{cases}
\]
By self-similarity, it suffices to consider
the process on $[0,1]$ at level $u/T^H$. Its standard deviation
$t^H$ attains its unique maximum at $t_0=1$, and
\eqref{eq:3} yields the local parameters $\beta=1$, $c_\sigma=H$,
$\alpha=2H$ and $a=1/2$. Substituting these parameters in
\eqref{eq:203} yields the first and third cases.
For $H=1/2$ the reflection principle \cite{KS1991} yields
$2\Psi(u/\sqrt T)$ exactly, whence $\mathcal P_1^1([0,\infty))=2$.
\end{example}

\paragraph{Processes with trend.}
Let $\cT=[0,T]$ or $\cT=[0,\infty)$, let $X$ be a centred Gaussian
process on $\cT$ with standard deviation $\sigma$ and let $g$ be
continuous on $\cT$. Suppose that for all large $u$ we have
$u+g(t)>0$ on $\cT$ and that the supremum below is finite and
strictly positive. Set
\[
 \frac{1}{m(u)}=\sup_{t\in \cT}\frac{\sigma(t)}{u+g(t)},
 \qquad X_u(t)=m(u)\frac{X(t)}{u+g(t)},\quad t\in \cT.
\]
The centred process $X_u$ retains the correlations of $X$ wherever
defined and satisfies $\sup_{t\in \cT}\Var(X_u(t))=1$. We have
\begin{equation}\label{eq:204}
 \pk*{\sup_{t\in \cT}(X(t)-g(t))>u}
 =\pk*{\sup_{t\in \cT}X_u(t)>m(u)} .
\end{equation}
On $[0,T]$, $\sigma/(1+g/u)$ converges uniformly to $\sigma$.
Hence $m(u)\sim u/\max_{t\in[0,T]}\sigma(t)$ whenever this maximum
is positive. If $t_0$ is the unique maximiser of $\sigma$, every
maximiser of $\Var(X_u(t))$ converges to $t_0$ as $u\to\infty$.
For uniform local approximations for such families and applications
to Gaussian queueing models see \cite{BDHJ18,DeR02}.

On $[0,\infty)$, finiteness of $m(u)$ alone does not imply
$m(u)\to\infty$. To apply the double-sum method we also need to
show that excursions outside the localisation region are negligible
and to control both sums uniformly within it. For sufficient
conditions see \cite{Deb02,HP1999,HuP04,Dieker}.

For instance, let $X=B_H$ with $0<H<1$ and $g(s)=cs$ with $c>0$.
For $u>0$ the substitution $s=uHt/(c(1-H))$ and self-similarity yield
\[
 \pk*{\sup_{s\ge0}(B_H(s)-cs)>u}
 =\pk*{\sup_{t\ge0}\frac{B_H(t)}{1-H+Ht}>m(u)},\qquad
 m(u)=\frac{c^Hu^{1-H}}{H^H(1-H)^{1-H}} .
\]
The process $B_H(t)/(1-H+Ht)$ has standard
deviation $t^H/(1-H+Ht)$, which attains its unique maximum
of one at $t=1$. By self-similarity we have
\[
 \E*{\sup_{t\in[2^n,2^{n+1}]}\frac{|B_H(t)|}{1-H+Ht}}
 \le \frac{2^{-n(1-H)}}H\E*{\sup_{t\in[1,2]}|B_H(t)|},\qquad n\ge0 .
\]
The bound is summable in $n$ and hence the process tends to zero almost
surely at infinity. By \eqref{eq:29} it suffices to consider a fixed
compact neighbourhood of $1$.
Here $\alpha=2H$, $a=1/2$, $\beta=2$ and $c_\sigma=H(1-H)/2$.
Since $1$ is an interior point, applying \eqref{eq:203} with $D=\R$
yields as $u\to\infty$
\[
 \pk*{\sup_{s\ge0}(B_H(s)-cs)>u}
 \sim\frac{\sqrt\pi\cH_{2H}}{\sqrt{H(1-H)}}
 \left(\frac{m(u)}{\sqrt2}\right)^{1/H-1}\Psi(m(u)),
\]
see \cite{HP1999}. For $H=1/2$ the right-hand side is asymptotic
to the exact probability $e^{-2cu}$.

\paragraph{Gaussian fields.}
The same argument applies to excursions over subsets of $\R^\nu$.
For isotropic fields see \cite{QW1973Fields} and for locally stationary
fields see Theorem~2.1 of \cite{CL2006Fields}. Nonstationary examples
include fields whose variance is maximal at a point, on a segment or
on a submanifold \cite{DHL2017RegularVariation,DHJ2016Fields,Piterbarg2024Manifolds}.
For uniform estimates on one and two rectangles see \cite{DHL}
and for nonadditive dependence see \cite{DeP25}.

Let $X(t), t\in\R^\nu$,
be a centred stationary Gaussian field with unit variance and
correlation function $r(h)=\E*{X(0)X(h)}$. Suppose that for
$a_j>0$ and $\alpha_j\in(0,2]$, $1\le j\le\nu$, we have
\begin{equation}\label{eq:206}
 1-r(h)\sim\sum_{j=1}^\nu a_j|h_j|^{\alpha_j},\qquad h\to0 .
\end{equation}
Let $\cK\subset\R^\nu$ be compact with $\Leb_\nu(\cK)>0$ and
$\Leb_\nu(\partial\cK)=0$, and assume that $r(t-s)<1$ for all
distinct $s,t\in\cK$.

In step~\textbf{A} of the proof of \Cref{thm:1} we now use
a grid of rectangles of side lengths
$S a_j^{-1/\alpha_j}u^{-2/\alpha_j}$, $1\le j\le\nu$.
For fixed $S$ both the union of the rectangles contained in $\cK$
and the union of those meeting $\cK$ have volume tending to
$\Leb_\nu(\cK)$ as $u\to\infty$. In step~\textbf{B} the limiting
field on $[0,S]^\nu$ is a sum of independent processes, the $j$th
depending only on $t_j$ and having the law of $W_{\alpha_j}$.
The supremum of the sum is the sum of the suprema, and independence
yields the product $\prod_{j=1}^\nu\cH_{\alpha_j}(S)$.

Use the rectangles meeting $\cK$ for the upper bound and those
contained in $\cK$ for the lower bound. For integer $S$, subdivide
each rescaled block into unit cubes. For fixed $g\in\mathbb Z^\nu$,
at most $S^{\nu-1}\|g\|_1$ cubes in each block leave it under
translation by $g$, as in \eqref{eq:239}. For pairs at distance at
most $\varepsilon$ in the original coordinates, the analogue of
\eqref{eq:pair} bounds the joint excursion probability by
$C\Psi(u)\exp(-c\sum_{j=1}^\nu |g_j|^{\alpha_j})$.
Summing over $g\in\mathbb Z^\nu$ yields $O(S^{\nu-1}\Psi(u))$ per block. The remaining
pairs are negligible by \eqref{eq:29}. Letting first $u\to\infty$
and then $S\to\infty$ yields the multiparameter Pickands theorem
(see also Theorem~7.1 of \cite{Piterbarg1996})
\begin{equation}\label{eq:207}
 \pk*{\sup_{t\in\cK}X(t)>u}
 \sim\Leb_\nu(\cK)
 \left(\prod_{j=1}^\nu a_j^{1/\alpha_j}\cH_{\alpha_j}\right)
 u^{\sum_{j=1}^\nu 2/\alpha_j}\Psi(u).
\end{equation}
For a vector-valued analogue on $[0,T]^\nu$ with a more general
local covariance structure, see \eqref{eq:214} in \Cref{sec:32}.
\section{Orthant probabilities}\label{sec:9}

For the Gaussian field $X$ of \eqref{eq:1} we now allow the threshold
to vary with $t$ and consider
\begin{equation}\label{eq:18}
 \pk*{\exists t\in\cK:X(t)>ub(t)},\qquad u\to\infty,
\end{equation}
where $b:\cK\to\R^d$ is continuous and has at least one positive
coordinate at each $t$.
The quadratic programme governing the Gaussian orthant tail at a
fixed point also identifies the projection of smallest variance.
We use this projection to locate the simultaneous excursions and
condition on the essential coordinates to estimate the excursion
probability on a small block.

\subsection{The Gaussian orthant tail}

Throughout this subsection let $N\sim\mathcal N_d(\bm0,\Sigma)$,
where $\Sigma\succ0$, and let $b\in\R^d$ have a positive coordinate.
For every $a\ge\bm0$ with $a^\top b=1$, the event $N>ub$ implies
$a^\top N>u$. To find the projection of smallest variance, let
$\widetilde b$ denote the minimiser in
\begin{equation}\label{eq:20}
 \tau=\tau(\Sigma,b)=\min_{x\ge b}x^\top\Sigma^{-1}x,\qquad
 w=\Sigma^{-1}\widetilde b .
\end{equation}
For $u>0$ the Gaussian density on $\{x:x\ge ub\}$ is maximal at
$u\widetilde b$, where the exponent is $-u^2\tau/2$.
The sets of essential, weakly binding and strictly
slack coordinates are, respectively,
\begin{equation}\label{eq:25}
 I=\{i:w_i>0\},\qquad K=\{i:w_i=0,\ \widetilde b_i=b_i\},\qquad
 L=\{i:\widetilde b_i>b_i\}.
\end{equation}
For this quadratic programme see Proposition~2.1 of \cite{HH2003},
Lemma~4.1 of \cite{DHW2020} and Lemma~5.1 of \cite{DHM2026}.

\begin{lemma}\label{lem:1}
The minimiser $\widetilde b$ is unique, $w\ge\bm0$ and
$w_i(\widetilde b_i-b_i)=0$ for $1\le i\le d$. Moreover, we have
\begin{equation}\label{eq:22}
 \tau=b^\top w=w^\top\Sigma w>0 .
\end{equation}
The dual formula is
\begin{equation}\label{eq:100}
 \tau=\max_{a\ge\bm0}(2b^\top a-a^\top\Sigma a),
\end{equation}
with unique maximiser $w$. The generalised variance admits the representation
\begin{equation}\label{eq:24}
 \sigma_b^2(\Sigma):=\frac1{\tau}
 =\min_{\substack{a\ge\bm0\\a^\top b=1}}a^\top\Sigma a,
\end{equation}
with unique minimiser $\pi=w/\tau$.

For $\Sigma'=\Sigma+H\succ0$ and $b'=b+h$ let $w'$ be given by
\eqref{eq:20} for $(\Sigma',b')$. In particular, $w'=\bm0$ if $b'\le\bm0$.
Then we have
\begin{equation}\label{eq:208}
 \begin{aligned}
 (w'-w)^\top\Sigma'(w'-w)
 &\le \tau(\Sigma',b')-\tau-2w^\top h+w^\top Hw\\
 &\le (h-Hw)^\top(\Sigma')^{-1}(h-Hw).
 \end{aligned}
\end{equation}
In particular, $w$ and $\widetilde b$ are locally Lipschitz and the
remainder in \eqref{eq:208} is $O((\|H\|+\|h\|)^2)$ locally uniformly
in $(\Sigma,b)$, even when $I$ changes.
\end{lemma}

\begin{proof}
The objective in \eqref{eq:20} is coercive and strictly convex.
The optimality condition $w^\top(x-\widetilde b)\ge0$ for all $x\ge b$
implies $w\ge\bm0$ and $w^\top(\widetilde b-b)=0$. This proves
\eqref{eq:22} since $\widetilde b\ne\bm0$.
For $a\ge\bm0$ we have
\[
 \tau-(2b^\top a-a^\top\Sigma a)
 =(a-w)^\top\Sigma(a-w)+2a^\top(\widetilde b-b)\ge0,
\]
with equality precisely at $a=w$. This proves \eqref{eq:100}.
Taking $a=\tau v$ with $v\ge\bm0$ and $b^\top v=1$ yields
$\tau^2 v^\top\Sigma v\ge\tau$, with equality only for $v=w/\tau$.
This proves \eqref{eq:24}.

For the lower bound in \eqref{eq:208} apply the same identity to
$(\Sigma',b')$ at $a=w$. For the upper bound use the feasible point
$x=\widetilde b+h=\Sigma'w+(h-Hw)$ in \eqref{eq:20}.
Locally, $\Sigma,\Sigma'\succeq\lambda\Id_d$ for some $\lambda>0$.
Thus \eqref{eq:22} and \eqref{eq:208} yield
\[
 \|w\|\le\|b\|/\lambda,\qquad
 \|w'-w\|\le\|h-Hw\|/\lambda .
\]
The assertions follow since $\widetilde b=\Sigma w$.
\end{proof}

By \eqref{eq:22}, $I\ne\varnothing$. Writing $J=K\cup L$, we obtain
from $\widetilde b=\Sigma w$ that
\begin{equation}\label{eq:26}
 \widetilde b_I=b_I,\qquad w_I=\Sigma_{II}^{-1}b_I>\bm0,\qquad
 w_J=\bm0,\qquad \widetilde b_J=\Sigma_{JI}w_I\ge b_J .
\end{equation}
Here and below $\Sigma_{II}^{-1}=(\Sigma_{II})^{-1}$.
The Savage condition $\Sigma^{-1}b>\bm0$ \cite{Savage1962}
is equivalent to $J=\varnothing$. If $K=\varnothing$,
the strict inequalities on $I$ and $L$ persist under small
perturbations, and hence $I$ is locally constant.

Let $m=|I|$ and denote by $\varphi_\Gamma$ the density of a centred
Gaussian vector with positive definite covariance matrix $\Gamma$.
For $J\ne\varnothing$ write
\[
 N_J=Q_0N_I+\zeta_J,\qquad Q_0=\Sigma_{JI}\Sigma_{II}^{-1},
\]
where $\zeta_J$ is independent of $N_I$ with positive definite covariance
$\Sigma_{JJ}-Q_0\Sigma_{IJ}$.

For $h\in\R^{|K|}$ set $c_K(h)=\pk*{\zeta_K>h}>0$ and
$c_K=c_K(\bm0)$, with $c_\varnothing(h)=1$.

\begin{lemma}\label{fact:1}
For each $u$ let $(\Sigma',b')$ range over a family with $\Sigma'\succ0$
and set $\Gamma=\Sigma'_{II}$. Suppose that for some fixed $h\in\R^{|K|}$
we have uniformly over the family
\[
 \lim_{u\to\infty}\Sigma'=\Sigma,\qquad \lim_{u\to\infty}b'=b,\qquad
 \lim_{u\to\infty}u(b'_K-\Sigma'_{KI}\Gamma^{-1}b'_I)=h,
\]
omitting the last condition if $K=\varnothing$.
Then for $N'\sim\mathcal N_d(\bm0,\Sigma')$ we have uniformly
\begin{equation}\label{eq:101}
 \pk*{N'>ub'}\sim c_K(h)\pk*{N'_I>ub'_I}
 \sim c_K(h)\frac{\varphi_{\Gamma}(ub'_I)}{u^m\prod_{i\in I}w_i}.
\end{equation}
Here $I,K,w$ and $c_K(\cdot)$ are determined by $(\Sigma,b)$.
\end{lemma}

\begin{proof}
Take any sequence of admissible pairs with $u\to\infty$ and set
$\lambda=\Gamma^{-1}b'_I$. Then $\lambda\to w_I>\bm0$.
If $J\ne\varnothing$, write $N'_J=Q'N'_I+\zeta'_J$ with
$Q'=\Sigma'_{JI}\Gamma^{-1}$ and $\zeta'_J$ independent of $N'_I$.
Substituting $N'_I=ub'_I+y/u$ in the density integral yields
\[
 \frac{u^m\pk*{N'>ub'}}{\varphi_\Gamma(ub'_I)}
 =\int_{y>\bm0} e^{-\lambda^\top y-y^\top\Gamma^{-1}y/(2u^2)}
 \pk*{\zeta'_J>u(b'_J-Q'b'_I)-Q'y/u} dy ,
\]
where the probability in the integrand is one if $J=\varnothing$.
For fixed $y$, the threshold tends to $h$ on $K$ by assumption
and to $-\infty$ on $L$ by \eqref{eq:26}. Since $\zeta'_J\Rightarrow\zeta_J$
and $\pk*{\zeta_i=h_i}=0$ for $i\in K$, the probability tends to $c_K(h)$.
For all large $u$ the integrand is bounded by $e^{-w_I^\top y/2}$.
Dominated convergence yields the limit $c_K(h)/\prod_{i\in I}w_i$.
Indeed, on $y>\bm0$ the function $(\prod_{i\in I}w_i)e^{-w_I^\top y}$
is the density of a vector $E$ with independent exponential coordinates
of rates $w_i$, $i\in I$. Replacing the probability in the integrand
by one yields the marginal on $I$. This proves \eqref{eq:101} along
every admissible sequence.
\end{proof}

For $(\Sigma',b')=(\Sigma,b)$ and $d\ge2$, \eqref{eq:101} follows
by standardisation from Corollary~4.1 of \cite{HH2003}.

For instance, if $\Sigma'=\Id_2$ and $b'=(1,u^{-2})^\top$, then
$\pk*{N'>ub'}=\Psi(u)\Psi(1/u)\sim\Psi(u)/2$, in agreement with
$I=\{1\}$ and $c_{\{2\}}=1/2$ at the limit.
Both coordinates are essential for each finite $u$. Using the
multipliers $w'=(1,u^{-2})^\top$ in the Savage approximation
would replace $\Psi(1/u)$ by $u\varphi(1/u)\sim u/\sqrt{2\pi}$.

\subsection{Logarithmic asymptotics}

Throughout this subsection let $b$ be as in \eqref{eq:18} and suppose
that $\Sigma(t)=\Cov(X(t))\succ0$ for all $t\in\cK$.
With $w(t)$ as in \eqref{eq:20} for $(\Sigma(t),b(t))$, write
$q(t)=\tau(\Sigma(t),b(t))$ and $\pi(t)=w(t)/q(t)$.
By \eqref{eq:24} the projection $Y(t)=\pi(t)^\top X(t)$ has variance
$\sigma_{b(t)}^2(\Sigma(t))=1/q(t)$. Set
\[
 \sigma_*^2=\max_{t\in\cK}\frac1{q(t)},\qquad
 m_{\cK}=\E*{\sup_{t\in\cK}Y(t)} .
\]

\begin{theorem}\label{thm:2}
The expectation $m_{\cK}$ is finite and for $u\ge m_{\cK}$ we have
\begin{equation}\label{eq:30}
 \pk*{\exists t\in\cK:X(t)>ub(t)}
 \le\pk*{\sup_{t\in\cK}Y(t)>u}
 \le e^{-(u-m_{\cK})^2/(2\sigma_*^2)}.
\end{equation}
Moreover, we have
\begin{equation}\label{eq:209}
 \lim_{u\to\infty}\frac1{u^2}\ln\pk*{\exists t\in\cK:X(t)>ub(t)}
 =-\frac12\min_{t\in\cK}q(t).
\end{equation}
\end{theorem}

\begin{proof}
Sample continuity implies mean-square continuity and hence continuity
of $\Sigma$. By \Cref{lem:1} both $q$ and $\pi$ are continuous.
Since $\pi(t)\ge\bm0$ and $\pi(t)^\top b(t)=1$, the first inequality
in \eqref{eq:30} follows. For the second we apply \Cref{lem:2} to $Y$,
as in Lemma~4.5 of \cite{DHW2020}. At any minimiser $t_*$ of $q$,
the lower bound $\pk*{X(t_*)>ub(t_*)}$ has logarithmic rate
$-q(t_*)/2$ by \eqref{eq:101}.
\end{proof}

As in \Cref{sec:2}, the excursion probability is exponentially
smaller on every closed subset of $\cK$ disjoint from the minimisers
of $q$. For logarithmic asymptotics with a fixed strictly positive
threshold vector and a deterministic drift see Theorem~1 of \cite{DKMR2010}.

\subsection{A multidimensional Pickands lemma}

For the analogue of step~\textbf{B} in the proof of \Cref{thm:1}
we condition on $X_I$ at a reference point and retain the constraints
on all coordinates. Both the reference point and the threshold may
depend on $u$.

Let $D\subset\R^\nu$ be nonempty and compact, $D_0=D\cup\{0\}$ and
$T_u:D_0\to\cK$ continuous. Write $t_s=T_u(s)$, $a=T_u(0)$ and
$R_u(s,s')=\Cov(X(t_s),X(t_{s'}))$. For continuous $b_u:\cK\to\R^d$
suppose that
\[
 \lim_{u\to\infty}\sup_{s\in D_0}\|t_s-a\|=0,\qquad
 \lim_{u\to\infty}\Sigma_u=\Sigma\succ0,\qquad
 \lim_{u\to\infty}\sup_{s\in D_0}\|b_u(t_s)-b\|=0,
\]
where $\Sigma_u=R_u(0,0)$ and $b$ has a positive coordinate.
We use $I,J,K,L,w$ from \eqref{eq:20}--\eqref{eq:26} for $(\Sigma,b)$ and set
$m=|I|$, $\Gamma_u=(\Sigma_u)_{II}$. For $s\in D_0$ set
\[
 \begin{aligned}
 C_u(s)&=(R_u(s,0))_{II}\Gamma_u^{-1},&
 Q_u(s)&=(R_u(s,0))_{JI}\Gamma_u^{-1},\\
 \eta_u(s)&=u\bigl(X_I(t_s)-C_u(s)X_I(a)\bigr),&
 U_{u,J}(s)&=X_J(t_s)-Q_u(s)X_I(a).
 \end{aligned}
\]
On the essential coordinates we define
\begin{equation}\label{eq:115}
 \chi_u(s)=\eta_u(s)+u^2\bigl(C_u(s)b_{u,I}(a)-b_{u,I}(t_s)\bigr).
\end{equation}
For $K\ne\varnothing$ let $Q_{u,K}$ denote the rows of $Q_u$ indexed by $K$
and set $h_u(s)=u\bigl(b_{u,K}(t_s)-Q_{u,K}(s)b_{u,I}(a)\bigr)$.
We omit expressions involving empty index sets. The pair
$(\eta_u,U_{u,J})$ is independent of $X_I(a)$. Given
$X_I(a)=ub_{u,I}(a)-v/u$, the scaled excess on $I$ has the law
of $\chi_u-C_uv$.

For a continuous $\R^m$-valued field $Z$ on $D$ set
\begin{equation}\label{eq:221}
 \mathcal H(Z;D)
 =\left(\prod_{i\in I}w_i\right)
 \int_{\R^m} e^{w_I^\top v}
 \pk*{\exists s\in D:Z(s)>v} dv .
\end{equation}

\begin{lemma}\label{lem:21}
Suppose $\chi_u\Rightarrow Z$ in $C(D,\R^m)$. If $K\ne\varnothing$,
assume also that for some $h\in\R^{|K|}$ we have uniformly on $D_0$
\begin{equation}\label{eq:weak-block}
 \lim_{u\to\infty}h_u(s)=h,\qquad
 \lim_{u\to\infty}\Cov(\eta_u(s),U_{u,K}(0))=0 .
\end{equation}
Then we have
\begin{equation}\label{eq:210}
 \lim_{u\to\infty}
 \frac{\pk*{\exists s\in D:X(t_s)>ub_u(t_s)}}{\pk*{X(a)>ub_u(a)}}
 =\mathcal H(Z;D)\in(0,\infty).
\end{equation}
If $0\in D$, then $\mathcal H(Z;D)\ge1$.

For fixed $X$ and $D$, let $T_u$ and $b_u$ depend on
$\theta\in\Theta_u$, where $\Theta_u$ is a nonempty subset of a
compact metric space $\Theta$. Write $p_u(\theta)$ for the
probability ratio in \eqref{eq:210}. Let $Z_\theta$, $\theta\in\Theta$, be continuous
Gaussian fields on $D$ such that $Z_{\theta_n}\Rightarrow Z_\theta$
in $C(D,\R^m)$ whenever $\theta_n\to\theta$.
Suppose that along every sequence $u_n\to\infty$,
$\theta_n\in\Theta_{u_n}$ with $\theta_n\to\theta$, the hypotheses
above hold with common $\Sigma,b$ and limit $Z_\theta$.
Then we have
\[
 \lim_{u\to\infty}\sup_{\theta\in\Theta_u}
 \left|p_u(\theta)-\mathcal H(Z_\theta;D)\right|=0 .
\]
\end{lemma}

\begin{remark}\label{rem:block-tightness}
Let $Z$ be a continuous Gaussian field. To verify $\chi_u\Rightarrow Z$
it suffices that the means converge uniformly and the covariance kernels
pointwise to those of $Z$, and that for some $C,\gamma>0$ and all large $u$ we have
\[
 \E*{\|\eta_u(s)-\eta_u(s')\|^2}\le C\|s-s'\|^\gamma,\qquad s,s'\in D .
\]
Indeed, since the variances at any fixed point are bounded,
\Cref{fact:2} implies tightness of $\eta_u$ coordinatewise.

A sufficient condition for \eqref{eq:weak-block} is that for some
$g\in\R^d$ we have
\begin{equation}\label{eq:weak-rate}
 \lim_{u\to\infty}u(R_u(s,s')-\Sigma)_{I,I\cup K}=0,\qquad
 \lim_{u\to\infty}u(b_u(t_s)-b)=g
\end{equation}
uniformly for $s,s'\in D_0$ with $s=0$ or $s'=0$.
Indeed, $\lim_{u\to\infty}u(C_u(s)-\Id_m)=0$ and, by transposition,
$\lim_{u\to\infty}u(Q_{u,K}(s)-(Q_0)_K)=0$. Thus $(Q_0b_I)_K=b_K$ implies
$h=g_K-(Q_0g_I)_K$, while
$\Cov(\eta_u(s),U_{u,K}(0))
=u\bigl((R_u(s,0))_{IK}-C_u(s)(\Sigma_u)_{IK}\bigr)$.
\end{remark}

In the scalar setting of \Cref{lem:n1} take $t_s=\delta(u)s$,
$b_u\equiv1$ and $D=[0,S]$. Then $Z=W_\alpha$ and
\eqref{eq:210} reduces to \eqref{eq:12}.

We prove \Cref{lem:21} in Appendix~\ref{app:tools}. When
$K\ne\varnothing$, \eqref{eq:weak-block} ensures that the constraints on
$K$ contribute the same factor $c_K(h)$ on the block and at $a$,
as seen from \eqref{eq:116} and \eqref{eq:101}.
For related results see Lemmas~4.3, 4.4 and 4.7 of \cite{DHW2020}
and \cite{Ievlev2024,DHM2026,INS2026}.
\section{Vector-valued Gaussian extremes on bounded domains}
\label{sec:31}\label{sec:face}
We now study the exact asymptotics of
\[
 \pk*{\exists t\in\cK:X(t)>ub},\qquad u\to\infty,
\]
where $X(t), t\in\cK$, is a centred $\R^d$-valued Gaussian field on a
compact set $\cK\subset\R^\nu$ and at least one coordinate of $b\in\R^d$
is positive. We combine the double-sum method of \Cref{sec:4} with
the conditioning argument of \Cref{sec:9}.

For stationary fields the excursion probability is asymptotically
the product of the point probability, the number of correlation
blocks and a Pickands constant \cite{DHW2020,DHM2026}.
For nonstationary fields we consider the case where $q$ attains
its minimum on a face of the parameter cube.
In each normal direction we compare the localisation scale with
the correlation scale. The local constants may also vary along the
face. We derive the exact asymptotics in \Cref{thm:face} and treat
processes with an affine trend in \Cref{thm:4}.

\subsection{A multidimensional Pickands theorem}
\label{sec:32}

Let $X(t), t\in\R$, be a centred stationary $\R^d$-valued Gaussian
process with covariance function
\[
 R(t,s)=\Cov(X(t),X(s))=\mathcal R(t-s),\qquad
 \Sigma=\mathcal R(0),
\]
where $\Sigma\succ0$. For $(\Sigma,b)$ let $\widetilde b$, $w$ and
$I$ be as in \eqref{eq:20}--\eqref{eq:26}.

We extend \eqref{eq:6} by assuming that
\begin{equation}\label{eq:211}
 \Sigma-\mathcal R(t)=t^\alpha V+o(t^\alpha),\qquad t\downarrow0,
\end{equation}
where $\alpha\in(0,2]$ and $V$ is a real $d\times d$ matrix with
$w^\top Vw>0$. The matrix $V$ need not be symmetric.
For $h\in\R$ and a real square matrix $A$ set
\[
 S_\alpha(h,A)=
 \begin{cases}
  |h|^\alpha A, & h\ge0,\\
  |h|^\alpha A^\top, & h<0.
 \end{cases}
\]
Since $\mathcal R(-t)=\mathcal R(t)^\top$, the two-sided form of
\eqref{eq:211} is
$\Sigma-\mathcal R(t)=S_\alpha(t,V)+o(|t|^\alpha)$ as $t\to0$.

To extend the definition of $\mathcal H_\alpha$ in \eqref{eq:5},
set $m=|I|$ and $V_w=\diag(w_I)V_{II}\diag(w_I)$. Let $Y(t), t\in\R$,
be the centred $\R^m$-valued Gaussian process with covariance
\[
 \Cov(Y(t),Y(s))
 =S_\alpha(t,V_w)+S_\alpha(-s,V_w)-S_\alpha(t-s,V_w).
\]
With $\bm{1}_m$ the vector of ones in $\R^m$, we define for $S>0$
\[
 \mathcal H_{\alpha,V_w}(S)
 =\int_{\R^m} e^{\bm{1}_m^\top x}
    \pk*{\exists t\in[0,S]:Y(t)-t^\alpha V_w\bm{1}_m>x} dx,\qquad
 \mathcal H_{\alpha,V_w}
 =\lim_{S\to\infty}\frac{\mathcal H_{\alpha,V_w}(S)}{S}.
\]
We thus obtain the following vector extension of \Cref{thm:1}
(Theorem~2.1 of \cite{DHW2020}).

\begin{theorem}\label{thm:11}
Let $X(t), t\in\R$, be a centred stationary $\R^d$-valued Gaussian
process with $\Sigma\succ0$. Suppose \eqref{eq:211} holds with
$w^\top Vw>0$ and for some $T>0$ we have
\[
 x^\top\bigl(\Sigma_{II}-\mathcal R_{II}(t)\bigr)x>0,
 \qquad t\in(0,T],\quad x\in\R^m\setminus\{\bm0\}.
\]
Then $\mathcal H_{\alpha,V_w}$ exists in $(0,\infty)$ and as $u\to\infty$ we have
\begin{equation}\label{eq:212}
 \pk*{\exists t\in[0,T]:X(t)>ub}
 \sim T\mathcal H_{\alpha,V_w}u^{2/\alpha}\pk*{X(0)>ub}.
\end{equation}
\end{theorem}

For $d=1$, $\Sigma=1$ and $b=1$, the hypotheses of
\Cref{thm:11} reduce to those of \Cref{thm:1} with $V=a$.
By self-similarity of $B_{\alpha/2}$ we have
\[
 (Y(t)-at^\alpha)_{t\ge0}\stackrel{d}{=}
 (W_\alpha(a^{1/\alpha}t))_{t\ge0}.
\]
Hence by \Cref{prop:scalar-H},
$\mathcal H_{\alpha,a}=a^{1/\alpha}\mathcal H_\alpha$ and
\eqref{eq:212} reduces to \eqref{eq:7}.

\begin{example}
Consider the operator fractional Ornstein--Uhlenbeck process of
Section~3.1 of \cite{DHW2020}. Let $X(t)=QZ(t), t\in\R$, where $Q$
is orthogonal and the coordinates of $Z$ are independent centred
stationary Gaussian processes with unit variance and correlations
$e^{-|t|^{2h_i}}$, $h_i\in(0,1]$, $1\le i\le d$. We have
\[
 \mathcal R(t)=Q\diag\bigl((e^{-|t|^{2h_i}})_{i=1}^d\bigr)Q^\top,
 \qquad \Sigma=\Id_d,\qquad h_*=\min_{1\le i\le d}h_i.
\]
In \eqref{eq:211} we have $\alpha=2h_*$ and
$V=Q\diag((\ind_{\{h_i=h_*\}})_{i=1}^d)Q^\top$.
Here $w_i=\max(b_i,0)$ for $1\le i\le d$. If $w^\top Vw>0$, then
by \eqref{eq:212} as $u\to\infty$ we obtain
\[
 \pk*{\exists t\in[0,T]:X(t)>ub}
 \sim T\mathcal H_{2h_*,V_w}u^{1/h_*}\prod_{i=1}^d\Psi(ub_i).
\]
\end{example}

\paragraph{Stationary Gaussian fields.}
Let $X(t), t\in\R^\nu$, be a centred stationary $\R^d$-valued
Gaussian field. We retain the notation $\mathcal R,\Sigma,b,w,I,m$
and consider excursions on $[0,T]^\nu$ for fixed $T>0$.
Following \cite{DHM2026}, assume that $\Sigma\succ0$ and that
\[
 w_I^\top\big(\Sigma_{II}-\mathcal R_{II}(h)\big)w_I>0,
 \qquad h\in\R^\nu\setminus\{0\}.
\]
For $1\le j\le\nu$ let $v_j$ be positive and regularly varying at infinity
with index $2/\alpha_j$, $\alpha_j\in(0,2]$. Assume that
\begin{equation}\label{eq:213}
 \lim_{u\to\infty}u^2\left(
 \Sigma-\mathcal R\left(\frac{t_1}{v_1(u)},\ldots,
                        \frac{t_\nu}{v_\nu(u)}\right)
 \right)=V_*(t),
\end{equation}
locally uniformly in $t\in\R^\nu$, where $w^\top V_*(t)w>0$ for
$t\ne0$.

Set $V_{*,w}(t)=\diag(w_I)(V_*(t))_{II}\diag(w_I)$ and let
$Y(t), t\in\R^\nu$, be the centred $\R^m$-valued Gaussian field with covariance
\[
 \Cov(Y(t),Y(s))=V_{*,w}(t)+V_{*,w}(-s)-V_{*,w}(t-s).
\]
The Pickands constant associated with this limit is
\[
 \mathcal H_{V_{*,w}}
 =\lim_{S\to\infty}\frac{1}{S^\nu}\int_{\R^m} e^{\bm{1}_m^\top x}
 \pk*{\exists t\in[0,S]^\nu:Y(t)-V_{*,w}(t)\bm{1}_m>x} dx .
\]
Then $\mathcal H_{V_{*,w}}\in(0,\infty)$ and as $u\to\infty$ we have
\begin{equation}\label{eq:214}
 \pk*{\exists t\in[0,T]^\nu:X(t)>ub}
 \sim T^\nu\mathcal H_{V_{*,w}}
       \left(\prod_{j=1}^\nu v_j(u)\right)\pk*{X(0)>ub}.
\end{equation}
By continuity, strict exceedance on the cube is equivalent to positive
sojourn time. Thus \eqref{eq:214} follows by taking $x=0$ in
Theorem~2.3 and Remark~2.4(i)--(ii) of \cite{DHM2026}.
For a derivation from \Cref{thm:face} see \Cref{rem:stationary-scales}.

If $d=1$, $\Sigma=b=1$, $v_j(u)=u^{2/\alpha_j}$ and
$V_*(h)=\sum_{j=1}^\nu a_j|h_j|^{\alpha_j}$, the limiting field is
a sum of independent processes, one in each coordinate direction.
As in the proof of \eqref{eq:207}, we obtain
$\cH_{V_{*,w}}=\prod_{j=1}^\nu a_j^{1/\alpha_j}\cH_{\alpha_j}$.
Thus \eqref{eq:214} reduces to \eqref{eq:207} on $[0,T]^\nu$.

Theorem~2 of \cite{Ievlev2024} treats locally homogeneous Gaussian
fields with a common covariance matrix $\Sigma=\Cov(X(t))$ and
the additive local expansion
\[
 \Sigma-\Cov(X(t+h),X(t))
 =\sum_{j=1}^{\nu} B_j(t)|h_j|^{\alpha_j}
  +o\left(\sum_{j=1}^{\nu}|h_j|^{\alpha_j}\right)
\]
as $h\to0$ in the nonnegative orthant. The common covariance makes
$\pk*{X(t)>ub}$ independent of $t$, whereas the local dependence
described by the matrices $B_j(t)$ and hence the clustering of
excursions may vary with $t$.
The proof in \cite{Ievlev2024} uses the Slepian--Gordon comparison
inequality.

\subsection{Nonstationary extensions}
\label{sec:10}
The increase of $q$ away from its minimum determines the
localisation scale, and the local covariance determines the
correlation scale. For a unique minimiser in one dimension,
their relative sizes determine the three regimes of Theorem~2.4
of \cite{DHW2020}, as in the scalar case \eqref{eq:203}.
For more general path functionals see \cite{INS2026}.

In a field, different directions may belong to different regimes.
Theorem~2.4 of \cite{IK2025} treats a unique minimiser under a locally
additive covariance expansion allowing lower-order matrix terms and
bilinear cross terms. In \Cref{thm:face} the set of minimisers is a face
of the cube and the local covariance may depend jointly on several
coordinates. See Appendix~\ref{app:1} for the proofs.

\paragraph{Minimum on a face.}
Let $X(t), t\in\cK=[0,T]^\nu$, be a centred $\R^d$-valued Gaussian
field, where $T>0$. Set
\[
 R(t,s)=\Cov(X(t),X(s)),\qquad \Sigma(t)=R(t,t),\qquad
 q(t)=\tau(\Sigma(t),b).
\]
After permuting and reflecting the axes if necessary, we write the
face on which $q$ is minimal as $F\times\{0\}^{\nu-k}$ with $F=[0,T]^k$,
$0\le k\le\nu$. For $t=(r,z)$ with $r\in F$ and $z\in[0,T]^{\nu-k}$,
the coordinates of $z$ measure inward distances from the face.
For $k=0$ the face is a corner and for $k=\nu$ it is the whole cube.

Let $\alpha_i\in(0,2]$, $1\le i\le\nu$, describe the local dependence
and $\beta_i>0$, $k<i\le\nu$, the increase of $q$ in the normal
directions. For $1\le j\le k$ take positive functions $v_j$ regularly
varying at infinity with indices $2/\alpha_j$ as in \cite{DHM2026}.
We partition the normal directions
by setting
\[
 P=\{i>k:\alpha_i<\beta_i\},\quad E=\{i>k:\alpha_i=\beta_i\},\quad
 S=\{i>k:\alpha_i>\beta_i\}.
\]
Order the normal coordinates as $(P,E,S)$ and set
$N=E\cup S$, $p=|P|$ and $l=k+p$. The first $l$ directions
require a sum over blocks. Those in $N$ remain within a single
block after localisation.

The diagonal maps $D_u$ and $B_u$ rescale lags and distances from
the face, respectively. For $h\in\R^\nu$ and $z\in\R^{\nu-k}$ set
\[
 (D_u h)_i=
 \begin{cases}
 h_i/v_i(u),&i\le k,\\
 u^{-2/\alpha_i}h_i,&i>k,
 \end{cases}
 \qquad
 (B_u z)_i=u^{-2/\beta_i}z_i,\quad i>k .
\]
In each normal direction we take the smaller of the two scales.
Thus the diagonal map $L_u$ defining the blocks is given by
\[
 (L_u h)_i=
 \begin{cases}
 h_i/v_i(u),&i\le k,\\
 u^{-2/\min(\alpha_i,\beta_i)}h_i,&i>k .
 \end{cases}
\]
For $u\ge1$ it agrees with $D_u$ on the first $l$ coordinates and
with $B_u$ on $N$.
For $\lambda>0$ and a vector of positive exponents $\theta$ we write
$(\lambda^{1/\theta}h)_i=\lambda^{1/\theta_i}h_i$ in each coordinate.

\begin{enumerate}[label=\textup{(C\arabic*)},leftmargin=13mm]
\item\label{ass:1}
\textbf{Set of minimisers.}
Suppose that $\Sigma(t)\succ0$ for every $t\in\cK$ and that $\Sigma(t)$
is constant on the face where $q$ attains its minimum. More precisely,
for $r\in F$ and $z\in[0,T]^{\nu-k}$ assume that
\begin{equation}\label{eq:215}
 \Sigma(r,0)=\Sigma,\qquad q(r,0)=q_0:=\tau(\Sigma,b),\qquad
 q(r,z)>q_0\quad(z\ne0).
\end{equation}
In particular $\pk*{X(r,0)>ub}=\pk*{X(0)>ub}$ for every $r\in F$.
The common covariance determines $\widetilde b,w,I,K,L$ in
\eqref{eq:20}--\eqref{eq:26}.

\item\label{ass:2}
\textbf{Local covariance expansion.}
Let $A_r(z)$ and $V_r(h)$ be real $d\times d$ matrices depending
continuously on $(r,z)\in F\times\R_+^{\nu-k}$ and
$(r,h)\in F\times\R^\nu$, respectively. For every $\lambda>0$ assume that
\[
 A_r(\lambda^{1/\beta}z)=\lambda A_r(z),\qquad
 V_r(\lambda^{1/\alpha}h)=\lambda V_r(h),\qquad V_r(-h)=V_r(h)^\top.
\]
For $1\le j\le k$ take continuous strictly increasing representatives of
$v_j$ for large arguments.

For $t=(r,z)$ and $s=(r',z')$ in $\cK$ assume that as $u\to\infty$ we have
\begin{equation}\label{eq:216}
 \begin{aligned}
 u^2[\Sigma-R(t,s)]_{II}
 &=\bigl[A_r(B_u^{-1}z)+A_r(B_u^{-1}z')^\top
   +V_r(D_u^{-1}(t-s))\bigr]_{II}+o(1),\\
 u[\Sigma-R(t,s)]_{IK}&=o(1)
 \end{aligned}
\end{equation}
uniformly when $B_u^{-1}z$, $B_u^{-1}z'$ and $D_u^{-1}(t-s)$ lie
in fixed bounded sets. Omit the second relation if $K=\varnothing$.
Interchanging $t$ and $s$ yields the same bound on $KI$.
No rate is required on the remaining blocks. Since $w_J=\bm0$,
only the $II$ blocks of $A_r$ and $V_r$ enter the results.

\item\label{ass:3}
\textbf{Growth of $q$ and separation.}
Assume that for some $c>0$ and all $r\in F$ we have
\begin{equation}\label{eq:217}
 \begin{aligned}
 w^\top A_r(z)w&\ge c\sum_{i=k+1}^\nu z_i^{\beta_i},
                        &&z\in\R_+^{\nu-k},\\
 w^\top V_r(h)w&\ge c\sum_{i=1}^l|h_i|^{\alpha_i},
                        &&h\in\R^\nu,\quad h_N=0.
 \end{aligned}
\end{equation}
We also require
\begin{equation}\label{eq:218}
 w^\top\bigl(\Sigma-R((r,0),(s,0))\bigr)w>0,\qquad r,s\in F,\quad r\ne s .
\end{equation}

\item\label{ass:4}
\textbf{Increment bound.}
In a fixed neighbourhood of the face, for some $C,\eta>0$ and all
large $u$ we have
\begin{equation}\label{eq:219}
 u^2\E*{\|X_I(t+L_u h)-X_I(t)\|^2}\le C\|h\|^\eta,
 \qquad \|h\|\le1,
\end{equation}
whenever both arguments belong to this neighbourhood.
\end{enumerate}
For $\nu=1$, $k=0$ and $0\le s\le t$ set
$\varepsilon=t^\beta+(t-s)^\alpha$. Taking $u=\varepsilon^{-1/2}$
in \eqref{eq:216} and using homogeneity, we obtain as $t\downarrow0$
\[
 \begin{aligned}
 [\Sigma-R(t,s)]_{II}
 &=\bigl[t^\beta A(1)+s^\beta A(1)^\top
            +(t-s)^\alpha V(1)\bigr]_{II}+o(\varepsilon),\\
 [\Sigma-R(t,s)]_{IK}&=o(\sqrt{\varepsilon}),\qquad
 [\Sigma-R(t,s)]_{KI}=o(\sqrt{\varepsilon}).
 \end{aligned}
\]
In this case \eqref{eq:219} is equivalent to the local bound
\[
 \E*{\|X_I(t)-X_I(s)\|^2}\le C|t-s|^\rho,\qquad
 \rho=\min(\alpha,\beta).
\]
Indeed, take $u=|t-s|^{-\rho/2}$ for $t\ne s$ close to zero.
The converse follows by substituting $t-s=u^{-2/\rho}h$.
Compare (D2)--(D3) of \cite{INS2026}.

By \Cref{lem:1} the constraints on $L$ remain strictly slack near
the face. Their multipliers vanish and hence we may restrict the maximum
in \eqref{eq:100} to $I\cup K$. For $t=(r,B_u z)$ set
$H=\Sigma(t)-\Sigma$. Since $w_J=\bm0$, \eqref{eq:216} implies
$(Hw)_{I\cup K}=o(u^{-1})$. Applying \eqref{eq:208} on $I\cup K$
with $h=\bm0$, we obtain uniformly for $r\in F$ and bounded $z$,
\[
 u^2\bigl(q(r,B_u z)-q_0\bigr)
 =-u^2 w^\top H w+o(1)=2w^\top A_r(z)w+o(1).
\]
The first bound in
\eqref{eq:217} therefore controls localisation normal to
the face. The second controls local dependence in the tangential
directions and in the normal directions in $P$. The separation
condition \eqref{eq:218} controls pairs of points at a fixed
positive distance along the face.

On the block scale the lag in each direction in $S$ vanishes
relative to its correlation scale. Accordingly, for
$\xi=(h,y)\in\R^l\times\R^{|N|}$ write
$\widehat V_r(\xi)=V_r(h,y_E,0_S)$. With $m=|I|$, let
$W_r(\xi), \xi\in\R_+^\nu$, be the centred $\R^m$-valued Gaussian
field with covariance
\[
 \Cov(W_r(\xi),W_r(\xi'))=
 [\widehat V_r(\xi)+\widehat V_r(-\xi')-\widehat V_r(\xi-\xi')]_{II}.
\]
Existence and continuity of $W_r$ follow from the proof of
\Cref{lem:7}. A block with reference point $(r,B_u(x,0_N))$,
$x\in\R_+^p$, has tangent field
\begin{equation}\label{eq:220}
 Z_{r,x}(h,y)=W_r(h,y)-
 [\widehat V_r(h,y)+A_r(x,y)-A_r(x,0_N)]_{II}w_I .
\end{equation}
We use the weighted integral $\mathcal H(Z;D)$ of \eqref{eq:221}.
For $Q(B,M)=[0,B]^l\times[0,M]^{|N|}$ define
$\mathcal H_{r,x}(B,M)=\mathcal H(Z_{r,x};Q(B,M))$ and set
\begin{equation}\label{eq:222}
 \mathcal H_{r,x}
 =\lim_{M\to\infty}\lim_{B\to\infty}
 B^{-l}\mathcal H_{r,x}(B,M),\qquad
 \mathcal C(r)=\int_{\R_+^p} e^{-w^\top A_r(x,0_N)w}\mathcal H_{r,x} dx.
\end{equation}
A zero-dimensional block is a singleton of unit mass. We omit limits
in absent variables and set empty products equal to one.

\begin{theorem}\label{thm:face}
Under \Cref{ass:1,ass:2,ass:3,ass:4} the limits in \eqref{eq:222} exist
and $\mathcal C$ is finite, positive and continuous on $F$.
As $u\to\infty$ we have
\begin{equation}\label{eq:223}
 \pk*{\exists t\in\cK:X(t)>ub}
 \sim \left(\int_F\mathcal C(r) dr\right)\left(\prod_{j=1}^k v_j(u)\right)
 u^{\sum_{i\in P}(2/\alpha_i-2/\beta_i)}\pk*{X(0)>ub}.
\end{equation}
\end{theorem}

The proof is given in Appendix~\ref{app:face}.
For $d=\nu=1$, $k=0$, $\Sigma=b=1$, $A(t)=c_\sigma t^\beta$
and $V(h)=a|h|^\alpha$ with $c_\sigma,a>0$, \eqref{eq:223}
agrees with the endpoint expression in \eqref{eq:203}.
Here \Cref{thm:face} assumes the joint expansion \eqref{eq:216}
and the local increment bound \eqref{eq:219} for $X$ itself.

The two orders in \eqref{eq:216} reflect the conditioning in
\Cref{lem:21}. At $a=(r,B_u(x,0_N))$ we condition on
$X_I(a)=ub_I-v/u$. We scale the excess on $I$ by $u$, whereas
the residual on $K$ remains unscaled. By \eqref{eq:216} the two
conditions in \eqref{eq:weak-block} hold with $h=\bm0$. Thus
the limiting constraint on $K$ is $\zeta_K>\bm0$, independently
of the tangent field. Its probability $c_K$ cancels in the
block ratio \eqref{eq:110} and is retained in the point probability
in \eqref{eq:223}.

\begin{remark}\label{rem:stationary-scales}
For the stationary field of \eqref{eq:213} take $k=\nu$, $A_r=0$
and $V_r=V_*$. Then \eqref{eq:216} follows from \eqref{eq:213}.
By local uniformity, we may replace each
$v_j$ by a function which is continuous and strictly increasing
for large $u$ and whose ratio to $v_j$ tends to one as $u\to\infty$.
This preserves \eqref{eq:213} and changes
$\prod_{j=1}^\nu v_j(u)$ by a factor $1+o(1)$.
Comparing \eqref{eq:213} at $u$ and $u\sqrt{\lambda}$ yields
$V_*(\lambda^{1/\alpha}h)=\lambda V_*(h)$ by regular variation.
Positivity on the compact set $\sum_{j=1}^\nu|h_j|^{\alpha_j}=1$ implies
\eqref{eq:217}. To check \eqref{eq:219} for $0<\|h\|\le1$, choose
$v\ge u$ with $\|D_v^{-1}D_u h\|_\infty=1$.
By \eqref{eq:213} the left-hand side of \eqref{eq:219} is at most
$C(u/v)^2$. For a coordinate $j$ attaining the maximum, Potter's
bound (Theorem~1.5.6 of \cite{BGT1987}) yields
$1=|h_j|v_j(v)/v_j(u)\le C\|h\|(v/u)^{4/\alpha_j}$.
This proves \eqref{eq:219} with $\eta=\min_{1\le j\le\nu}\alpha_j/2$.
Finally, setting $x=\diag(w_I)v$ in \eqref{eq:221} yields
$\mathcal C(r)=\mathcal H_{V_{*,w}}$, and \eqref{eq:223}
reduces to \eqref{eq:214}.
By \eqref{eq:218}, for fixed $T$ we need separation in \eqref{eq:214}
only for nonzero lags in $[-T,T]^\nu$.
For $k=\nu=1$, $v_1(u)=u^{2/\alpha}$ and $V_*(h)=S_\alpha(h,V)$,
the same argument yields \eqref{eq:212} under the separation condition
of \Cref{thm:11} for $x=w_I$ alone.
\end{remark}
\begin{example}\label{ex:edge}
Let $U(t), t\in\R^2$, be a centred stationary $\R^d$-valued Gaussian field
with $\Cov(U(t),U(s))=\Sigma e^{-|t_1-s_1|^\alpha-|t_2-s_2|^\alpha}$,
where $0<\alpha\le2$ and $\Sigma\succ0$. On $\cK=[0,T]^2$ set
\[
 X(r,z)=e^{-az^\beta}U(r,z),\qquad a>0,\quad\beta>\alpha .
\]
Here $q(r,z)=q_0e^{2az^\beta}$ attains its minimum precisely on
the lower edge. Expanding the covariance yields
$A_r(z)=az^\beta\Sigma$ and $V_r(h)=\Sigma(|h_1|^\alpha+|h_2|^\alpha)$.
The multiplier is H\"older continuous of order $\min(1,\beta)$.
Since $2\min(1,\beta)\ge\alpha$, \eqref{eq:219} follows.
Here $v_1(u)=u^{2/\alpha}$, $P=\{2\}$ and $N=\varnothing$.
Hence $\mathcal H_{r,x}=\mathcal H_{0,0}$ for every $r,x$.
Evaluating $\int_0^\infty e^{-a q_0 x^\beta} dx$ in \eqref{eq:222}
and applying \eqref{eq:223}, we obtain as $u\to\infty$
\[
 \pk*{\exists t\in\cK:X(t)>ub}
 \sim T \mathcal H_{0,0}\frac{\Gamma(1+1/\beta)}{(a q_0)^{1/\beta}}
 u^{4/\alpha-2/\beta}\pk*{X(0)>ub}.
\]
\end{example}

\paragraph{Minimum at a corner.}\label{sec:33}
Take $k=0$ in \Cref{thm:face} and let $t_*$ be the corner at which
$q$ attains its minimum. We suppress $r$ and measure distances from $t_*$
along the inward axes. The integral over $F$ reduces to the value
of $\mathcal C$ at a single point. Thus as $u\to\infty$ we obtain from \Cref{thm:face}
\begin{equation}\label{eq:49}
 \pk*{\exists t\in\cK:X(t)>ub}
 \sim \mathcal C u^{\sum_{i\in P}(2/\alpha_i-2/\beta_i)}
       \pk*{X(t_*)>ub}.
\end{equation}
We illustrate the role of $\alpha_i$ and $\beta_i$ in three cases.

\medskip
\noindent\textit{(i) $\alpha_i<\beta_i$ for all $i$.}
When $P=\{1,\ldots,\nu\}$, \eqref{eq:220} yields
$Z_x(h)=W(h)-[V(h)]_{II}w_I$ for every $x\in\R_+^\nu$.
Consequently \eqref{eq:222} yields
\[
 \mathcal C=\mathcal H_0\int_{\R_+^\nu}e^{-w^\top A(x)w} dx.
\]
Here $\mathcal H_0=\mathcal H_x$ describes the clustering of excursions on the correlation
scale, and the integral accounts for variation of the point probability
on the localisation scale.

\medskip
\noindent\textit{(ii) $\alpha_i\ge\beta_i$ for all $i$, with equality
for at least one $i$.}
Since $P=\varnothing$, we obtain
\[
 \mathcal C=\lim_{M\to\infty}\mathcal H_0(M),
\]
the analogue of the Piterbarg constant in the middle case of
\eqref{eq:203}. The Gaussian part of $Z_0$ varies only along $E$,
while the drift includes $[A(z)]_{II}w_I$ in all directions.

\medskip
\noindent\textit{(iii) $\alpha_i>\beta_i$ for all $i$.}
In this case $\widehat V$ and $W$ vanish on the localisation scale
and we have
\[
 Z_0(z)=-[A(z)]_{II}w_I,\qquad z\in\R_+^\nu.
\]
Since $Z_0(0)=\bm0$, the union of the orthants $\{y:y<Z_0(z)\}$
contains $\{y:y<\bm0\}$. If some coordinate of $Z_0(z)$ is positive,
the difference contains an open rectangle. Consequently we have
\[
 \mathcal C=1\quad\Longleftrightarrow\quad
 [A(z)]_{II}w_I\ge\bm0\quad\text{for every }z\in\R_+^\nu.
\]
For $\nu=1$ and $\alpha>\beta$ we set $v=[A(1)]_{II}w_I$.
Then $Z_0(t)=-t^\beta v$ and $w_I^\top v>0$ by \eqref{eq:217}.
In \eqref{eq:221} set $s=t^\beta$ and $x_i=w_i y_i$, $i\in I$,
where $y$ is the integration variable. Applying Lemma~5.3 of
\cite{DHW2020} with drift $(w_i v_i)_{i\in I}$ and letting the
upper limit of $s$ tend to infinity, we obtain
\[
 \mathcal C=1+\frac{\sum_{i\in I}(-w_i v_i)_+}{w_I^\top v}.
\]

\begin{example}
Following Section~3.2 and Proposition~3.3 of \cite{DHW2020}, consider
a centred time-reversible operator fractional Brownian motion
$X(t), t\in[0,1]$, with exponent $H=Q\diag(h_1,\ldots,h_d)Q^{-1}$,
where $0<h_i\le1$ for $1\le i\le d$. Let $\Sigma=\Cov(X(1))\succ0$
and suppose that $H\Sigma=\Sigma H^\top$. The covariance satisfies
\[
 \Cov(X(t),X(s))=\tfrac12\bigl(G(t)+G(s)-G(|t-s|)\bigr),
 \qquad G(t)=t^H\Sigma t^{H^\top},\quad G(0)=0.
\]
Since $\Sigma^{-1/2}H\Sigma^{1/2}$ is symmetric with positive
eigenvalues, $H\Sigma$ is positive definite. Hence we have
\[
 G'(t)=2t^{-1}t^H H\Sigma t^{H^\top}\succ0,\qquad t>0 .
\]
By \eqref{eq:24}, $1/q(t)$ is strictly increasing on $(0,1]$
and tends to zero as $t\downarrow0$.

Set $h_*=\min_{1\le i\le d}h_i$ and define
\[
 P_*=Q\diag\bigl((\ind_{\{h_i=h_*\}})_{i=1}^d\bigr)Q^{-1},\qquad
 V_*=\tfrac12 P_*\Sigma P_*^\top .
\]
Since $G(1-t)=\Sigma-2tH\Sigma+o(t)$ and
$G(t)=2t^{2h_*}V_*+o(t^{2h_*})$ as $t\downarrow0$, we obtain
\eqref{eq:216} for $X(1-t)$ near $t=0$ with
\[
 \beta=1,\qquad A(t)=tH\Sigma,\qquad
 \alpha=2h_*,\qquad V(t)=|t|^{2h_*}V_* .
\]
Moreover, we have
\[
 \E*{\|X(t)-X(s)\|^2}=\tr G(|t-s|)=O(|t-s|^{2h_*}).
\]
Since $X(0)=\bm0$, we apply \Cref{thm:face} to $X(1-t)$ for
$0\le t\le1/2$. On the remaining interval in the original time
coordinate, $0\le t\le1/2$, we have
$w^\top G(t)w\le w^\top G(1/2)w<w^\top\Sigma w$.
Applying \eqref{eq:29} to $w^\top X$ at level $u w^\top b$ shows
that the contribution of this interval is exponentially smaller
than $\pk*{X(1)>ub}$.

Set $\tau_w=w^\top H\Sigma w$ and $v=(H\widetilde b)_I$.
For $h_*<1/2$ assume also that $w^\top V_*w>0$.
Applying cases \textit{(i)--(iii)} above, we obtain as $u\to\infty$
\[
 \frac{\pk*{\exists t\in[0,1]:X(t)>ub}}{\pk*{X(1)>ub}}
 \sim
 \begin{cases}
 \displaystyle\frac{\mathcal H_{2h_*,V_w}}{\tau_w}
 u^{1/h_*-2}, & h_*<1/2,\\[2mm]
 \displaystyle\lim_{M\to\infty}\mathcal H_0(M), & h_*=1/2,\\[2mm]
 \displaystyle 1+\frac{\sum_{i\in I}w_i(-v_i)_+}{\tau_w},
 & h_*>1/2,
 \end{cases}
\]
where $V_w=\diag(w_I)(V_*)_{II}\diag(w_I)$.
In the middle case the process in \eqref{eq:221} is
$Z_0(t)=W(t)-t[(V_*+H\Sigma)w]_I$, where
$\Cov(W(t),W(s))=2\min(t,s)(V_*)_{II}$.
\end{example}

\paragraph{Excursions with an affine trend.}
Let $X(t), t\in[0,T]$, be a centred $\R^d$-valued Gaussian process
with $T>0$. For fixed $a,c\in\R^d$ we study
\begin{equation}\label{eq:53}
 \pk*{\exists t\in[0,T]:X(t)>ub+a+ct},\qquad u\to\infty.
\end{equation}
Assume that \Cref{ass:1,ass:2,ass:4} hold with $\nu=1$ and $k=0$.
In particular, $q$ attains its unique minimum at $0$. Set
\begin{equation}\label{eq:39}
 a_0=w^\top A(1)w,\qquad \kappa=-w^\top c.
\end{equation}
We assume $a_0>0$ and restrict attention to the regimes
\begin{equation}\label{eq:224}
 \beta\le2
 \qquad\text{or}\qquad
 \beta>2\ \text{and}\ \kappa\le0 .
\end{equation}
The intercept $a$ affects the point probability at $0$.
After normalisation by this probability only the slope $c$ enters
the asymptotics. As shown in Appendix~\ref{sec:25},
localisation is governed by $a_0u^2t^\beta-\kappa ut$ and hence
depends on $c$ only through $w^\top c$. Across a block of length
$u^{-2/\rho}$, with $\rho=\min(\alpha,\beta)$, the rescaled
threshold changes by $u^{1-2/\rho}c$. Thus when $\rho=2$ the full
vector $c_I$ enters the tangent process, even if $\kappa=0$.

Set $d_c=\ind_{\{\rho=2\}}c_I$ and let $W$ be the centred Gaussian
process with the covariance specified above \eqref{eq:220} for
$\widehat V=\ind_{\{\alpha=\rho\}}V$.
For $t\ge0$ set
\[
 Z_c(t)=W(t)-
 [\ind_{\{\alpha=\rho\}}V(t)+\ind_{\{\beta=\rho\}}A(t)]_{II}w_I-d_ct .
\]
The number of blocks in the localisation interval tends to infinity if
\begin{equation}\label{eq:225}
 \alpha<\beta\qquad\text{and}\qquad
 \bigl(\alpha<2\ \text{or}\ \kappa=0\bigr).
\end{equation}
In this case we use the constant per unit length
\begin{equation}\label{eq:56}
 \cH_{V,c}=\lim_{B\to\infty}\frac{\cH(Z_c;[0,B])}{B},
 \qquad \cH_V=\cH_{V,0}.
\end{equation}
Otherwise the two scales coincide and we use
\begin{equation}\label{eq:57}
 \mathcal P_c=\lim_{M\to\infty}\cH(Z_c;[0,M]).
\end{equation}

\begin{theorem}\label{thm:4}
Let $a,c\in\R^d$ be fixed. Suppose that \Cref{ass:1,ass:2,ass:4}
hold with $\nu=1$ and $k=0$.
With $a_0,\kappa$ as in \eqref{eq:39}, assume $a_0>0$ and
\eqref{eq:224}. In the regime
\eqref{eq:225} suppose also that $w^\top V(1)w>0$.
Then the limits in \eqref{eq:56} and \eqref{eq:57} exist in
their respective cases, with $0<\cH_{V,c}<\infty$ and
$1\le\mathcal P_c<\infty$. As $u\to\infty$ we have
\begin{equation}\label{eq:58}
 \begin{aligned}
 &\frac{\pk*{\exists t\in[0,T]:X(t)>ub+a+ct}}{\pk*{X(0)>ub+a}}\\
 &\quad\sim
 \begin{cases}
 \displaystyle \cH_V a_0^{-1/\beta}\Gamma(1+1/\beta)
 u^{2/\alpha-2/\beta}, & \alpha<\beta<2,\\[2mm]
 \displaystyle \cH_V\left(\int_0^\infty e^{-a_0x^2+\kappa x} dx\right)
 u^{2/\alpha-1}, & \alpha<\beta=2,\\[5mm]
 \displaystyle \cH_{V,c} a_0^{-1/\beta}\Gamma(1+1/\beta)
 u^{2/\alpha-2/\beta}, & \beta>2,\ \kappa=0,\\[2mm]
 \displaystyle \frac{\cH_V}{-\kappa}u^{2/\alpha-1},
   & \beta>2,\ \kappa<0,\ \alpha<2,\\[4mm]
 \mathcal P_c, & \alpha\ge\beta\ \text{or}\ (\alpha=2<\beta,\ \kappa<0).
 \end{cases}
 \end{aligned}
\end{equation}
\end{theorem}
See Appendix~\ref{app:6} for the proof.

\begin{remark}
For $\beta>2$ and $\kappa>0$, the terms $a_0u^2t^\beta$ and
$\kappa ut$ balance on the scale $u^{-1/(\beta-1)}$. Localisation
then takes place away from the endpoint and requires a separate
argument. We leave this regime aside.
\end{remark}

\begin{example}\label{ex:2}
Let $B_H(t)=(B_H^{(1)}(t),B_H^{(2)}(t))^\top, t\ge0$, be a bivariate
fractional Brownian motion with Hurst parameter $H\in(0,1)$ and covariance
\[
 \Cov(B_H(s),B_H(t))=\tfrac12(s^{2H}+t^{2H}-|s-t|^{2H})Q,\qquad
 Q=\begin{pmatrix}1&r\\ r&1\end{pmatrix},\qquad -1<r<1.
\]
Take $T>0$, $b=(1,1)^\top$ and $c=(c_1,c_2)^\top\in\R^2$.
With $s=T-t$ and $Y(s)=B_H(T-s)$ we have as $u\to\infty$
\[
 \begin{aligned}
 \pk*{\exists t\in[0,T]:B_H(t)-ct>ub}
 &=\pk*{\exists s\in[0,T]:Y(s)>ub+cT-cs}\\
 &\sim\pk*{\exists s\in[0,T/2]:Y(s)>ub+cT-cs}.
 \end{aligned}
\]
Indeed, on $[0,T/2]$ in the original time coordinate we have
$ub+ct\ge(u-C)b$ for a fixed $C$. A simultaneous excursion implies that $b^\top B_H(t)/2>u-C$.
Applying \eqref{eq:29} to this projection on $[0,T/2]$ yields the
upper exponential rate
$-1/((1+r)(T/2)^{2H})$, strictly below the endpoint rate
$-1/((1+r)T^{2H})$.

For $s\in[0,T/2]$ we have $\Cov(Y(s))=(T-s)^{2H}Q$ and hence
$q$ is minimal at $0$. We apply \Cref{thm:4} with intercept $cT$
and slope $-c$. The parameters are
\[
 \begin{gathered}
 \Sigma=T^{2H}Q,\qquad I=\{1,2\},\qquad
 w=\frac{b}{(1+r)T^{2H}},\\
 \alpha=2H,\quad \beta=1,\quad
 A(s)=HT^{2H-1}sQ,\quad V(h)=\tfrac12|h|^{2H}Q,\quad
 a_0=\frac{2H}{(1+r)T^{2H+1}}.
 \end{gathered}
\]
Here $w^\top V(1)w>0$ and $\E*{\|Y(s)-Y(t)\|^2}=2|s-t|^{2H}$.
Applying \eqref{eq:58}, we obtain as $u\to\infty$
\[
 \frac{\pk*{\exists t\in[0,T]:B_H(t)-ct>ub}}
      {\pk*{B_H(T)>ub+cT}}
 \sim
 \begin{cases}
  \cH_V a_0^{-1}u^{1/H-2},& H<1/2,\\
  \mathcal P_0,& H=1/2,\\
  1,& H>1/2.
 \end{cases}
\]
For $H=1/2$ the process defining $\mathcal P_0$ is
$B_{1/2}(s)-sb/T$, $s\ge0$. For $H>1/2$ the limiting process
$-Hsb/T$, $s\ge0$, yields the constant $1$.
\end{example}

\subsection{Location and excess of a simultaneous excursion}
\label{sec:location}

Fix $\theta\in(0,\infty)^d$. For $g=\bm0$ in \Cref{thm:face} and
$g(t)=a+ct$ in \Cref{thm:4} set
\[
 Y_u(t)=\min_{1\le i\le d}\frac{X_i(t)-ub_i-g_i(t)}{\theta_i},
 \qquad M_u=\max_{t\in\cK}Y_u(t),\qquad \lambda=w^\top\theta .
\]
Here $\cK=[0,T]$ in the second case. Thus $M_u>y$ if and only if
$X(t)>ub+g(t)+y\theta$ for some $t\in\cK$.
Write $E_\lambda$ for an exponential random variable of rate $\lambda$.

On $\{M_u>0\}$ let $\widehat t_u$ be any measurable choice of a point in the
closure of $\{t\in\cK:Y_u(t)>0\}$. In particular, we may take a
maximiser of $Y_u$. For $t=(r,z)$ set
$\pi_u(t)=(r,(B_u^{-1}z)_P)$.

\begin{corollary}\label{cor:face-location}
Under the assumptions of \Cref{thm:face}, conditionally on $M_u>0$ we have
\[
 (\pi_u(\widehat t_u),uM_u)\Rightarrow(\xi,E_\lambda),\qquad u\to\infty,
\]
where $\xi$ and $E_\lambda$ are independent and $\xi$ has density
\begin{equation}\label{eq:face-location}
 \frac{e^{-w^\top A_r(x,0_N)w}\mathcal H_{r,x}}
      {\int_F\mathcal C(s) ds},\qquad (r,x)\in F\times\R_+^p .
\end{equation}
\end{corollary}

Only the directions in which we sum over blocks enter $\pi_u$.
For the stationary field in \eqref{eq:214}, $\xi$ is uniform on
$[0,T]^\nu$. In \Cref{ex:edge}, writing $\xi=(\xi_1,\xi_2)$,
the variables $\xi_1$, $a q_0\xi_2^\beta$ and $E_\lambda$ are
independent. The first is uniform on $[0,T]$ and the second has
a gamma distribution with shape $1/\beta$ and rate one.

For the process in \eqref{eq:53} set
$\tau_u=\inf\{t\in[0,T]:Y_u(t)>0\}$, with $\inf\varnothing=\infty$.
The localisation scale $r_u$ and the function $f_c$ are given by
\begin{equation}\label{eq:trend-scales}
 (r_u,f_c(x))=
 \begin{cases}
 (u^{-2/\beta},a_0x^\beta),&\beta<2\ \text{or}\ (\beta>2,\ \kappa=0),\\
 (u^{-1},a_0x^2-\kappa x),&\beta=2,\\
 (u^{-1},-\kappa x),&\beta>2,\ \kappa<0 .
 \end{cases}
\end{equation}
When \eqref{eq:225} fails, $r_u=u^{-2/\rho}$.
To describe the joint limit in this case, for a continuous path
$f:[0,\infty)\to\R^m$ and $v\in\R^m$ set
\[
 S_x(f,v)=\sup_{0\le s\le x}\min_{i\in I}
              \frac{f_i(s)-v_i}{\theta_i},\qquad
 S_\infty(f,v)=\sup_{x\ge0}S_x(f,v).
\]
Writing $\mathbb P_{Z_c}$ for the law of $Z_c$, we define
\begin{equation}\label{eq:excursion-law}
 \mathbb Q(df,dv)=\frac{\ind_{\{S_\infty(f,v)>0\}}}{\mathcal P_c}
  \left(\prod_{i\in I}w_i\right)e^{w_I^\top v} dv \mathbb P_{Z_c}(df).
\end{equation}
By \eqref{eq:221}, \eqref{eq:57} and monotone convergence,
$\mathbb Q$ is a probability measure.
We suppress $(f,v)$ in $S_x$ and $S_\infty$.

\begin{corollary}\label{cor:passage}
Under the assumptions of \Cref{thm:4}, conditionally on $M_u>0$ we have
\[
 (\tau_u/r_u,uM_u)\Rightarrow(\tau,E_\lambda),\qquad u\to\infty .
\]
\textup{(i)} If \eqref{eq:225} holds, then $\tau$ and $E_\lambda$
are independent and
\[
 \pk*{\tau\le x}=\frac{\int_0^x e^{-f_c(s)} ds}
                         {\int_0^\infty e^{-f_c(s)} ds},\qquad x\ge0 .
\]
\textup{(ii)} Otherwise $(\tau,E_\lambda)$ has the law of
$(\inf\{s\ge0:f(s)>v\},S_\infty)$ under $\mathbb Q$. For $x,y\ge0$ we have
\begin{equation}\label{eq:passage-excess}
 \begin{aligned}
 \pk*{\tau\le x\mid E_\lambda>y}
 &=\mathbb Q\{S_x>-y\},\\
 \pk*{\tau\le x}&=\frac{\cH(Z_c;[0,x])}{\mathcal P_c},
 \qquad \pk*{\tau=0}=\frac1{\mathcal P_c}.
 \end{aligned}
\end{equation}
In this case $\tau$ and $E_\lambda$ are independent if and only if
$\mathcal P_c=1$, or equivalently, $Z_c(s)\le\bm0$ for all $s\ge0$
almost surely.
\end{corollary}

In case \textup{(ii)}, if $x\ge0$, $y>0$ and $\pk*{\tau\le x}<1$, then we have
\[
 \pk*{\tau\le x\mid E_\lambda>y}>\pk*{\tau\le x}.
\]
Thus a larger excess favours an earlier first passage.
In \Cref{ex:2} define $\tau_u$ on the full reversed interval $[0,T]$.
On the excursion event, $T-\tau_u$ is then the supremum of the
simultaneous exceedance times in the original time coordinate.
Restricting the reversed interval to $[0,T/2]$ leaves the conditional
limit unchanged by the exponential bound in that example.
See Appendix~\ref{app:location} for the proofs.

\begin{example}\label{ex:passage}
Let $N_1,N_2,N_3$ be independent standard normal random variables.
For $\beta>2$, $\gamma>0$, $b=\bm1$ and $a\in\R^3$ take
\[
 X(t)=e^{-t^\beta}(N_1,N_2,N_1+N_3)^\top,\qquad
 c=(1+\gamma,-\gamma,0)^\top,\qquad t\in[0,1].
\]
Here $I=\{1,2\}$, $K=\{3\}$, $w=(1,1,0)^\top$ and $\kappa=-1$.
We have $q(t)=2e^{2t^\beta}$ and \eqref{eq:216} holds with
$\alpha=2$, $A(t)=t^\beta\Sigma$ and $V=0$.
The bound in \eqref{eq:219} follows from the bounded derivative
of $e^{-t^\beta}$.
By \Cref{fact:1} as $u\to\infty$ we have
\[
 \pk*{X(0)>ub+a}\sim\Psi(a_3-a_1)\Psi(u+a_1)\Psi(u+a_2).
\]
Both scales are $u^{-1}$ and $Z_c(s)=(-(1+\gamma)s,\gamma s)^\top$.
For $f=Z_c$, $S_\infty>0$ is equivalent to
$v_1<0$, $v_2<-\gamma v_1/(1+\gamma)$. Integrating $e^{v_1+v_2}$
over this region yields $\mathcal P_c=1+\gamma$.
The first passage time is $(v_2)_+/\gamma$. Hence for $x,y\ge0$
the joint event $\{\tau>x,E_\lambda>y\}$ in
\Cref{cor:passage}\textup{(ii)} is given by
\[
 v_2>\gamma x,\qquad
 v_1<-y\theta_1-\frac{1+\gamma}{\gamma}(v_2+y\theta_2).
\]
Integration in \eqref{eq:excursion-law} yields
\[
 \pk*{\tau>x,E_\lambda>y}
 =\frac{\gamma}{1+\gamma}e^{-x-(\lambda+\theta_2/\gamma)y},
 \qquad \lambda=\theta_1+\theta_2 .
\]
Thus, conditionally on $\tau>0$, $\tau$ and $E_\lambda$ are independent
exponential random variables with respective rates $1$ and
$\lambda+\theta_2/\gamma$.
The factor $\Psi(a_3-a_1)$ cancels from the conditional law.
\end{example}

\subsection{Relation to earlier results}
\paragraph{One-parameter processes.}
For $\nu=1$ and $k=0$, the full covariance expansion in
Assumption (D2) of \cite{INS2026} implies \eqref{eq:216}, with
$A(t)=t^\beta A(1)$ and $V(t-s)=(t-s)^\alpha V(1)$ for $t\ge s\ge0$.
Theorem~2 of \cite{INS2026} treats all three regimes for a larger
class of path functionals.
There (D2) requires $w^\top V(1)w>0$ and (D3) controls the increments
of $X$. In \Cref{thm:face} we require $w^\top V(1)w>0$ only for
$\alpha<\beta$, and \eqref{eq:219} concerns $X_I$ alone.
For an affine trend, \Cref{thm:4} requires this positivity only
under \eqref{eq:225}.

\paragraph{Location and excess.}
For $a=c=\bm0$ the marginal law of $\tau$ in \Cref{cor:passage}
follows under the common assumptions from Theorem~3(b)--(d) of
\cite{INS2026} applied to $\sup_{t\in D}\min_{1\le i\le d} f_i(t)$ at level zero.
Part~(a) yields the uniform law for the first passage time in the
stationary case. See also Proposition~3.8 of \cite{BDHJ18} for
scalar Gaussian processes with trend and Theorem~3.3 of \cite{DHJR}
for the first passage of correlated Brownian motion with drift into
an orthant. For joint limits involving the first passage time and
the maximum of Brownian motion see \cite{KP1993}.
In \Cref{cor:passage} the first passage time refers to the original
threshold. The higher level $y/u$ of $Y_u$ may first be exceeded
after $xr_u$ even if $\tau_u\le xr_u$. For $a=c=\bm0$ see also
Lemma~1 and the estimates for pairs of blocks in Appendix~A.4
of \cite{INS2026}.

\paragraph{Locally additive fields.}
Theorem~2.4 of \cite{IK2025} allows mixed regimes. Its assumption
(A2.1) includes lower-order matrix terms and bilinear cross terms,
with a sum of lag terms over the parameter directions. In
\eqref{eq:216} both $A_r$ and $V_r$ may depend jointly on the
coordinates of their respective arguments, subject to the homogeneity
conditions in \Cref{ass:2}. For a related integral over the set
of maximum variance in the scalar case see Theorem~2.1 of
\cite{DeP25}. As in Lemma~5.3 of \cite{IK2025}, we bound
a joint excursion by an excursion of the
average of the field at two points. By \eqref{eq:239} the fraction
of indices crossing a block boundary under displacement $g$ is at
most $\min(1,\|g\|_1/B)$. This count includes adjacent blocks,
treated separately in Remark~5.4 of \cite{IK2025}.

\paragraph{Conditioning and weakly binding coordinates.}
For the conditioning argument see Lemma~4.7 of \cite{DHW2020}
and Lemma~5.2 of \cite{DHM2026}. For stationary fields, Theorem~2.3
and Remark~2.4(i)--(ii) of \cite{DHM2026} retain the full point
probability and restrict the limiting field to $I$. For more general
functionals see Lemma~1 and, under assumption (F4) on the constant
coordinates, Corollary~5 in Appendix~B of \cite{INS2026}.
For the affine trend in \eqref{eq:53} the factor in
\eqref{eq:101} is $c_K(h)$ with
$h=a_K-\Sigma_{KI}\Sigma_{II}^{-1}a_I$. By \Cref{lem:21} this factor
cancels in the block ratio, even when $h\ne\bm0$.

The cross-covariances at distinct times matter even when the
coordinates are independent at each fixed time. To see this, let
$Z,W$ be independent standard normal random variables, take
$b=(1,0)^\top$ and set
\[
 X(t)=\frac{1}{1+t^2}\begin{pmatrix}Z+tW\\ tZ-W\end{pmatrix},
 \qquad t\in[0,1].
\]
Then $\Sigma(t)=\Id_2/(1+t^2)$, $I=\{1\}$ and $K=\{2\}$.
Since $X_1(t)=Z-tX_2(t)$, for $u>0$ we have
\[
 \{\exists t\in[0,1]:X(t)>ub\}=\{Z>u,\ W<Z\}.
\]
Indeed, a crossing requires $Z>u$ and $W<tZ\le Z$. Conversely,
take $t=0$ if $W<0$. For $0\le W<Z$ we have $X_1(W/Z)=Z>u$
and $X_2(t)>0$ immediately to the right of $W/Z$.
By symmetry $\pk*{W\ge Z>u}=\Psi(u)^2/2$ and hence we obtain
\[
 \frac{\pk*{\exists t\in[0,1]:X(t)>ub}}{\pk*{X(0)>ub}}
 =2-\Psi(u).
\]
Replacing $X_2$ by an independent copy of $X_1$ preserves both
marginal covariance functions and every one-point law. The new
covariance is $(1+st)\Id_2/((1+t^2)(1+s^2))$. Thus \eqref{eq:216}
holds with $\alpha=\beta=2$ and $A(t)=V(t)=t^2\Id_2/2$.
The smooth coefficients ensure \eqref{eq:219}. The limiting process
in \eqref{eq:220} is $tW-t^2$, and by \eqref{eq:49} the ratio tends
to $\E*{e^{(W_+)^2/4}}=(1+\sqrt2)/2$.
For the original process the $II$ expansion is unchanged, whereas
$R_{12}(t,s)=(s-t)/((1+t^2)(1+s^2))$ is only $O(u^{-1})$ on the
scale $t,s=O(u^{-1})$. In fact, for $t_s=s/u$ both $h_u(s)$ and
the covariance in \eqref{eq:weak-block} tend to $-s$. Thus replacing
$o(u^{-1})$ by $O(u^{-1})$ in the $IK$ condition of \eqref{eq:216}
would invalidate \eqref{eq:49}.
\section{Pickands constants and related functionals}\label{sec:18}

The integral in \eqref{eq:221} averages over the levels crossed by
the tangent field on a fixed block. To pass to the constants per unit
volume in \eqref{eq:212}, \eqref{eq:214} and \eqref{eq:56}, we
average over translations of the block. The same averaging identity
yields two expectation representations and relates the corresponding
estimators by conditional expectation. We apply these results to several excursion
functionals. In Section~\ref{sec:PS} we specialise to fractional Brownian
motion and study Pickands' constant as a function of $\alpha$.

\subsection{A shift-invariant path measure}\label{sec:19}

We relabel the $m=|I|$ essential coordinates and write $w$ for
$w_I\in(0,\infty)^m$. For $\alpha_j\in(0,2]$, $1\le j\le\nu$,
set $\lambda^{1/\alpha}t=(\lambda^{1/\alpha_j}t_j)_{j=1}^\nu$.
Let $S:\R^\nu\to\R^{m\times m}$ be continuous and suppose that
\[
 S(-t)=S(t)^\top,\qquad S(\lambda^{1/\alpha}t)=\lambda S(t)
 \quad(\lambda>0),\qquad w^\top S(t)w>0\quad(t\ne0).
\]
Let $\mathcal Y(t), t\in\R^\nu$, be a centred Gaussian field
with covariance kernel
\begin{equation}\label{eq:84}
 R(t,s)=S(t)+S(-s)-S(t-s).
\end{equation}
We use its continuous version, whose existence is shown in
Appendix~\ref{app:4}. For $D\in\R^{m\times\nu}$ with $D^\top w=\bm0$ set
\begin{equation}\label{eq:85}
 G(t)=\mathcal Y(t)-S(t)w-Dt,\qquad a_w=\prod_{i=1}^m w_i.
\end{equation}
Then $G(0)=\bm0$ almost surely. On $\cC=C(\R^\nu,\R^m)$ with the
Borel $\sigma$-field of locally uniform convergence define
\begin{equation}\label{eq:86}
 \mu(A)=a_w\int_{\R^m}e^{w^\top x}\pk*{G-x\in A} dx.
\end{equation}
This is the path measure of \cite{Hashorva2026Particles} in additive
coordinates. Exponentiating each coordinate sends $G_i-x_i$ to
$r_i e^{G_i}$ with $r_i=e^{-x_i}$ and transforms $a_w e^{w^\top x}dx$
into $\prod_{i=1}^m w_i r_i^{-w_i-1}dr_i$.

For $f\in\cC$ write $(\theta_h f)(t)=f(t+h)$ and set
\begin{equation}\label{eq:87}
 \cD(f)=\{t\in\R^\nu:f(t)>\bm0\},\qquad J(f)=\Leb_\nu(\cD(f)),\qquad
 \cS(f)=\int_{\R^\nu}e^{w^\top f(t)} dt.
\end{equation}
Thus for every nonempty compact $K\subset\R^\nu$ we have
$\cH(G;K)=\mu\{f:\cD(f)\cap K\ne\varnothing\}$ by \eqref{eq:221}.
As in the proof of \Cref{fact:1}, let $E=(E_1,\ldots,E_m)^\top$ have
independent exponential coordinates of respective rates $w_1,\ldots,w_m$.
Here we take $E$ independent of $\mathcal Y$.
We set
\begin{equation}\label{eq:88}
 U(t)=G(t)+E,\qquad A_0=\{f\in\cC:f(0)>\bm0\}.
\end{equation}

\begin{proposition}\label{prop:2}
The measure $\mu$ is $\sigma$-finite. For $h\in\R^\nu$,
$y\in\R^m$ and Borel $A\subseteq\cC$ we have
\[
 \mu(\theta_h^{-1}A)=\mu(A),\qquad \mu(A+y)=e^{-w^\top y}\mu(A).
\]
For nonempty compact $K_i\subset\R^\nu$ and $y\in\R^m$ we have
\[
 \mu\bigl\{f:\sup_{t\in K_i} f_i(t)>y_i,\quad 1\le i\le m\bigr\}<\infty.
\]
The restriction of $\mu$ to $A_0$ satisfies
\begin{equation}\label{eq:89}
 \mu(A_0)=1,\qquad \mu(A\cap A_0)=\pk*{U\in A}.
\end{equation}
Almost surely $0<\cS(G)<\infty$, $0<J(U)<\infty$ and
$\cD(G-x)$ is bounded for every $x\in\R^m$.
\end{proposition}

\subsection{A common representation theorem}

In what follows $K$ denotes a nonempty compact subset of $\R^\nu$,
$L$ a real level and $J$ the sojourn time in \eqref{eq:87}.
For each $K$ let $\Gamma_K$ be a Borel functional on $\cC$ and set
$A_K=\{f\in\cC:\Gamma_K(f)>L\}$.
For all such $K,K'$ and $h\in\R^\nu$ assume that
\begin{align}
 K\subseteq K'&\ \Longrightarrow\ A_K\subseteq A_{K'},\label{eq:90}\\
 f\in A_{K+h}&\ \Longleftrightarrow\ \theta_h f\in A_K,\label{eq:91}\\
 f\in A_K&\ \Longrightarrow\ \cD(f)\cap K\ne\varnothing.\label{eq:92}
\end{align}
By \eqref{eq:90} and \eqref{eq:91},
$A_\infty=\bigcup_{n=1}^\infty A_{[-n,n]^\nu}$ is shift-invariant.
For a path $f$, the radial volume of $A_\infty$ is
\begin{equation}\label{eq:93}
 \mathcal R_{\Gamma,L}(f)
 =a_w\int_{\R^m}e^{w^\top x}\ind_{\{f-x\in A_\infty\}} dx.
\end{equation}
For $Q_T=[0,T]^\nu$, $T>0$, set
\begin{equation}\label{eq:94}
 H_{\Gamma,L}(T)
 =a_w\int_{\R^m} e^{w^\top x}
       \pk*{\Gamma_{Q_T}(G-x)>L} dx
 =\mu(A_{Q_T}).
\end{equation}

For $G$ and $U=G+E$ as in \eqref{eq:85} and \eqref{eq:88}, set
\[
 \eta=\frac{\ind_{\{U\in A_\infty\}}}{J(U)},\qquad
 \xi=\frac{\mathcal R_{\Gamma,L}(G)}{\cS(G)}.
\]

\begin{theorem}\label{thm:8}
Under the assumptions of Section~\ref{sec:19} and \eqref{eq:90}--\eqref{eq:92}
the limit below exists and satisfies
\begin{equation}\label{eq:95}
 \cH_{\Gamma,L}
 =\lim_{T\to\infty}\frac{H_{\Gamma,L}(T)}{T^\nu}
 =\E*{\eta}=\E*{\xi}<\infty.
\end{equation}
It is positive if and only if $\pk*{U\in A_\infty}>0$. Moreover, we have
\begin{equation}\label{eq:constants-DY-moments}
 \E*{\eta\mid\xi}=\xi,\qquad \E*{\xi^p}<\infty,\quad p>0.
\end{equation}
If $\cH_{\Gamma,L}>0$, then $\Var(\xi)<\Var(\eta)$, where
$\Var(\eta)$ may be infinite.
\end{theorem}

Before truncation and discretisation, $\eta$ and $\xi$ are unbiased
estimators of $\cH_{\Gamma,L}$. The estimator $\xi$ is of Dieker--Yakir
type, see Theorem~1 of \cite{DY2014} for the scalar supremum.
For the Brownian supremum with $m=\nu=1$, $w=1$, $S(t)=|t|$, $D=0$
and $L=0$, we have $\Var(\eta)=\infty$, see
Appendix~\ref{app:constants-moments}.

For comparison, the classical estimator at $T>0$ is
\[
 \frac{a_w}{T^\nu}\int_{\R^m}e^{w^\top x}
       \ind_{\{\Gamma_{Q_T}(G-x)>L\}} dx.
\]
It has expectation $H_{\Gamma,L}(T)/T^\nu$ and finite variance by
\eqref{eq:92} and Fernique's theorem \cite{Fernique1970PS}.
For the supremum of the fractional Brownian process in \eqref{eq:4},
its variance tends to infinity as $T\to\infty$, see \eqref{eq:PS-logvar}.

For $\nu=1$, $I=\{1,\ldots,d\}$ and $\Gamma_K$ depending only on
the restriction to $K$, \eqref{eq:94} is $a_w$ times the finite-window
integral in (12) of \cite{INS2026} for the corresponding tangent process.
In general, weakly binding and strictly slack coordinates enter that formula
as constant paths. Their omission for a given functional requires
justification, as do the local approximation and the bounds for
joint excursions of the original field.

\subsection{Examples}

Write $J=J(U)=\int_{\R^\nu}\ind_{\{U(t)>\bm0\}} dt$.

\paragraph{Supremum and sojourn.}
For $\Gamma_K(f)=\sup_{t\in K}\min_{1\le i\le m} f_i(t)$ and $L=0$ we have
$U\in A_\infty$ almost surely since $U(0)=E>\bm0$.
For $\Gamma_K(f)=\int_K\ind_{\{f(t)>\bm0\}} dt$ and $L\ge0$
the event $\{U\in A_\infty\}$ is $\{J>L\}$. Applying \eqref{eq:95}
and integrating over $L$ by Tonelli's theorem, we obtain
\begin{equation}\label{eq:96}
 \cH_{\rm sup}=\E*{J^{-1}},\qquad
 \cH_{{\rm soj},L}=\E*{\frac{\ind_{\{J>L\}}}{J}},\qquad
 \int_0^\infty\cH_{{\rm soj},L} dL=1.
\end{equation}
For $L>0$ we have $\pk*{J>L}>0$ by continuity of $G$ and independence
of the exponential vector $E$. Since $\ind_{\{J>L\}}/J\le1/L$,
\Cref{thm:8} yields
\[
 \Var(\xi)<\Var\left(\frac{\ind_{\{J>L\}}}{J}\right)
 \le \frac{\cH_{{\rm soj},L}}{L}-\cH_{{\rm soj},L}^2.
\]
For the supremum, $H_{\Gamma,0}(T)=\cH(G;Q_T)$ by \eqref{eq:221}.
Setting $y_i=e^{w_i x_i}$ in \eqref{eq:93} yields
\[
 \mathcal R_{{\rm sup},0}(f)
 =\Leb_m\left(\bigcup_{t\in\R^\nu}
              \prod_{i=1}^m(0,e^{w_i f_i(t)})\right).
\]

For the stationary field in \eqref{eq:214} take $S(t)=(V_*(t))_{II}$
and $D=0$. Homogeneity follows from \Cref{rem:stationary-scales}.
Stationarity implies $S(-t)=S(t)^\top$ and \eqref{eq:84} is the limiting
covariance of the rescaled increments from the origin.
We have $\diag(w)S(t)\diag(w)=V_{*,w}(t)$ and the coordinates of
$\diag(w)E$ are independent standard exponentials.
Substituting $y=\diag(w)x$ in \eqref{eq:94} yields
$\cH_{V_{*,w}}=\cH_{\rm sup}$ and identifies $\cH_{{\rm soj},L}$
with the Berman function at $L$ in (13) and (18) of \cite{DHM2026}
on the essential coordinates.
In particular, for $\nu=1$ and $S(t)=S_\alpha(t,V_{II})$ we obtain
$\cH_{\alpha,V_w}(T)=H_{\Gamma,0}(T)$ for the supremum and
$\cH_{\alpha,V_w}=\cH_{\rm sup}$ in \eqref{eq:212}.

In the regime \eqref{eq:225} of \Cref{thm:4}, take
$S(t)=[V(t)]_{II}$ and $Dt=td_c$. Then $w^\top d_c=0$, since
$d_c\ne\bm0$ requires $\alpha=2<\beta$ and $\kappa=0$.
For any $t_1,\ldots,t_n\in\R$ choose
$h\ge0$ such that $h+t_j\ge0$ for $1\le j\le n$. The increments
$W(h+t_j)-W(h)$ have covariance \eqref{eq:84}, independently
of $h$. Thus the two-sided process exists and the restriction of
$G$ to $[0,\infty)$ has the law of $Z_c$. Comparing
\eqref{eq:221} with \eqref{eq:94} for the supremum yields
\[
 \cH(Z_c;[0,T])=H_{\Gamma,0}(T),\qquad
 \cH_{V,c}=\cH_{\rm sup}.
\]

\paragraph{Integral functionals.}
Let $\psi:\R^m\to[0,\infty)$ be Borel and locally bounded, with
$\psi(z)=0$ if $\min_{1\le i\le m} z_i\le0$. Set
\[
 \Gamma_K(f)=\int_K\psi(f(t)) dt,\qquad
 B_\psi=\int_{\R^\nu}\psi(U(t)) dt.
\]
By \Cref{prop:2}, $\psi(U)$ vanishes outside a bounded set almost
surely. It is bounded there by continuity of $U$ and local boundedness
of $\psi$. Hence $B_\psi<\infty$ almost surely and \eqref{eq:95} yields
\begin{equation}\label{eq:97}
 \cH_{\psi,L}=\E*{\frac{\ind_{\{B_\psi>L\}}}{J}},\qquad L\ge0.
\end{equation}
Integrating \eqref{eq:97} over $L\ge0$ and applying
\eqref{eq:170} below with $\Phi(f)=\psi(f(0))$, we obtain by
Tonelli's theorem and \eqref{eq:89}
\begin{equation}\label{eq:226}
 \int_0^\infty\cH_{\psi,L} dL
 =\E*{\frac{B_\psi}{J}}=\E*{\psi(E)}
 =a_w\int_{(0,\infty)^m}\psi(x)e^{-w^\top x} dx,
\end{equation}
also for infinite expectations. For the common positive area,
$\psi(z)=(\min_{1\le i\le m} z_i)_+$, the integral in \eqref{eq:226}
equals $(\sum_{i=1}^m w_i)^{-1}$ since $\min_{1\le i\le m} E_i$ is exponential
with rate $\sum_{i=1}^m w_i$.

\paragraph{Choquet functionals.}
Let $\mathfrak c$ be a translation-invariant monotone capacity on
Borel subsets of $\R^\nu$, finite on bounded sets and zero on the
empty set, for instance $\mathfrak c(A)=\Leb_\nu(A)^\delta$,
$\delta\ge1$ \cite{INS2026}. For $\psi$ as above suppose that
\[
 \Gamma_K(f)=\int_0^\infty
       \mathfrak c\bigl(\{t\in K:\psi(f(t))>v\}\bigr) dv
\]
is Borel for each nonempty compact $K$. Define $\Gamma_{\R^\nu}(f)$
as the increasing limit of $\Gamma_{[-n,n]^\nu}(f)$. Almost surely
$\psi(U)$ is bounded and vanishes outside the bounded set $\cD(U)$.
Once the cube contains $\cD(U)$, the integral stabilises at its
finite value over $\R^\nu$. Thus \eqref{eq:95} yields
\begin{equation}\label{eq:98}
 \cH_{\mathfrak c,\psi,L}
 =\E*{\frac{\ind_{\{\Gamma_{\R^\nu}(U)>L\}}}{J}},\qquad L\ge0.
\end{equation}

\paragraph{Parisian persistence.}
For a nonempty compact $F\subset\R^\nu$ set
\[
 \Gamma_{K;F}(f)=\sup_{t\in K}\inf_{s\in F}\min_{1\le i\le m} f_i(t+s),
 \qquad L=0.
\]
If $0\in F$, then \eqref{eq:92} holds. Otherwise choose $s_0\in F$
and use $\Gamma_{K;F}=\Gamma_{K+s_0;F-s_0}$. By shift invariance of
$\mu$, the finite-window constants for $F$ and $F-s_0$ coincide.
It follows from \eqref{eq:95} that
\begin{equation}\label{eq:99}
 \cH_{{\rm Par},F}
 =\E*{\frac{\ind_{\{\exists t\in\R^\nu:\ t+F\subseteq\cD(U)\}}}{J}}.
\end{equation}
Independence of the exponential shifts implies that
\[
 \pk*{F\subseteq\cD(U)\mid G}
 =\exp\left(-\sum_{i=1}^m w_i\Bigl(-\min_{s\in F}G_i(s)\Bigr)_+\right)>0.
\]
If $\cD(U)$ contains $t+F$, then $J>\Leb_\nu(F)$. Indeed, since
$\cD(U)$ is open, it contains a ball centred at a point of $t+F$
with maximal first coordinate. At least half of this ball lies outside $t+F$.
Comparing \eqref{eq:99} with \eqref{eq:96} yields
\[
 0<\cH_{{\rm Par},F}\le\cH_{{\rm soj},\Leb_\nu(F)}
 \le\cH_{\rm sup},
\]
with equality throughout for singletons.
\subsection{Properties of Pickands' constant in the scalar case}\label{sec:PS}

We return to Pickands' constant in \Cref{prop:scalar-H}.
For the process $W_\alpha$ in \eqref{eq:4} the representations in
\eqref{eq:95} take particularly simple forms.

Taking $m=\nu=1$, $w=1$, $D=0$ and $S(t)=|t|^\alpha$ in
\eqref{eq:85}, we have $G=W_\alpha$ in distribution. Let $E$ be
a unit exponential random variable independent of $W_\alpha$ and set
\[
 J=\int_\R\ind_{\{W_\alpha(t)+E>0\}} dt .
\]
Combining \eqref{eq:95} and \eqref{eq:96}, we obtain
\begin{equation}\label{eq:PS-DY}
 \cH_\alpha=\E*{J^{-1}}
 =\E*{\frac{\sup_{t\in\R}e^{W_\alpha(t)}}
                {\displaystyle\int_\R e^{W_\alpha(t)} dt}} .
\end{equation}
The first expectation is Berman's function
$\mathcal B_\alpha(x)=\E*{\ind_{\{J>x\}}/J}$ at $x=0$,
see \cite{Berman1992,debicki2019approximation,DHM2024Berman}.
The second is the Dieker--Yakir representation in
Theorem~1 of \cite{DY2014}. We denote the ratio in this expectation
by $\xi_\alpha$.

\subsubsection*{Comparison and bounds}
For a fixed $\alpha$, multiplying the variogram of $\sqrt2 B_{\alpha/2}$
by a positive constant amounts to a change of time. More generally,
an ordering of the variograms implies an ordering of the corresponding
Pickands constants.

Let $X(t), t\in\R$, be a centred Gaussian process with continuous
sample paths and stationary increments. Set
\[
 \gamma_X(t)=\Var(X(t)-X(0)),\qquad
 Z_X(t)=X(t)-\tfrac12\Var(X(t)).
\]
For a nonempty compact set $K\subset\R$ we set
\[
 \cH(Z_X;K)=\E*{\sup_{t\in K}e^{Z_X(t)}}.
\]
We define the \emph{generalised Pickands constant}
(see \cite{Deb02,Debicki2006GPC,DEH2017GPC}) by
\[
 \cH(Z_X)=\lim_{T\to\infty}\frac{\cH(Z_X;[0,T])}{T}.
\]
For the following comparison see the proof of Theorem~3.1 of
\cite{DH2020PS} and Theorem~2.10 of \cite{DHN}.

\begin{proposition}\label{prop:PS-comparison}
Let $X$ and $Y$ be centred Gaussian processes with continuous
sample paths and stationary increments, and let $K\subset\R$ be
nonempty and compact. If
$\gamma_X(t-s)\le\gamma_Y(t-s)$ for all $s,t\in K$, then we have
\[
 \cH(Z_X;K)\le\cH(Z_Y;K).
\]
In particular, if $\gamma_X(t)\le\gamma_Y(t)$ for all $t\in\R$, then
$\cH(Z_X)\le\cH(Z_Y)$.
\end{proposition}

The finite-dimensional comparison in the proof of Theorem~3.1 of
\cite{DH2020PS} uses Slepian's inequality for auxiliary vectors
with equal marginal variances. It requires the ordering of the
variograms only on differences of points of the finite set.
Taking increasing finite subsets with union dense in $K$ yields
the assertion by monotone convergence.
There is no need to assume $X(0)=Y(0)=0$. Indeed, tilting by
$e^{Z_X(0)}$ yields $\cH(Z_X;K)=\cH(Z_{X-X(0)};K)$
by \eqref{PS-tilt} below, and similarly for $Y$.
By \Cref{prop:PS-comparison}, $\cH(Z_Y;K)$, and hence $\cH(Z_Y)$,
depends on $Y$ only through its variogram. In particular,
applying the proposition to $Y(\cdot+h)$ and $Y$ yields
\[
 \cH(Z_Y;K+h)=\cH(Z_Y;K),\qquad h\in\R.
\]
Translation invariance, subadditivity and local boundedness
by Fernique's theorem imply that the limit defining $\cH(Z_Y)$
exists and is finite, although it may be zero.

For instance, let $\alpha\in(0,2]$ and $0<a\le b$. If
$2a|t|^\alpha\le\gamma_X(t)\le 2b|t|^\alpha$ for all $t\in\R$, then we have
\[
 a^{1/\alpha}\cH_\alpha\le\cH(Z_X)\le b^{1/\alpha}\cH_\alpha .
\]
Indeed, by self-similarity, the functional on $[0,T]$ corresponding
to $\sqrt{2a}B_{\alpha/2}$ equals $\cH_\alpha(a^{1/\alpha}T)$,
and similarly for $b$.

For different values of $\alpha$ the variograms $2|t|^\alpha$ cross
at $|t|=1$. Thus \Cref{prop:PS-comparison} does not allow a direct
comparison of the corresponding constants on the whole line.
On $[0,1]$, however, $\cH_\alpha(1)$ is non-increasing in $\alpha$.
We shall use comparison on both bounded and unbounded intervals
in Appendix~\ref{app:PS-zero}, where we prove \Cref{thm:PS-zero} below.

For bounds on $\cH_\alpha$ see
\cite{Shao1996,DMR2003,BMNZ2018,debicki2019approximation}.

The first lower bound in \Cref{prop:PS-lower} appears in
\cite{debicki2019approximation}. The second follows from
Corollary~1 of \cite{Harper2017}, where no numerical value of $\alpha_0$
is specified.

\begin{proposition}\label{prop:PS-lower}
For $0<\alpha\le2$ we have
\[
 \cH_\alpha\ge\frac{\Gamma(1/\alpha)}{4\Gamma(2/\alpha)}.
\]
There exists $\alpha_0>0$ such that for all $0<\alpha<\alpha_0$
we have the sharper bound
\[
 \cH_\alpha\ge\frac{(1.1527)^{1/\alpha}}{\Gamma(1/\alpha)}.
\]
\end{proposition}

For the first bound, applying Jensen's inequality in \eqref{eq:PS-DY} yields
$\cH_\alpha\ge1/\E*{J}$. Conditioning on $W_\alpha(t)$, we obtain
\[
 \E*{J}
 =\int_\R\pk*{W_\alpha(t)+E>0} dt
 =2\int_\R\Psi\bigl(\sqrt{|t|^\alpha/2}\bigr) dt
 =\frac{4\Gamma(2/\alpha)}{\Gamma(1/\alpha)},
\]
where the last equality follows by integration by parts and the
duplication formula for $\Gamma$.

\begin{proposition}\label{prop:PS-upper}
For $0<\alpha<1$ we have
\begin{equation}\label{eq:bound-small-fbm}
 \cH_\alpha\le(\alpha\ln 2)
       \left(\frac{\alpha e^3}{2}\right)^{1/\alpha}.
\end{equation}
For $1<\alpha<2$ we have
\[
 \cH_\alpha\le
 \alpha\left(\frac{2}{\alpha-1}\right)^{1-1/\alpha}.
\]
\end{proposition}

The comparison on dyadic grids in the proof of \Cref{PS-finite}
yields \eqref{eq:bound-small-fbm}. For upper bounds
in terms of the expected maximum of fractional Brownian motion see
Lemma~4 of \cite{Shao1996} and Corollary~3(b) of the unrefereed
note \cite{SmallFBM}.

For $1<\alpha<2$ we use Brownian comparison, see also
\cite{DebickiKisowski2008} and Theorem~1 of \cite{Shao1996}.
Since $|t-s|^\alpha\le T^{\alpha-1}|t-s|$ for $s,t\in[0,T]$,
\Cref{prop:PS-comparison} and Brownian scaling imply
$\cH_\alpha(T)\le\cH_1(T^\alpha)$. For a standard normal random
variable $N$ and $z=\sqrt{T/2}$, the reflection principle and
integration by parts yield
\[
 \cH_1(T)=(T+2)(1-\Psi(z))+2z\varphi(z)
 =T+2-2\E*{(N-z)_+^2}\le T+2 .
\]
By \eqref{eq:5} we have $\cH_\alpha\le(T^\alpha+2)/T$.
Taking $T=(2/(\alpha-1))^{1/\alpha}$ proves the bound.

\subsubsection*{Behaviour near \texorpdfstring{$\alpha=0$ and $\alpha=1$}{alpha = 0 and alpha = 1}}

\paragraph{Small Hurst index.}
Theorem~1 of \cite{Shao1996} implies that
\[
 \lim_{\alpha\downarrow0}\frac{\alpha\ln\cH_\alpha}{\ln\alpha}=1.
\]
The same limit holds for $(c\alpha)^{1/\alpha}$ in place of
$\cH_\alpha$ for every $c>0$. The following theorem determines
the limit of $\cH_\alpha^\alpha/\alpha$.
Its proof is given in Appendix~\ref{app:PS-zero}.

\begin{theorem}\label{thm:PS-zero}
For Pickands' constant \(\cH_\alpha\) we have
\begin{equation}\label{eq:PS-zero}
 \lim_{\alpha\downarrow0}\bigl(\Gamma(1/\alpha)\cH_\alpha\bigr)^{\alpha}
 =\frac{e^2}{2}.
\end{equation}
\end{theorem}

Since $\lim_{\alpha\downarrow0}\alpha\Gamma(1/\alpha)^\alpha=e^{-1}$ by Stirling's
formula, \eqref{eq:PS-zero} is equivalent to
\[
 \lim_{\alpha\downarrow0}\frac{\cH_\alpha^\alpha}{\alpha}
 =\frac{e^3}{2}.
\]
The corresponding upper bound follows directly from \Cref{prop:PS-upper}.
The main difficulty is to obtain the matching lower bound when
passing from a finite interval to the whole line.

\Cref{thm:PS-zero} also improves the second bound in
\Cref{prop:PS-lower}. Indeed, for every $0<c<e^2/2$ there exists
$\alpha_c>0$ such that
\[
 \cH_\alpha\ge\frac{c^{1/\alpha}}{\Gamma(1/\alpha)},
 \qquad 0<\alpha<\alpha_c.
\]
This lower bound fails at $c=e^2/2$. Indeed, \eqref{eq:bound-small-fbm}
and Stirling's formula yield
\[
 \frac{\Gamma(1/\alpha)\cH_\alpha}{(e^2/2)^{1/\alpha}}
 \le \bigl(\sqrt{2\pi}\ln 2+o(1)\bigr)\alpha^{3/2}
 \longrightarrow0,\qquad \alpha\downarrow0.
\]

\paragraph{The Brownian case.}
A perturbation expansion about Brownian motion in
\cite{DRW2017PS} led to the prediction that the coefficient of
$\alpha-1$ in the expansion of $\cH_\alpha$ at $\alpha=1$ is
$-\gamma_{\rm E}$, where $\gamma_{\rm E}$ is the Euler--Mascheroni constant.
For fixed $T>0$, an integral formula for the derivative of
$\cH_{2H}(T)$ with respect to $H$ at $H=1/2$ is derived in
Theorem~3.2 of \cite{BDR2022PS}. In Remark~3.5 of \cite{BDR2022PS}
it is reported that this derivative, divided by $T$, tends to
$-2\gamma_{\rm E}$ as $T\to\infty$. As pointed out there,
differentiating Pickands' constant requires taking the limits in the
opposite order.

\begin{figure}[!ht]
 \centering
 \resizebox{0.81\textwidth}{!}{\input{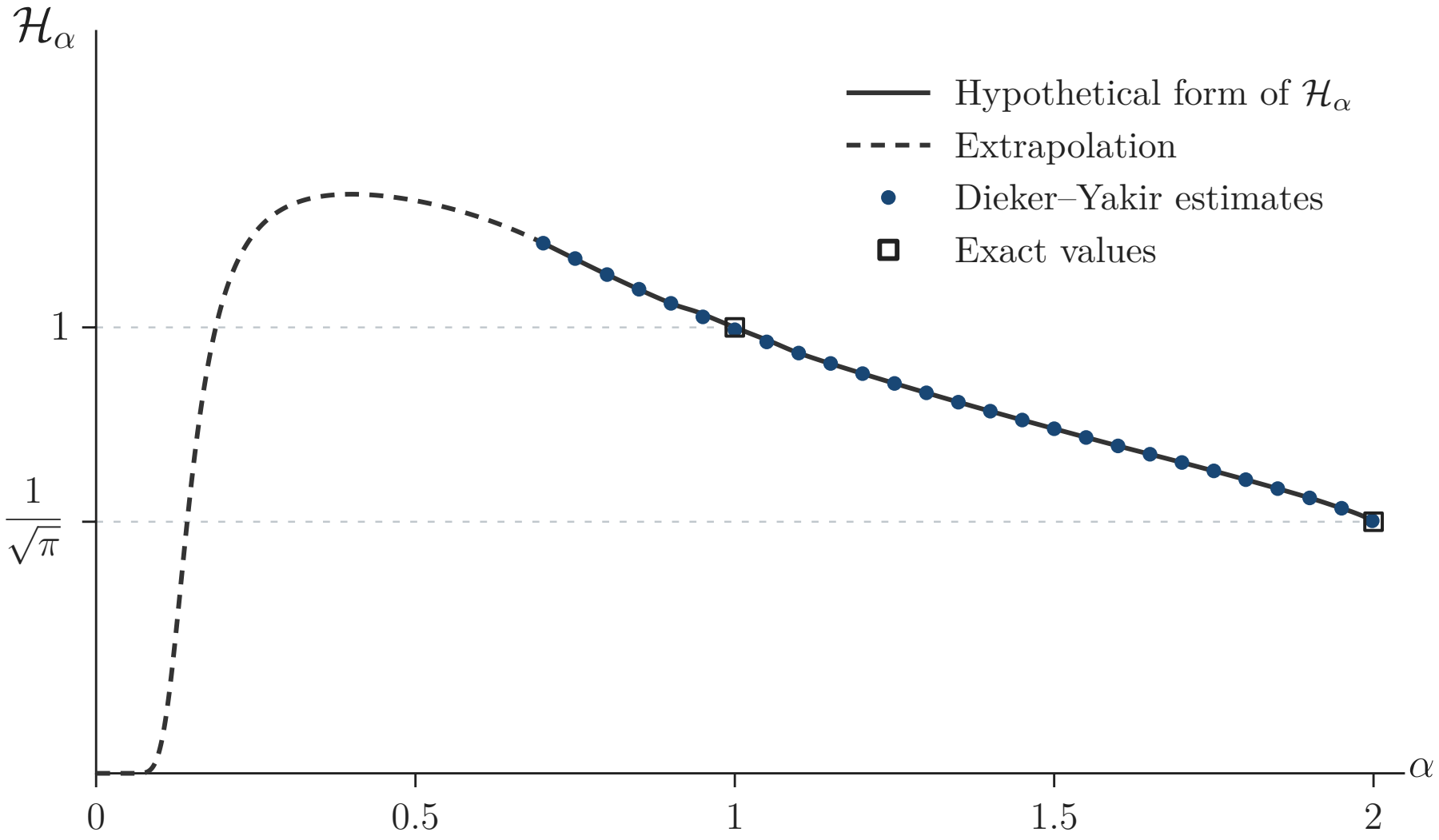}}
 \caption{A hypothetical form of Pickands' constant. The curve
 respects the asymptotics as $\alpha\downarrow0$, the values
 $\cH_1=1$, $\cH_2=1/\sqrt\pi$, and the derivative
 $\cH'_1=-\gamma_{\rm E}$. Dots are the estimates reported in
 Appendix~B of \cite{DY2014}. The dashed extrapolation below
 $\alpha=0.7$ is proportional to the bound in \eqref{eq:bound-small-fbm}
 near zero.}
 \label{fig:PS-profile}
\end{figure}

In Appendix~\ref{app:PS-brownian} we evaluate the limit in
(3.3) of \cite{BDR2022PS} analytically and justify the interchange
of limits. Primes denote differentiation with respect to $\alpha=2H$.
Figure~\ref{fig:PS-profile} illustrates the result.

\begin{theorem}\label{thm:PS-first}
Pickands' constant is differentiable at $\alpha=1$ and
\[
 \cH'_1=\lim_{T\to\infty}\frac{\cH'_1(T)}{T}=-\gamma_{\rm E}.
\]
\end{theorem}

\subsubsection*{Simulation of Pickands' constant}
Set $\Xi_\alpha(T)=\sup_{t\in[0,T]}e^{W_\alpha(t)}$. The classical
estimator $\Xi_\alpha(T)/T$ has mean $\cH_\alpha(T)/T\to\cH_\alpha$,
see also \cite{DMR2003,DY2014}. We have $\E*{\Xi_\alpha(T)^2}\ge\E*{e^{2W_\alpha(T)}}=e^{2T^\alpha}$,
whereas self-similarity of $B_{\alpha/2}$ yields
\[
 \E*{\Xi_\alpha(T)^2}
 \le e^{2T^\alpha}\E*{\sup_{t\in[0,T]}
             e^{2\sqrt2 B_{\alpha/2}(t)-4t^\alpha}}
 =e^{2T^\alpha}\cH_\alpha(2^{2/\alpha}T).
\]
Since $\cH_\alpha(T)\sim T\cH_\alpha$, it follows that
\begin{equation}\label{eq:PS-logvar}
 \lim_{T\to\infty}\frac{\ln\Var(\Xi_\alpha(T)/T)}{T^\alpha}=2 .
\end{equation}

For the unbiased estimators in \eqref{eq:PS-DY}, \Cref{thm:8} yields
\[
 \E*{J^{-1}\mid\xi_\alpha}=\xi_\alpha,\qquad
 \Var(\xi_\alpha)<\Var(J^{-1}),\qquad 0<\alpha\le2.
\]
For $\alpha=1$, Appendix~\ref{app:constants-moments} gives
\[
 \E*{J^{-p}}=\frac{\Gamma(3-2p)}{\Gamma(3-p)},\qquad 0<p<3/2,
\]
and $\E*{J^{-p}}=\infty$ for $p\ge3/2$. In particular,
$\Var(J^{-1})=\infty$ at $\alpha=1$. By \eqref{eq:constants-DY-moments},
$\E*{\xi_\alpha^p}<\infty$ for all $p>0$ and $0<\alpha\le2$.
For $0<\alpha<2$ see also Theorem~2.3 of \cite{BisewskiJasnovidov2025}.

For $0<T\le\infty$ and $\delta>0$ let $\xi_\alpha^\delta(T)$ denote
the ratio in \eqref{eq:PS-DY} on $[-T,T]\cap\delta\mathbb Z$, with
the integral replaced by $\delta$ times the corresponding sum.
Set $\cH_\alpha^\delta=\E*{\xi_\alpha^\delta(\infty)}$.
For $0<\alpha<2$, Theorems~2.1 and~2.4 of \cite{BisewskiJasnovidov2025}
give, for some $c>0$,
\[
 \sup_{0<\delta\le1}
 \bigl|\E*{\xi_\alpha^\delta(T)}-\cH_\alpha^\delta\bigr|
 =O(e^{-cT^\alpha}),\qquad T\to\infty.
\]
As $\delta\downarrow0$, the discretisation error
$\cH_\alpha-\cH_\alpha^\delta$ is $O(\delta^{\alpha/2})$ for
$0<\alpha\le1$ and $O(\delta^{\alpha/2}|\ln\delta|^{1/2})$
for $1<\alpha<2$. For small $\alpha$ both bounds decrease slowly.
\clearpage
\appendix
\section{Proof of the multidimensional Pickands lemma}\label{app:tools}

\subsection{A bound for the conditioning integral}

Let $\chi_n=\eta_n+\mu_n$ be Gaussian fields on a nonempty compact
set $D\subset\R^\nu$ with values in $\R^m$, where $\eta_n$ is centred
and $\mu_n$ deterministic. Write $\|\cdot\|_\infty$ for the supremum
over $D$ of the absolute values of all entries. For $\lambda_n\in\R^m$
and continuous $C_n:D\to\R^{m\times m}$ set
\begin{equation}\label{eq:163}
 f_n(v)=e^{\lambda_n^\top v}
 \pk*{\exists s\in D:\chi_n(s)>C_n(s)v},\qquad v\in\R^m.
\end{equation}

\begin{lemma}\label{lem:17}
Suppose $0<c\le\lambda_{n,i}\le\bar c<\infty$ for all $n\in\N$ and $1\le i\le m$.
\begin{enumerate}[label=\textup{(\roman*)},leftmargin=10mm]
\item Let $\E*{\|\eta_n\|_\infty}\le A<\infty$ and
$\mu_{n,i}(s)\le r_n$ for all $s\in D$ and $1\le i\le m$, with $r_n\ge0$.
For $\rho=m(\bar c+c)$ and $\|C_n-{\Id_m}\|_\infty\le c/(2\rho)$ we have
\begin{equation}\label{eq:164}
 f_n(v)\le C_0 e^{\rho r_n-c\|v\|_1/2},\qquad
 \int_{\R^m} f_n(v) dv\le C_0(4/c)^m e^{\rho r_n},
\end{equation}
where $C_0$ depends only on $m,c,\bar c,A$.
\item If $\chi_n\Rightarrow Z$ in $C(D,\R^m)$,
$\lim_{n\to\infty}\lambda_n=\lambda$ and $\lim_{n\to\infty}C_n=\Id_m$
uniformly on $D$, then we have
\begin{equation}\label{eq:165}
 \lim_{n\to\infty}f_n(v)=e^{\lambda^\top v}
 \pk*{\exists s\in D:Z(s)>v}
\end{equation}
for almost every $v$, with a common integrable bound for all large $n$.
In particular, $\lim_{n\to\infty}\mathcal H(\chi_n;D)=\mathcal H(Z;D)$ for fixed
weights $w_I>\bm0$.
\item For any random element $Z$ of $C(D,\R^m)$ and almost every
$v\in\R^m$ we have
\[
 \pk*{M_D(Z,v)=0}=0,\qquad
 M_D(g,v)=\max_{s\in D}\min_{1\le i\le m}(g_i(s)-v_i).
\]
\end{enumerate}
\end{lemma}

\begin{proof}
\textup{(i)} Set $S_n=\|\eta_n\|_\infty$ and $a_n=\E*{S_n}<\infty$.
By Gaussianity we have
\[
 \sqrt{\Var(\eta_{n,i}(s))}=\sqrt{\pi/2}\E*{|\eta_{n,i}(s)|}
 \le\sqrt{\pi/2}a_n .
\]
Applying \eqref{eq:29} to $\pm\eta_{n,i}(s)$ indexed by $s,i$ and the sign yields
\[
 \pk*{S_n>a_n(1+t)}\le e^{-t^2/\pi},\qquad t\ge0 .
\]
This is immediate if $a_n=0$. For $a_n\le A$ integration yields
$\E*{e^{\rho S_n}}\le C_0$ uniformly in $n$.
On the event in \eqref{eq:163} we have
\[
 \lambda_n^\top v+c\|v\|_1
 \le (\bar c+c)\sum_{i=1}^m(v_i)_+
 \le \rho(S_n+r_n)+\tfrac c2\|v\|_1 ,
\]
since $\rho\|C_n-{\Id_m}\|_\infty\le c/2$.
Exponentiating and taking expectations, we obtain the first bound
in \eqref{eq:164}. The second follows by integration.

\textup{(iii)} Since $M_D(g,v+t\bm1)=M_D(g,v)-t$, for fixed $g$
the zero set meets each line parallel to $\bm1$ in exactly one point.
The assertion follows by Fubini's theorem.

\textup{(ii)} For fixed $v$, $\chi_n-(C_n-{\Id_m})v\Rightarrow Z$.
Since $M_D(\cdot,v)$ is Lipschitz, \textup{(iii)} yields \eqref{eq:165}
for almost every $v$.

By tightness, $\pk*{\|\chi_n\|_\infty\le R}>1/2$ for some $R>0$
and all $n$. Since Gaussian means are medians, $\|\mu_n\|_\infty\le R$
and hence $(S_n)$ is tight. If $a_n\to\infty$ along a subsequence, then
$S_n/a_n\to0$ in probability along it. The tail bound in \textup{(i)}
makes these ratios uniformly integrable, contradicting $\E*{S_n/a_n}=1$.
Thus $\sup_{n\in\N}a_n<\infty$, and \textup{(i)} applies for all large $n$
with $r_n=R$. For the last assertion take $C_n=\Id_m$, $\lambda_n=w_I$
and apply dominated convergence.
\end{proof}

\subsection{Conditioning at the reference point}

For any event $\mathcal A_u$ set
\[
 P_u(v)=\pk*{\mathcal A_u\mid X_I(a)=ub_{u,I}(a)-v/u},\qquad
 \lambda_u=\Gamma_u^{-1}b_{u,I}(a).
\]
Integrating against the Gaussian density as in step~\textbf{B} of
\Cref{sec:4} yields
\begin{equation}\label{eq:31}
 \frac{\pk*{\mathcal A_u}}{u^{-m}\varphi_{\Gamma_u}(ub_{u,I}(a))}
 =\int_{\R^m} e^{\lambda_u^\top v-v^\top\Gamma_u^{-1}v/(2u^2)}
 P_u(v) dv .
\end{equation}
This identity requires only $X_I(a)\sim\mathcal N_m(\bm0,\Gamma_u)$
with $\Gamma_u\succ0$.

\begin{proof}[Proof of \Cref{lem:21}]
Take $\mathcal A_u=\{\exists s\in D:X(t_s)>ub_u(t_s)\}$ in \eqref{eq:31}.
We have $\lambda_u\to w_I>\bm0$.
Since the blocks shrink and the covariance of $X$ is uniformly continuous,
$C_u\to\Id_m$ and $Q_u\to Q_0$ uniformly on $D_0$.
Dropping the constraints on $J$ and the nonpositive quadratic term
yields the integrable bound of \Cref{lem:17}\textup{(ii)} along
every sequence $u\to\infty$.

By independence of the residuals from $X_I(a)$, for fixed $v$ the
conditional excesses on $I$ and $K$, scaled only on $I$, have the joint law of
\[
 \chi_u(s)-C_u(s)v,\qquad U_{u,K}(s)-h_u(s)-Q_{u,K}(s)v/u .
\]
Uniform continuity of the paths of $X$ and uniform convergence of $Q_u$ yield
\[
 \lim_{u\to\infty}\sup_{s\in D_0}\|U_{u,J}(s)-U_{u,J}(0)\|=0
 \quad\text{almost surely}.
\]
Also $U_{u,J}(0)\Rightarrow\zeta_J$ by Gaussian regression.
On $L$ the conditional excesses
tend uniformly to $+\infty$ in probability since $(Q_0b_I)_L>b_L$.
By joint Gaussianity, tightness and \eqref{eq:weak-block},
$(\chi_u,U_{u,K}(0))\Rightarrow(Z,\zeta_K)$ with independent limits.
Hence the maximum over $D$ of the minimum of the conditional excesses
converges in law to
\[
 \min\bigl(M_D(Z,v),\min_{j\in K}(\zeta_j-h_j)\bigr),\qquad
 \min\varnothing=+\infty .
\]
Since $\pk*{\zeta_j=h_j}=0$ for $j\in K$, \Cref{lem:17}\textup{(iii)}
implies that for almost every $v\in\R^m$ we have
\[
 \lim_{u\to\infty}P_u(v)=c_K(h)\pk*{\exists s\in D:Z(s)>v}.
\]
Dominated convergence in \eqref{eq:31} yields
\begin{equation}\label{eq:116}
 \lim_{u\to\infty}\frac{\pk*{\mathcal A_u}}{u^{-m}\varphi_{\Gamma_u}(ub_{u,I}(a))}
 =\frac{c_K(h)}{\prod_{i\in I}w_i}\mathcal H(Z;D).
\end{equation}
At $a$ we apply \eqref{eq:101} with $(\Sigma',b')=(\Sigma_u,b_u(a))$.
Since $h_u(0)\to h$ when $K\ne\varnothing$, we obtain the same limit
with $\mathcal H(Z;D)$ replaced by one. As $c_K(h)>0$, division proves
\eqref{eq:210}. For each $s\in D$, Tonelli's theorem yields
$\mathcal H(Z;D)\ge\E*{e^{w_I^\top Z(s)}}>0$.
If $0\in D$, the ratio in \eqref{eq:210} is at least one.

If uniformity failed, there would be $\varepsilon>0$, $u_n\to\infty$
and $\theta_n\in\Theta_{u_n}$ such that
$|p_{u_n}(\theta_n)-\mathcal H(Z_{\theta_n};D)|\ge\varepsilon$.
By compactness we may assume $\theta_n\to\theta$. The first part and
\Cref{lem:17}\textup{(ii)}, respectively, yield
\[
 \lim_{n\to\infty}p_{u_n}(\theta_n)
 =\mathcal H(Z_\theta;D)
 =\lim_{n\to\infty}\mathcal H(Z_{\theta_n};D),
\]
a contradiction.
\end{proof}
\section{Auxiliary results and proofs for bounded domains}\label{app:1}
\subsection{Local estimates}
\label{sec:21}

In the coordinates of \Cref{sec:10}, with $l=k+p$ and $m=|I|$, set
\[
 f_r(x)=w^\top A_r(x,0_N)w,\qquad
 n_u=\left(\prod_{j=1}^k v_j(u)\right)\prod_{i\in P}d_i(u),
 \qquad d_i(u)=u^{2/\alpha_i-2/\beta_i}\quad(i\in P).
\]
Set $d_i(u)=1$ for $i\in N$.
For \Cref{thm:face} we first localise the excursion by
\Cref{lem:8,lem:9}. The uniform block estimate in \Cref{lem:7}
then yields a Riemann sum. The joint excursion bounds in
\Cref{lem:10,lem:9} control the double sum and also yield the
approximation of the local constants in \Cref{lem:11}.

With $I$ and $w$ as in \eqref{eq:20}--\eqref{eq:26}, \Cref{fact:1} yields
\[
 \pk*{X(0)>ub}\sim
 \frac{c_K\varphi_{\Sigma_{II}}(ub_I)}
      {u^m\prod_{i\in I}w_i},\qquad u\to\infty .
\]

\subsubsection{Excursions on a rescaled block}

We apply \eqref{eq:31} on a block of fixed rescaled size. For
\Cref{lem:10} we keep track of the change in covariance relative to
the reference point. See Lemma 8 of
\cite{Ievlev2024}, Lemma 4.6 of \cite{IK2025}, Lemma 4.6 and Remark 4.7
of \cite{DHM2026} and Appendix C of \cite{INS2026}.

Let $Y_u(t), t\in D$, range over a family of centred $\R^m$-valued Gaussian fields,
where $D\subset[0,1]^\ell$ is compact and contains $0$. Suppose that
$b_u\in\R^m$ and $\Gamma_u=\Var(Y_u(0))$ lie in fixed sufficiently
small neighbourhoods of $b_I$ and $\Sigma_{II}$, respectively.
Assume that for some $C_{\rm inc},\eta>0$ and all $u$ we have
\[
 u^2\E*{\|Y_u(t)-Y_u(s)\|^2}\le C_{\rm inc}\|t-s\|^\eta,
 \qquad s,t\in D,
\]
and set
\[
 G_u=u^2\sup_{t\in D}
   \|\Cov(Y_u(t),Y_u(0))-\Gamma_u\|.
\]
\begin{lemma}\label[lemma]{lem:6}
There are constants $C,u_0$ depending only on $m,\ell,C_{\rm inc},\eta$
and the fixed covariance and threshold neighbourhoods such that
for every field in this family and all $u\ge u_0$ we have
\begin{equation}\label{eq:109}
 \pk*{\exists t\in D:Y_u(t)>ub_u}
 \le C u^{-m}e^{-u^2 b_u^\top\Gamma_u^{-1}b_u/2+C G_u}.
\end{equation}
\end{lemma}
\begin{proof}
Set $\lambda_u=\Gamma_u^{-1}b_u$. Then $0<c\le\lambda_{u,i}\le C$
for all $i$. With $C_u(t)=\Cov(Y_u(t),Y_u(0))\Gamma_u^{-1}$ set
\[
 \eta_u(t)=u\bigl(Y_u(t)-C_u(t)Y_u(0)\bigr),\qquad
 \mu_u(t)=u^2(C_u(t)-\Id_m)b_u .
\]
By \eqref{eq:31} with all coordinates essential, dropping the
nonpositive quadratic term in the exponent yields
\[
 \frac{\pk*{\exists t\in D:Y_u(t)>ub_u}}{u^{-m}\varphi_{\Gamma_u}(ub_u)}
 \le\int_{\R^m}e^{\lambda_u^\top v}
       \pk*{\exists t\in D:\eta_u(t)+\mu_u(t)>C_u(t)v} dv .
\]
By Cauchy--Schwarz and the increment bound we obtain
\[
 \|C_u(t)-\Id_m\|
 =\|\Cov(Y_u(t)-Y_u(0),Y_u(0))\Gamma_u^{-1}\|\le C/u.
\]
By orthogonal projection in $L^2$ we have
\[
 \E*{\|\eta_u(t)-\eta_u(s)\|^2}
 \le u^2\E*{\|Y_u(t)-Y_u(s)\|^2}\le C_{\rm inc}\|t-s\|^\eta.
\]
Since $\eta_u(0)=\bm0$, \Cref{fact:2} and the definition of $G_u$
yield
\[
 \E*{\sup_{t\in D}\|\eta_u(t)\|}\le C,\qquad
 \sup_{t\in D}\|\mu_u(t)\|\le G_u\|\Gamma_u^{-1}b_u\|\le CG_u.
\]
For all large $u$, \eqref{eq:164} therefore bounds the integral by
$Ce^{CG_u}$.
Since $\det\Gamma_u$ is bounded away from zero, \eqref{eq:109} follows.
\end{proof}

\subsubsection{Local limits and weakly binding coordinates}
\label{sec:22}

For conditioning on a short block we follow Lemma 4.7 of \cite{DHW2020}.
See also Lemma 5.2 of \cite{DHM2026} and Lemma 1 and Corollary 5
in Appendix B of \cite{INS2026}.

For $r\in F$ and $x\in\R_+^p$ set $a=(r,B_u(x,0_N))$ and
$t_\xi=a+L_u\xi$. For nonempty compact $D\subset\R_+^\nu$
write $\mathcal H_{r,x}(D)=\mathcal H(Z_{r,x};D)$ as in \eqref{eq:221}.

\begin{lemma}
\label[lemma]{lem:7}
Suppose that \Cref{ass:1,ass:2,ass:4} hold. For nonempty compact sets
$K_0\subset\R_+^p$ and $D\subset\R_+^\nu$ we have
\begin{equation}\label{eq:110}
 \lim_{u\to\infty}
 \sup_{\substack{r\in F,\ x\in K_0\\ a+L_uD\subseteq\cK}}
 \left|\frac{\pk*{\exists \xi\in D:X(a+L_u\xi)>ub}}
              {\pk*{X(a)>ub}}-\mathcal H_{r,x}(D)\right|=0 .
\end{equation}
Moreover, we have
\begin{equation}\label{eq:111}
 \lim_{u\to\infty}\sup_{r\in F,\ x\in K_0}
 \left|\frac{\pk*{X(a)>ub}}{\pk*{X(0)>ub}}-e^{-f_r(x)}\right|=0 .
\end{equation}
The functional $\mathcal H_{r,x}(D)$ is finite and positive, and is at least
one if $0\in D$.
\end{lemma}

\begin{proof}
\noindent\textit{Covariance on the rescaled block.}
Take any sequence $u\to\infty$ with $(r,x)\to(r_0,x_0)$ and
$a+L_uD\subseteq\cK$. Uniformly for $\xi=(h,y)$ and $\xi'=(h',y')$
in $D\cup\{0\}$ we have
\[
 \begin{aligned}
 B_u^{-1}(t_\xi)_{\{k+1,\ldots,\nu\}}
 &=\bigl((x_i+h_i/d_i(u))_{i\in P},y\bigr)\to(x_0,y),\\
 D_u^{-1}(t_\xi-t_{\xi'})
 &=\bigl(h-h',y_E-y'_E,
         (u^{2/\alpha_i-2/\beta_i}(y_i-y'_i))_{i\in S}\bigr)\\
 &\to(h-h',y_E-y'_E,0_S).
 \end{aligned}
\]
Set $\Gamma=\Sigma_{II}$, $\Gamma_u=\Sigma_{II}(a)$ and
$\Delta_u(\xi)=\Gamma_u-R_{II}(t_\xi,a)$. By \eqref{eq:216} we have
\begin{align}
 \lim_{u\to\infty}u^2(\Gamma-\Gamma_u)
 &= [A_{r_0}(x_0,0_N)+A_{r_0}(x_0,0_N)^\top]_{II},\label{eq:113}\\
 \lim_{u\to\infty}u^2\Delta_u(\xi)
 &= [\widehat V_{r_0}(\xi)+A_{r_0}(x_0,y)-A_{r_0}(x_0,0_N)]_{II}.
 \label{eq:114}
\end{align}

\noindent\textit{Conditional field.}
We apply \Cref{lem:21} with $t_\xi=a+L_u\xi$ and $b_u\equiv b$.
By \eqref{eq:216} we have uniformly for $\xi,\xi'\in D\cup\{0\}$
\[
 R_{II}(t_\xi,t_{\xi'})=\Gamma+O(u^{-2}),\qquad
 R_{IK}(t_\xi,t_{\xi'})=\Sigma_{IK}+o(u^{-1}).
\]
Thus \eqref{eq:weak-rate} holds with $g=\bm0$.
With $\lambda_u=\Gamma_u^{-1}b_I$ we have in \eqref{eq:115}
\[
 \chi_u(\xi)=\eta_u(\xi)-u^2\Delta_u(\xi)\lambda_u .
\]
By \eqref{eq:114} and $\lambda_u\to w_I$, its mean converges uniformly
to the drift in \eqref{eq:220}.
Since $\Delta_u(\xi)=O(u^{-2})$ uniformly on $D\cup\{0\}$ and
$\Gamma_u\to\Gamma\succ0$, the regression term
$u^2\Delta_u(\xi)\Gamma_u^{-1}\Delta_u(\xi')^\top$
is $O(u^{-2})$. Hence we obtain
\[
 \begin{aligned}
 \Cov(\eta_u(\xi),\eta_u(\xi'))
 &=u^2\Cov\bigl(X_I(t_\xi)-X_I(a),X_I(t_{\xi'})-X_I(a)\bigr)
   +O(u^{-2})\\
 &\to [\widehat V_{r_0}(\xi)+\widehat V_{r_0}(-\xi')
                       -\widehat V_{r_0}(\xi-\xi')]_{II},
 \end{aligned}
\]
since the terms involving $A_{r_0}$ cancel on applying \eqref{eq:216}
to the four covariance terms.
For every bounded rectangle in $\R_+^\nu$ we can choose reference
points with $r\to r_0$ so that the rescaled rectangle lies in $\cK$
for all sufficiently large $u$. Hence the limiting kernel is positive
semidefinite on $\R_+^\nu$.

By orthogonal projection and \eqref{eq:219}, for
$\xi,\xi'\in D\cup\{0\}$ we have
\begin{equation}\label{eq:231}
 \E*{\|\eta_u(\xi)-\eta_u(\xi')\|^2}
 \le u^2\E*{\|X_I(t_\xi)-X_I(t_{\xi'})\|^2}
 \le C_D\|\xi-\xi'\|^\eta .
\end{equation}
For $\|\xi-\xi'\|>1$ we subdivide the segment joining $t_\xi$ and
$t_{\xi'}$ into at most $\lceil\operatorname{diam}(D\cup\{0\})\rceil$
pieces of rescaled length at most one. The segment lies in $\cK$
and, for large $u$, in the neighbourhood of the face in \eqref{eq:219}.
Passing \eqref{eq:231} to the limit on increasing boxes yields
a continuous version of $W_{r_0}$. Since $\eta_u(0)=\bm0$,
\Cref{rem:block-tightness} yields
$\chi_u\Rightarrow Z_{r_0,x_0}$ in $C(D,\R^m)$.
Moreover, we have
\begin{equation}\label{eq:232}
 \begin{aligned}
 (r_j,x_j)\to(r_0,x_0)
 &\quad\Longrightarrow\quad
 Z_{r_j,x_j}\Rightarrow Z_{r_0,x_0}\text{ in }C(D,\R^m)\\
 &\quad\Longrightarrow\quad
 \mathcal H_{r_j,x_j}(D)\to\mathcal H_{r_0,x_0}(D).
 \end{aligned}
\end{equation}
The first implication follows from joint continuity of the limiting
covariance and drift and the common increment bound inherited from
\eqref{eq:231}. The second follows from \Cref{lem:17}\textup{(ii)}.
Thus \Cref{lem:21} yields \eqref{eq:110} and the asserted bounds
on $\mathcal H_{r,x}(D)$.

\noindent\textit{Point probabilities.}
At $a$, uniformly for $(r,x)\in F\times K_0$, \eqref{eq:216} yields
$\Gamma_u-\Gamma=O(u^{-2})$ and $\Sigma_{KI}(a)-\Sigma_{KI}=o(u^{-1})$.
Hence $u(b_K-\Sigma_{KI}(a)\lambda_u)=o(1)$ by \eqref{eq:26}.
The factor $c_K$ in \eqref{eq:101} is therefore the same at $a$ and
at $0$. Since $\det\Gamma_u/\det\Gamma\to1$, we obtain
\[
 \ln\frac{\pk*{X(a)>ub}}{\pk*{X(0)>ub}}
 =-\frac{u^2}{2}w_I^\top(\Gamma-\Gamma_u)\lambda_u+o(1)
 =-f_r(x)+o(1),
\]
by the identity for the difference of two inverses and
\eqref{eq:216} on the diagonal. This proves \eqref{eq:111}.
\end{proof}

\subsubsection{Localisation and joint excursions on two rectangles}
\label{sec:23}

For a reference point $a=(r,z)\in\cK$ set
\[
 Q_a=(a+L_u[0,1]^\nu)\cap\cK,\qquad
 U_a=u^2\sum_{i=k+1}^\nu z_i^{\beta_i}.
\]
For the sums we use the grid
$\mathcal G_u=\cK\cap L_u\mathbb N_0^\nu$, where
$\mathbb N_0=\{0,1,2,\ldots\}$. For $a=L_u j\in\mathcal G_u$ we have
\[
 U_a=\sum_{i=k+1}^\nu (j_i/d_i(u))^{\beta_i}.
\]
For $a'=(r',z')\in\cK$ set
\begin{equation}\label{eq:233}
 \Delta(a,a';u)=\sum_{i=1}^k |v_i(u)(r_i-r_i')|^{\alpha_i/2}
                  +u^2\sum_{i\in P}|z_i-z_i'|^{\alpha_i}.
\end{equation}
We apply \eqref{eq:109} to $(X_I(s)+X_I(t))/2$ on $Q_a\times Q_{a'}$.
The case $a=a'$ will yield localisation and $a\ne a'$ the bound
for the double sum. Recall that $q_0=b_I^\top\Sigma_{II}^{-1}b_I$.
By \eqref{eq:101},
for all large $u$ we have
\begin{equation}\label{eq:117}
 c u^{-m}e^{-q_0u^2/2}\le \pk*{X(0)>ub}\le C u^{-m}e^{-q_0u^2/2}.
\end{equation}

\begin{lemma}\label[lemma]{lem:10}
Suppose that \Cref{ass:1,ass:2,ass:3,ass:4} hold. There are
$\delta,c,C>0$ and $u_0$ such that for $u\ge u_0$, reference points
satisfying
\begin{equation}\label{eq:234}
 \max(\|z\|,\|z'\|,\|r-r'\|)\le\delta
\end{equation}
and all $b'$ in a fixed sufficiently small neighbourhood of $b_I$, we have
\begin{equation}\label{eq:235}
 \begin{aligned}
 &\pk*{\exists(s,t)\in Q_a\times Q_{a'}:(X_I(s)+X_I(t))/2>ub'}\\
 &\qquad\le C \pk*{X(0)>ub} e^{-c(U_a+U_{a'}+\Delta(a,a';u))-u^2w_I^\top(b'-b_I)}.
 \end{aligned}
\end{equation}
When $a=a'$, the first inequality in \eqref{eq:217} suffices in
place of \Cref{ass:3}. Restricting to $s=t$ then yields a bound
for an excursion of $X_I$ above $ub'$ on $Q_a$.
For $b'=b_I$ we obtain
\begin{equation}\label{eq:123}
 \begin{aligned}
 &\pk*{\exists(s,t)\in Q_a\times Q_{a'}:X(s)>ub,\ X(t)>ub}\\
 &\qquad\le C \pk*{X(0)>ub} e^{-c(U_a+U_{a'}+\Delta(a,a';u))}.
 \end{aligned}
\end{equation}
\end{lemma}

\begin{proof}
\noindent\textit{Choice of scale.}
Choose the largest $v\le u$ for which
\[
 \max\bigl(\|B_v^{-1}z\|_\infty,\|B_v^{-1}z'\|_\infty,
                         \|D_v^{-1}(a-a')\|_\infty\bigr)\le1
\]
and set $\xi=B_v^{-1}z$, $\xi'=B_v^{-1}z'$, $h=D_v^{-1}(a-a')$
and $M=(u/v)^2$, omitting empty coordinates. For any sufficiently
large $v_0$, \eqref{eq:234} makes $v_0$ admissible for small enough
$\delta$ and $u\ge v_0$. Continuity of the scales on $[v_0,u]$
ensures that a largest $v$ exists, with $v\to\infty$ uniformly as
$\delta\downarrow0$ and $u\to\infty$. If $v<u$, the maximum is one.
By definition $U_a+U_{a'}\le CM$ and for $i\in P$ we have
$u^2|z_i-z_i'|^{\alpha_i}=M|h_i|^{\alpha_i}\le M$.
For $1\le i\le k$, Potter's bound yields
\[
 |v_i(u)(r_i-r_i')|^{\alpha_i/2}
 =|h_i|^{\alpha_i/2}
   \left(\frac{v_i(u)}{v_i(v)}\right)^{\alpha_i/2}
 \le C(u/v)^2.
\]
Consequently $U_a+U_{a'}+\Delta(a,a';u)\le CM$.

\noindent\textit{Variance of the average.}
For $\Gamma=\Var((X_I(a)+X_I(a'))/2)$ we claim that
\begin{equation}\label{eq:241}
 u^2w_I^\top(\Sigma_{II}-\Gamma)w_I\ge c_1M-C.
\end{equation}
Indeed, the variance identity for an average and \eqref{eq:216}
on the diagonal at scale $v$ yield
\[
 \begin{aligned}
 v^2w_I^\top(\Sigma_{II}-\Gamma)w_I
 &=w^\top(A_r(\xi)+A_{r'}(\xi'))w\\
 &\quad+\tfrac14 v^2\Var(w^\top(X(a)-X(a')))+o(1).
 \end{aligned}
\]
Both leading terms are nonnegative. If $v=u$, this proves
\eqref{eq:241} since $M=1$.

Let $v<u$ and fix a small $\varepsilon>0$. If
$\max(\|\xi\|_\infty,\|\xi'\|_\infty)\ge\varepsilon$, the first
term is bounded away from zero by \eqref{eq:217}. Otherwise
$\|h\|_\infty=1$ and for $i\in N$ we have
\[
 |h_i|=v^{2/\alpha_i-2/\beta_i}|\xi_i-\xi_i'|
 \le 2\varepsilon .
\]
This case is impossible if $l=0$ or $a=a'$. By compactness and
the second bound in \eqref{eq:217}, for sufficiently small
$\varepsilon$ we have $w^\top V_r(h)w\ge c'>0$ uniformly on this set.
Applying \eqref{eq:216} to the four covariance terms yields
\[
 v^2\Var(w^\top(X(a)-X(a')))=2w^\top V_r(h)w+o(1),
\]
since $\|r-r'\|\to0$ and the $A$ terms cancel up to $o(1)$ by
uniform continuity on compact sets.
Thus in either case multiplication by $M$ yields \eqref{eq:241}.

\noindent\textit{Bound on $G_u$.}
For the average field on $Q_a\times Q_{a'}$ we have
\[
 \frac{G_u}{M}\le
 v^2\max_{t,t'\in\{a,a'\}}\sup_{s\in Q_t}
 \|[R(s,t')-R(t,t')]_{II}\|.
\]
For $s=t+L_u x$ with $x\in[0,1]^\nu$, the changes in the
rescaled normal coordinates and lags satisfy
\[
 \|B_v^{-1}(L_u x)_{\{k+1,\ldots,\nu\}}\|
 +\|D_v^{-1}L_u x\|\le C .
\]
Hence \eqref{eq:216} at scale $v$ yields $G_u=O(M)$ uniformly.
Along any sequence with $\delta\downarrow0$, $u\to\infty$ and
$M\to\infty$, both norms tend to zero uniformly in $x$.
Indeed, $v/u\to0$ and for $i\le k$ Potter's bound yields
$v_i(v)/v_i(u)\le C(v/u)^{1/\alpha_i}$. Also $\|s-t\|\to0$.
Thus \eqref{eq:216} and uniform continuity of $A$ and $V$ on
compact sets yield $G_u/M\to0$.

Consequently, for every $\varepsilon>0$ there is $C_\varepsilon$
such that $G_u\le C_\varepsilon+\varepsilon M$ for all sufficiently
small $\delta$ and large $u$. Otherwise a sequence violating this
bound with $C_\varepsilon\to\infty$ would have $M\to\infty$ by
the uniform $O(M)$ bound.

\noindent\textit{Application of \Cref{lem:6}.}
Write $s=a+L_u x$ and $t=a'+L_u y$, restricting $(x,y)\in[0,1]^{2\nu}$
to the compact set where $s,t\in\cK$.
For $s'=a+L_u x'$ and $t'=a'+L_u y'$ in the same rectangles,
\eqref{eq:219} and subdivision as in \eqref{eq:231} yield
\[
 u^2\E*{\left\|\frac{X_I(s)+X_I(t)}2
                  -\frac{X_I(s')+X_I(t')}2\right\|^2}
 \le C(\|x-x'\|^\eta+\|y-y'\|^\eta).
\]
Moreover, $\Gamma$ is uniformly close to $\Sigma_{II}\succ0$ for
small $\delta$ by continuity of $R$ and \eqref{eq:234}.
Completing the square yields
\[
 (b')^\top\Gamma^{-1}b'\ge 2w_I^\top b'-w_I^\top\Gamma w_I .
\]
Since $q_0=w_I^\top b_I=w_I^\top\Sigma_{II}w_I$, \eqref{eq:241} yields
\[
 u^2\bigl((b')^\top\Gamma^{-1}b'-q_0\bigr)
 \ge c_1M-C+2u^2w_I^\top(b'-b_I).
\]
Choose $\varepsilon$ so that $CG_u\le c_1M/4+C'$ in \eqref{eq:109}.
Then we obtain
\[
 \begin{aligned}
 &\pk*{\exists(s,t)\in Q_a\times Q_{a'}:(X_I(s)+X_I(t))/2>ub'}\\
 &\quad\le C u^{-m}e^{-q_0u^2/2-c_1M/4-u^2w_I^\top(b'-b_I)}\\
 &\quad\le C \pk*{X(0)>ub} e^{-c(U_a+U_{a'}+\Delta(a,a';u))-u^2w_I^\top(b'-b_I)},
 \end{aligned}
\]
by \eqref{eq:117} and $U_a+U_{a'}+\Delta(a,a';u)\le CM$.
This proves \eqref{eq:235}. Since $X(s)>ub$ and $X(t)>ub$ imply
$(X_I(s)+X_I(t))/2>ub_I$, taking $b'=b_I$ yields \eqref{eq:123}.
\end{proof}

\begin{lemma}\label[lemma]{lem:8}
Under \Cref{ass:1,ass:2,ass:3,ass:4}, there are $\delta,c,C>0$
such that for all sufficiently large $u$ and $\|z\|\le\delta$ we have
\begin{equation}\label{eq:118}
 \pk*{\exists t\in Q_a:X(t)>ub}\le C \pk*{X(0)>ub} e^{-cU_a}.
\end{equation}
For $k<i\le\nu$ and $\Lambda\ge2$ we also have
\begin{equation}\label{eq:172}
 \pk*{\exists(r,z)\in\cK:\|z\|\le\delta,\ z_i>u^{-2/\beta_i}\Lambda,\
                  X(r,z)>ub}
 \le C \pk*{X(0)>ub} n_u e^{-c\Lambda^{\beta_i}}.
\end{equation}
The constants are independent of $i$ and $\Lambda$.
\end{lemma}

\begin{proof}
Taking $a=a'$ in \eqref{eq:123} yields \eqref{eq:118} since
$\Delta(a,a;u)=0$. For \eqref{eq:172} take
$a=L_u j\in\mathcal G_u$. For every $\beta,c>0$ and $d\ge1$ we have
\[
 \sum_{j=0}^\infty e^{-c(j/d)^\beta}
 \le 1+d\int_0^\infty e^{-cx^\beta} dx\le C d.
\]
For the first $k$ coordinates there are at most
$\prod_{i=1}^k(\lfloor Tv_i(u)\rfloor+1)$ grid points. Summing
over the normal coordinates and using $d_i(u)=1$ for $i\in N$
yields
\begin{equation}\label{eq:122}
 \sum_{a\in\mathcal G_u}e^{-cU_a/2}
 \le C\prod_{i=1}^k v_i(u)\prod_{i=k+1}^\nu d_i(u)
 = C n_u.
\end{equation}
If $(\bar r,\bar z)\in Q_a$ satisfies the restrictions in
\eqref{eq:172}, then $\|z\|\le\|\bar z\|\le\delta$ and
\[
 \Lambda<u^{2/\beta_i}\bar z_i\le (j_i+1)/d_i(u).
\]
Since $d_i(u)\ge1$ and $\Lambda\ge2$, we have $j_i/d_i(u)>\Lambda/2$ and hence
$U_a\ge(\Lambda/2)^{\beta_i}$. Summing \eqref{eq:118} over these rectangles
and using \eqref{eq:122} yields the bound
\[
 C \pk*{X(0)>ub} e^{-c(\Lambda/2)^{\beta_i}/2}
 \sum_{a\in\mathcal G_u}e^{-cU_a/2}
 \le C' \pk*{X(0)>ub} n_u e^{-c'\Lambda^{\beta_i}}.\qedhere
\]
\end{proof}

\begin{lemma}\label[lemma]{lem:9}
Suppose that \Cref{ass:1} holds. For every $\delta>0$ set
$D_\delta=\{(r,z)\in\cK:\|z\|\ge\delta\}$. There exists
$\eta_\delta>0$ such that for every continuous deterministic
$g:\cK\to\R^d$ we have as $u\to\infty$
\begin{equation}\label{eq:174}
 \frac{\pk*{\exists t\in D_\delta:X(t)>ub+g(t)}}{\pk*{X(0)>ub}}
 \le C u^m e^{-\eta_\delta u^2/2+O_{\delta,g}(u)}.
\end{equation}
If \eqref{eq:218} also holds, then for every $\delta'>0$ and
$\epsilon_u\downarrow0$ we have as $u\to\infty$
\begin{equation}\label{eq:236}
 \begin{aligned}
 &\sum_{\substack{a=(r,z)\in\mathcal G_u,\ a'=(r',z')\in\mathcal G_u\\
          \|r-r'\|\ge\delta'\\\max(\|z\|,\|z'\|)\le \epsilon_u}}
 \pk*{\exists(s,t)\in Q_a\times Q_{a'}:X(s)>ub,\ X(t)>ub}\\
 &\qquad=o(\pk*{X(0)>ub} n_u).
 \end{aligned}
\end{equation}
This assertion also applies when $k=\nu$.
\end{lemma}

\begin{proof}
If $D_\delta$ is empty, \eqref{eq:174} holds for any $\eta_\delta>0$.
Otherwise, by compactness and \eqref{eq:215},
$\eta_\delta=\min_{t\in D_\delta}q(t)-q_0>0$.
With $\pi(t)=w(t)/q(t)$ as in \Cref{thm:2}, an excursion at $t$
implies $\pi(t)^\top X(t)>u+\pi(t)^\top g(t)$. Applying \eqref{eq:30}
on $D_\delta$ at level $u-\sup_{t\in D_\delta}|\pi(t)^\top g(t)|$
yields for all large $u$
\[
 \pk*{\exists t\in D_\delta:X(t)>ub+g(t)}
 \le e^{-(q_0+\eta_\delta)(u-C_{\delta,g})^2/2}.
\]
Dividing by the lower bound in \eqref{eq:117} yields \eqref{eq:174}.

For \eqref{eq:236} assume the sum is nonempty.
On the face we have
\[
 \Var\left(\frac{w^\top(X(r,0)+X(r',0))}{2}\right)
 =q_0-\frac12w^\top[\Sigma-R((r,0),(r',0))]w.
\]
By compactness and \eqref{eq:218}, the subtracted term is bounded
away from zero for $\|r-r'\|\ge\delta'$. The normal coordinates of
the reference points in \eqref{eq:236} and the diameters of
$Q_a,Q_{a'}$ tend uniformly to zero. Hence by continuity of $R$,
for some $0<\varepsilon<q_0$ and all such pairs we have
\[
 \sup_{(s,t)\in Q_a\times Q_{a'}}
 \Var\left(\frac{w^\top(X(s)+X(t))}{2}\right)\le q_0-\varepsilon
\]
for all large $u$. A joint excursion implies
$w^\top(X(s)+X(t))/2>u q_0$. The expected supremum of this scalar
average is bounded by $C=\E*{\sup_{t\in\cK}|w^\top X(t)|}<\infty$.
By \eqref{eq:29} each summand is at most
\[
 \exp\left(-\frac{(u q_0-C)^2}{2(q_0-\varepsilon)}\right)
 =e^{-q_0u^2/2-\eta u^2+O(u)},\qquad
 \eta=\frac{q_0\varepsilon}{2(q_0-\varepsilon)}>0 .
\]
The number of grid pairs grows at most polynomially in $u$ by
regular variation. Hence \eqref{eq:117} yields \eqref{eq:236}.
\end{proof}

\subsubsection{Local constants and their densities}
\label{sec:24}

\noindent\textit{Counting pairs in distinct blocks.}
Suppose $l>0$. In the first $l$ directions take a rectangular array
of unit cubes with $BJ_i$ cubes in direction $i$, where $B,J_i$
are positive integers. Partition the array into blocks of side $B$.
For each $g\in\mathbb Z^l$, among the $\prod_{i=1}^l(BJ_i)$ starting
indices $n$, the fraction for which $n+g$ lies in the array but
in a different block is at most
\begin{equation}\label{eq:239}
 \min\bigl(1,\|g\|_1/B\bigr).
\end{equation}
Indeed, in direction $i$ the two block indices differ for at most
$\min(B,|g_i|)$ residue classes of $n_i$ modulo $B$. Each occurs
equally often. Summing over $1\le i\le l$ yields \eqref{eq:239}, including
pairs in adjacent blocks.

Apply this count in coordinates rescaled by $L_u^{-1}$ with origin
at $a\in\cK$, $a_N=0$. Adjoin $[0,M]^{|N|}$ to each block,
subdividing each transverse interval into unit intervals and
shortening the last one if necessary. For two resulting rectangles
with reference points $s=a+L_u(n,j)$ and $t=a+L_u(n+g,j')$ we have
\begin{equation}\label{eq:237}
 \Delta(s,t;u)
 =\sum_{i=1}^k|g_i|^{\alpha_i/2}+\sum_{i\in P}|g_i|^{\alpha_i}
 \ge \|g\|_\infty^\gamma,\qquad
 \gamma=\tfrac12\min_{1\le i\le l}\alpha_i .
\end{equation}
Also $U_s\ge U_a+\sum_{i\in N}j_i^{\beta_i}$, and similarly for $t$.
Thus for each $n,g$, summing \eqref{eq:123} over $j,j'$ costs at most
the factor $\prod_{i\in N}(\sum_{j=0}^\infty e^{-cj^{\beta_i}})^2$,
independently of $M$. By \eqref{eq:239} and \eqref{eq:237}, the sum of
joint excursion probabilities over unit rectangles in distinct
blocks whose reference points satisfy \eqref{eq:234} is at most
\begin{equation}\label{eq:238}
 \begin{aligned}
 &C \pk*{X(0)>ub} e^{-cU_a}
 \Bigl(\prod_{i=1}^l (BJ_i)\Bigr)
 \sum_{g\in\mathbb Z^l}e^{-c\|g\|_\infty^\gamma}\min(1,\|g\|_1/B)\\
 &\qquad\le \frac{C' \pk*{X(0)>ub} e^{-cU_a}}{B}
 \prod_{i=1}^l (BJ_i) .
 \end{aligned}
\end{equation}
Here we used the summability of $\|g\|_1e^{-c\|g\|_\infty^\gamma}$.

\begin{lemma}\label[lemma]{lem:11}
Under \Cref{ass:1,ass:2,ass:3,ass:4}, for every $M>0$ the limit
\[
 \mathcal H_{r,x}^{(M)}
 =\lim_{B\to\infty} B^{-l}\mathcal H_{r,x}(B,M)
 =\inf_{B>0} B^{-l}\mathcal H_{r,x}(B,M)
\]
exists and is positive and continuous in $(r,x)$. As $M\to\infty$
it increases locally uniformly to $\mathcal H_{r,x}$. Moreover, we have
\begin{equation}\label{eq:126}
 0<e^{-f_r(x)}\mathcal H_{r,x}
 \le C e^{-c\sum_{i\in P}x_i^{\beta_i}} .
\end{equation}
Consequently $\mathcal C$ in \eqref{eq:222} is finite, positive
and continuous on $F$.
\end{lemma}

\begin{proof}
\noindent\textit{Translation.}
For compact nonempty $D\subset\R_+^\nu$ and $g\in\R_+^l$ we have
\begin{equation}\label{eq:127}
 \mathcal H_{r,x}(D+(g,0_N))=\mathcal H_{r,x}(D).
\end{equation}
Indeed, choose $r^{(u)}\to r$ in $F$ so that, with
$a=(r^{(u)},B_u(x,0_N))$, the translated block
$a+L_u(D+(g,0_N))$ lies in $\cK$. We may move $r^{(u)}$ slightly
inwards if $r$ is on the boundary. The same block equals $a'+L_uD$
with $a'=a+L_u(g,0_N)$. Its rescaled reference coordinates satisfy
\[
 \left(r^{(u)}+(g_i/v_i(u))_{i\le k},\
       x+(g_i/d_i(u))_{i\in P}\right)\longrightarrow(r,x).
\]
Applying \Cref{lem:7} at $a$ and $a'$ and dividing by $\pk*{X(0)>ub}$ yields
\eqref{eq:127} after cancellation of $e^{-f_r(x)}$.

\noindent\textit{Existence and continuity for fixed $M$.}
For $l=0$ there is no limit in $B$ and continuity follows from
\eqref{eq:232}. For $l>0$, cover $[0,R]^l$ by $\lceil R/B\rceil^l$
translates of $[0,B]^l$. By \eqref{eq:127} and the union bound we obtain
\[
 \limsup_{R\to\infty}R^{-l}\mathcal H_{r,x}(R,M)
 \le B^{-l}\mathcal H_{r,x}(B,M),\qquad B>0 .
\]
Taking the infimum proves existence and the infimum formula.

For integers $J,B\ge1$ choose $a$ as above with
$a+L_u Q(JB,M)\subseteq\cK$. Partition the first $l$ directions
into $J^l$ blocks of side $B$. For fixed $J,B,M$ all pairs satisfy
\eqref{eq:234} for large $u$. Apply Bonferroni's inequality and
\eqref{eq:238}, divide by $\pk*{X(0)>ub}(JB)^l$ and let first
$u$ and then $J$ tend to infinity. By \Cref{lem:7} and
\eqref{eq:127} we obtain
\[
 0\le e^{-f_r(x)}
 \left(\frac{\mathcal H_{r,x}(B,M)}{B^l}-\mathcal H_{r,x}^{(M)}\right)
 \le \frac{C}{B}e^{-c\sum_{i\in P}x_i^{\beta_i}} .
\]
The convergence is therefore locally uniform in $(r,x)$, also for
real $B$ by monotonicity of the numerator. Continuity follows from
\eqref{eq:232}.

\noindent\textit{Positivity.}
For $l=0$ the origin contributes one. For $l>0$ set
$Z_h=Z_{r,x}(h,0_N)$ and $Y_h=w_I^\top Z_h$. By \eqref{eq:220},
$\E*{Y_h}=-\Var(Y_h)/2$. In \eqref{eq:221} a single point contributes
$\E*{e^{Y_h}}=1$, while the intersection for two points $s,t$
contributes, with $\wedge$ denoting the componentwise minimum,
\[
 \E*{e^{w_I^\top(Z_s\wedge Z_t)}}
 \le \E*{e^{(Y_s+Y_t)/2}}
 =e^{-\Var(Y_s-Y_t)/8}
 =e^{-w^\top V_r(s-t,0_N)w/4}.
\]
Apply Bonferroni's inequality to the $n=(1+\lfloor B/R\rfloor)^l$
points of $R\mathbb N_0^l\cap[0,B]^l$ on this slice.
There are at most $n$ ordered pairs for each nonzero displacement.
By \eqref{eq:217} we obtain
\[
 \mathcal H_{r,x}(B,M)\ge n\left(1-\frac12
 \sum_{j\in\mathbb Z^l\setminus\{0\}}
 e^{-(c/4)\sum_{i=1}^l|Rj_i|^{\alpha_i}}\right)
 \ge \tfrac12(B/R)^l
\]
for $R$ fixed sufficiently large, uniformly in $r,x,M$.

\noindent\textit{The transverse tail.}
Take $M'>M\ge2$ and $B\ge1$. Cover $a+L_u Q(B,M')$ by unit
rectangles on the translated grid, choosing $a$ as above.
There are at most $\lceil B\rceil^l$ choices in the first $l$
directions. For a transverse index $j$, the exponent $U$ at the
reference point is at least
$\sum_{i\in P}x_i^{\beta_i}+\sum_{i\in N}j_i^{\beta_i}$.
A rectangle meeting the part added by increasing $M$ to $M'$
has $j_i\ge M-1$ for some $i\in N$. Summing \eqref{eq:118} and
using $\sum_{j=\lceil M-1\rceil}^\infty e^{-cj^{\beta_i}}\le Ce^{-c'M^{\beta_i}}$,
then dividing by $\pk*{X(0)>ub} B^l$ and applying \Cref{lem:7}, we obtain
\[
 \begin{aligned}
 e^{-f_r(x)}B^{-l}\mathcal H_{r,x}(B,M')
 &\le C e^{-c\sum_{i\in P}x_i^{\beta_i}},\\
 e^{-f_r(x)}B^{-l}
 \bigl(\mathcal H_{r,x}(B,M')-\mathcal H_{r,x}(B,M)\bigr)
 &\le C e^{-c\sum_{i\in P}x_i^{\beta_i}}
                  \sum_{i\in N}e^{-c'M^{\beta_i}} .
 \end{aligned}
\]
Letting first $B$ and then $M'$ tend to infinity proves
\eqref{eq:126} and the locally uniform convergence in $M$.
For $N=\varnothing$ the first bound alone suffices.
Continuity of $\mathcal C$ follows by dominated convergence in
\eqref{eq:222}.
\end{proof}

\subsection{\texorpdfstring{Proof of Theorem~\ref{thm:face}}{Proof of Theorem~\ref{thm:face}}}
\label{sec:26}\label{app:face}

\pushQED{\qed}
\noindent\textbf{A. Localisation.}
For this proof write $\mathcal E_u(D)=\{\exists t\in D:X(t)>ub\}$.
For fixed $\Lambda,M\ge2$ set
\[
 \mathcal R_u=F\times B_u\bigl([0,\Lambda]^p\times[0,M]^{|N|}\bigr).
\]
Outside $\mathcal R_u$ some rescaled normal coordinate exceeds
$\Lambda$ in $P$ or $M$ in $N$. Applying \eqref{eq:172} near the
face and \eqref{eq:174} away from it yields
\begin{equation}\label{eq:178}
 \limsup_{u\to\infty}
 \frac{\pk*{\mathcal E_u(\cK\setminus\mathcal R_u)}}{\pk*{X(0)>ub} n_u}
 \le C\left(\sum_{i\in P}e^{-c\Lambda^{\beta_i}}+
            \sum_{i\in N}e^{-cM^{\beta_i}}\right).
\end{equation}
For $k=\nu$ we have $\mathcal R_u=\cK$. If $l=0$, then $n_u=1$
and $\mathcal R_u$ is a single block at the origin. By \Cref{lem:7},
$\pk*{\mathcal E_u(\mathcal R_u)}/\pk*{X(0)>ub}\to\mathcal H_{0,0}^{(M)}$.
Letting $M\to\infty$ in \eqref{eq:178} proves \eqref{eq:223}
in this case.

\medskip
\noindent\textbf{B. Probability on a block.}
Let $l>0$ and fix an integer $B\ge1$. In the coordinates
$(r,B_u^{-1}z)$ the first $l$ coordinates range over
$F\times[0,\Lambda]^p$. Starting at the origin, take all full
rectangles with side lengths $B\varepsilon_{u,i}$ on the grid defined by
\[
 \varepsilon_{u,i}=
 \begin{cases}
  1/v_i(u),& i\le k,\\
  1/d_i(u),& i\in P .
 \end{cases}
 \qquad
 \prod_{i=1}^l\varepsilon_{u,i}=1/n_u .
\]
Let $\mathcal B_u$ be the family of blocks corresponding to these
rectangles. For a lower corner $(r,x)$ the block in the original
coordinates is
\[
 D_{r,x}=(r,B_u(x,0_N))+L_u Q(B,M).
\]
The remaining strip in direction $i$ has width at most
$B\varepsilon_{u,i}$. It takes at most $B+1$ unit intervals in that
direction and $\lceil M\rceil^{|N|}$ transverse choices to cover it
on the $L_u$ grid. The number of unit rectangles is therefore
\[
 O_{\Lambda,M,B}\left(\prod_{\substack{1\le h\le l\\h\ne i}}
                 \varepsilon_{u,h}^{-1}\right)
 = O_{\Lambda,M,B}(n_u\varepsilon_{u,i})=o(n_u).
\]
By \eqref{eq:118} the strips contribute $o(\pk*{X(0)>ub}n_u)$.
By \Cref{lem:7} we have uniformly for $D_{r,x}\in\mathcal B_u$
\begin{equation}\label{eq:132}
 \frac{\pk*{\mathcal E_u(D_{r,x})}}{\pk*{X(0)>ub}}
 =e^{-f_r(x)}\mathcal H_{r,x}(B,M)+o(1).
\end{equation}

\medskip
\noindent\textbf{C. The single sum.}
Each rectangle has volume $B^l/n_u$. Hence $|\mathcal B_u|=O(n_u)$
and the uniform error in \eqref{eq:132} contributes $o(1)$ after
division by $n_u$. By \eqref{eq:232} the resulting Riemann sum yields
\begin{equation}\label{eq:133}
 \lim_{u\to\infty}
 \frac{\sum_{D\in\mathcal B_u}\pk*{\mathcal E_u(D)}}{\pk*{X(0)>ub} n_u}
 =\int_F\int_{[0,\Lambda]^p}
      e^{-f_r(x)}\frac{\mathcal H_{r,x}(B,M)}{B^l} dx dr
 =:I_B .
\end{equation}

\medskip
\noindent\textbf{D. The double sum.}
Subdivide each full block into unit rectangles, shortening the
last transverse intervals if necessary. There are at most
$n_u T^k\Lambda^p$ choices for the first $l$ grid indices.
For pairs of unit rectangles satisfying \eqref{eq:234}, apply
\eqref{eq:238} with $a=0$. Since the normal coordinates in
$\mathcal R_u$ tend uniformly to zero, every remaining pair has
$\|r-r'\|>\delta$ for large $u$. Their total contribution is
$o(\pk*{X(0)>ub}n_u)$ by \eqref{eq:236}.
Thus, summing over unordered pairs of distinct full blocks, we have
\begin{equation}\label{eq:134}
 \frac{1}{\pk*{X(0)>ub} n_u}\sum_{\substack{\{D,D'\}\subseteq\mathcal B_u\\D\ne D'}}
       \pk*{\mathcal E_u(D)\cap\mathcal E_u(D')}
 \le \frac{C_\Lambda}{B}+o(1).
\end{equation}
Here $C_\Lambda$ is independent of $B$ and $M$.
The union bound, Bonferroni's inequality and the strip estimate yield
\[
 \begin{aligned}
 I_B-C_\Lambda/B
 &\le \liminf_{u\to\infty}\frac{\pk*{\mathcal E_u(\mathcal R_u)}}{\pk*{X(0)>ub} n_u}\\
 &\le \limsup_{u\to\infty}\frac{\pk*{\mathcal E_u(\mathcal R_u)}}{\pk*{X(0)>ub} n_u}
 \le I_B .
 \end{aligned}
\]
Keep $\Lambda,M$ fixed. By \Cref{lem:11} the convergence in $B$ is
uniform on $F\times[0,\Lambda]^p$. Letting $B\to\infty$ and using
\eqref{eq:133} and \eqref{eq:134} yields
\begin{equation}\label{eq:135}
 \lim_{u\to\infty}\frac{\pk*{\mathcal E_u(\mathcal R_u)}}{\pk*{X(0)>ub} n_u}
 =\int_F\int_{[0,\Lambda]^p}
       e^{-f_r(x)}\mathcal H_{r,x}^{(M)} dx dr .
\end{equation}
Finally let $\Lambda,M\to\infty$. By monotone convergence and
\eqref{eq:126} the integral tends to $\int_F\mathcal C(r) dr$.
The error in \eqref{eq:178} vanishes, proving \eqref{eq:223}.
\popQED

\subsection{Localisation for an affine trend}
\label{sec:25}

Under the assumptions of \Cref{thm:4} set
\[
 b_u(t)=b+(a+ct)/u,\qquad
 \mathcal E_u(D)=\{\exists t\in D:X(t)>u b_u(t)\},\qquad D\subseteq[0,T].
\]
Write $\Gamma=\Sigma_{II}$ and
$h=a_K-\Sigma_{KI}\Gamma^{-1}a_I$ if $K\ne\varnothing$.
By \Cref{fact:1} and the Gaussian density on $I$ we obtain
\[
 \frac{\pk*{X(0)>ub+a}}{\pk*{X(0)>ub}}
 \sim\frac{c_K(h)}{c_K}
 e^{-uw^\top a-\tfrac12 a_I^\top\Gamma^{-1}a_I}.
\]

With $r_u$ and $f_c$ as in \eqref{eq:trend-scales}, set
\[
 \delta_u=u^{-2/\rho},\qquad N_u=r_u/\delta_u,\qquad
 \vartheta=
 \begin{cases}
 1,&\beta>2,\ \kappa<0,\\
 \beta,&\text{otherwise}.
 \end{cases}
\]
Write $q_u(t)=b_{u,I}(t)^\top\Sigma_{II}(t)^{-1}b_{u,I}(t)$.
For bounded $x\ge0$ and $t=r_ux$ we have uniformly
$\Sigma_{II}(t)-\Gamma=O(u^{-2})$ by \eqref{eq:216}, since
$u^2r_u^\beta\le1$. Applying \eqref{eq:208} at $(\Gamma,b_{u,I}(0))$
with multiplier $w_I+O(u^{-1})$ and threshold change $c_I t/u$ yields
\[
 \begin{aligned}
 \tfrac12u^2(q_u(t)-q_u(0))
 &=\tfrac12u^2w_I^\top(\Gamma-\Sigma_{II}(t))w_I-\kappa ut+o(1)\\
 &=a_0u^2t^\beta-\kappa ut+o(1)=f_c(x)+o(1).
 \end{aligned}
\]
Indeed, both multipliers tend to $w_I>\bm0$. The rescaled quadratic
remainder is $O(u^{-2}+t^2)$ and replacing the first multiplier by
$w_I$ costs $O(u^{-1}+t)$. For $\beta>2$ and $\kappa<0$ the term
$-\kappa ut$ accounts for the shorter scale $r_u=u^{-1}$.
Under \eqref{eq:225} we have $\delta_u=o(r_u)$ and $N_u\to\infty$.
In all remaining cases of \eqref{eq:224} we have $\delta_u=r_u$ and $N_u=1$.

For $i\in\mathbb N_0$ set $s_i=i\delta_u$ and
$Q_{u,i}=[s_i,s_i+\delta_u]\cap[0,T]$.

\begin{lemma}\label[lemma]{lem:12}
Under the assumptions of \Cref{thm:4} there are $\delta,\eta,C>0$
such that for all large $u$ and $s_i,s_{i'}\le\delta$ we have
\begin{equation}\label{eq:129}
 \pk*{\mathcal E_u(Q_{u,i})\cap\mathcal E_u(Q_{u,i'})}
 \le C \pk*{X(0)>ub+a}\exp\left(-\eta\left[
 (s_i/r_u)^\vartheta+(s_{i'}/r_u)^\vartheta+|i-i'|^\alpha\right]\right)
\end{equation}
if $i=i'$ or $\delta_u=o(r_u)$. For $\Lambda\ge1$ we have
\begin{equation}\label{eq:131}
 \pk*{\mathcal E_u([\Lambda r_u,\delta])}
 \le C \pk*{X(0)>ub+a} N_u e^{-\eta\Lambda^\vartheta}.
\end{equation}
Moreover, $\pk*{\mathcal E_u([\delta,T])}=o(\pk*{X(0)>ub+a})$.
\end{lemma}
\begin{proof}
For $s\in Q_{u,i}$ and $t\in Q_{u,i'}$ we have componentwise
\[
 \frac{b_{u,I}(s)+b_{u,I}(t)}2
 \ge b_{ii'}^-:=b_I+\frac{a_I+c_I(s_i+s_{i'})/2-|c_I|\delta_u}{u}.
\]
Thus the two excursions imply an excursion of $(X_I(s)+X_I(t))/2$
above $u b_{ii'}^-$. For $i=i'$ the diagonal bound in
\Cref{lem:10} applies since $w^\top A(t)w=a_0t^\beta$ with $a_0>0$.
If $\delta_u=o(r_u)$, then $\alpha<\beta$ and $w^\top V(1)w>0$.
Hence \Cref{ass:3} holds by homogeneity and
$\Delta(s_i,s_{i'};u)=u^2|s_i-s_{i'}|^\alpha=|i-i'|^\alpha$.
For $i=i'$ the separation term vanishes.

We have $b_{ii'}^-=b_I+O(u^{-1})$ uniformly and
\[
 -u^2w_I^\top(b_{ii'}^--b_I)
 =-uw^\top a+\kappa u(s_i+s_{i'})/2+u\delta_u w_I^\top|c_I|.
\]
Since $u\delta_u\le1$ and $\pk*{X(0)>ub} e^{-uw^\top a}=O(\pk*{X(0)>ub+a})$,
\eqref{eq:235} bounds the left-hand side of \eqref{eq:129} by
\[
 C \pk*{X(0)>ub+a}\exp\left(-c_1\bigl(u^2s_i^\beta+u^2s_{i'}^\beta+|i-i'|^\alpha\bigr)
                   +\kappa u(s_i+s_{i'})/2\right).
\]
For $\beta\le2$ and $0\le s\le\delta\le1$ we have
$|\kappa|us\le|\kappa|us^{\beta/2}\le c_1u^2s^\beta+\kappa^2/(4c_1)$.
For $\beta>2$ the linear term either vanishes or leads to decay
on the scale $u^{-1}$. This proves \eqref{eq:129}.

If $Q_{u,i}$ meets $[\Lambda r_u,\delta]$, then
$i/N_u\ge\Lambda-1$. Summing the diagonal bound yields \eqref{eq:131},
since
\[
 \sum_{i=\lceil N_u(\Lambda-1)\rceil}^\infty e^{-2\eta(i/N_u)^\vartheta}
 \le e^{-\eta(\Lambda-1)^\vartheta}
 \left(1+N_u\int_0^\infty e^{-\eta x^\vartheta} dx\right)
 \le C N_u e^{-\eta'\Lambda^\vartheta}.
\]
Finally, \eqref{eq:174} with $g(t)=a+ct$ yields the last assertion since
\[
 \frac{\pk*{X(0)>ub}}{\pk*{X(0)>ub+a}}=e^{O(u)}.\qedhere
\]
\end{proof}

\subsection{Proof for excursions with an affine trend}
\label{app:6}

\begin{lemma}\label[lemma]{lem:22}
Under the assumptions of \Cref{thm:4}, for each $0\le\Lambda<\infty$
we have
\begin{equation}\label{eq:137}
 \lim_{u\to\infty}\sup_{0\le x\le\Lambda}\left|
 \frac{\pk*{X(r_ux)>u b_u(r_ux)}}{\pk*{X(0)>ub+a}}-e^{-f_c(x)}
 \right|=0.
\end{equation}
If $\delta_u=o(r_u)$, then for every nonempty compact $D\subset[0,\infty)$ we have
\begin{equation}\label{eq:138}
 \lim_{u\to\infty}\sup_{0\le x\le\Lambda}\left|
 \frac{\pk*{\mathcal E_u(r_ux+\delta_u D)}}{\pk*{X(0)>ub+a}}
 -e^{-f_c(x)}\cH(Z_c;D)\right|=0.
\end{equation}
If $\delta_u=r_u$, then for every $M>0$ we have
\begin{equation}\label{eq:240}
 \lim_{u\to\infty}\frac{\pk*{\mathcal E_u(r_u[0,M])}}{\pk*{X(0)>ub+a}}
 =\cH(Z_c;[0,M]).
\end{equation}
\end{lemma}
\begin{proof}
\noindent\textit{Point probabilities.}
Set $t_x=r_ux$ and $t_{x,s}=t_x+\delta_u s$. Since
$u^{2/\beta}r_u\le1$, $\delta_u\le r_u$ and $u^{2/\alpha}\delta_u\le1$,
\eqref{eq:216} yields uniformly for bounded $x,s,s'\ge0$
\begin{equation}\label{eq:136}
 R_{II}(t_{x,s},t_{x,s'})=\Gamma+O(u^{-2}),\qquad
 R_{IK}(t_{x,s},t_{x,s'})=\Sigma_{IK}+o(u^{-1}).
\end{equation}
In particular, $\Gamma_x=\Sigma_{II}(t_x)=\Gamma+O(u^{-2})$ and
for $K\ne\varnothing$ we obtain by \eqref{eq:26}
\[
 u\bigl(b_{u,K}(t_x)-\Sigma_{KI}(t_x)\Gamma_x^{-1}b_{u,I}(t_x)\bigr)
 =h+o(1).
\]
Thus \Cref{fact:1} yields the same factor $c_K(h)$ as at $0$.
Since $\det\Gamma_x/\det\Gamma\to1$, we have uniformly for $0\le x\le\Lambda$
\[
 \frac{\pk*{X(t_x)>u b_u(t_x)}}{\pk*{X(0)>ub+a}}
 =(1+o(1))e^{-u^2(q_u(t_x)-q_u(0))/2}.
\]
The expansion in Appendix~\ref{sec:25} proves \eqref{eq:137}.

\noindent\textit{Conditional process.}
For \eqref{eq:138} take $0\le x\le\Lambda$, and for \eqref{eq:240}
take $x=0$ and $D=[0,M]$. We apply \Cref{lem:21} with
$T_u(s)=t_{x,s}$. By \eqref{eq:136} and
$u(b_u(t_{x,s})-b)=a+ct_{x,s}\to a$ uniformly on $D\cup\{0\}$,
\eqref{eq:weak-rate} holds with $g=a$.

For the constant threshold $ub$, the covariance calculation in
\Cref{lem:7} and \eqref{eq:114}, \eqref{eq:231} imply
$\chi_u\Rightarrow Z_0$. Indeed, for
$\alpha<\beta$ the drift in \eqref{eq:220} is independent of the
limit point of $u^{2/\beta}t_x$, and otherwise $t_x=0$.
The trend changes only the mean in \eqref{eq:115}, by
\[
 u(C_u(s)-\Id_m)(a_I+c_I t_x)-u\delta_u c_I s\longrightarrow-d_cs
\]
uniformly, since $C_u(s)=R_{II}(t_{x,s},t_x)\Gamma_x^{-1}
=\Id_m+O(u^{-2})$. Consequently $\chi_u\Rightarrow Z_c$ along
every admissible sequence. By \Cref{lem:21} we obtain
\[
 \frac{\pk*{\mathcal E_u(t_x+\delta_u D)}}{\pk*{X(t_x)>u b_u(t_x)}}
 \longrightarrow\cH(Z_c;D)
\]
uniformly in the indicated range of $x$. Combining this with
\eqref{eq:137} proves \eqref{eq:138} and \eqref{eq:240}.
\end{proof}

\begin{proof}[{Proof of \Cref{thm:4}}]
\noindent\textbf{A. Localisation.}
For fixed $\Lambda\ge2$ and all sufficiently large $u$ set
\[
 R_u(\Lambda)=\frac{\pk*{\mathcal E_u([0,\Lambda r_u])}}{\pk*{X(0)>ub+a}N_u}.
\]
By \Cref{lem:12} we have
\[
 0\le\frac{\pk*{\mathcal E_u([0,T])}}{\pk*{X(0)>ub+a}N_u}-R_u(\Lambda)
 \le Ce^{-\eta\Lambda^\vartheta}+o(1).
\]
If $\delta_u=r_u$, then $N_u=1$ and $R_u(\Lambda)\to\cH(Z_c;[0,\Lambda])$
by \eqref{eq:240}. This limit is at least one by retaining $0$.
It increases with $\Lambda$ and is bounded by the limit superior
of the full ratio, which is finite by the preceding bound at
$\Lambda=2$. Letting $\Lambda\to\infty$ yields the last line of
\eqref{eq:58} and $1\le\mathcal P_c<\infty$.

\medskip
\noindent\textbf{B. Probability on a block.}
Suppose now that $\delta_u=o(r_u)$. For an integer $B\ge1$ set
\[
 J_u=\lfloor\Lambda N_u/B\rfloor,\qquad
 D_j=B\delta_u(j+[0,1]),\qquad x_j=Bj/N_u,\qquad 0\le j<J_u.
\]
Since the remaining interval has length at most $B\delta_u$,
\eqref{eq:129} bounds its excursion probability by $CB\pk*{X(0)>ub+a}$. Uniformly in $j$,
\eqref{eq:138} yields
\[
 \frac{\pk*{\mathcal E_u(D_j)}}{\pk*{X(0)>ub+a}}
 =e^{-f_c(x_j)}\cH(Z_c;[0,B])+o(1).
\]

\medskip
\noindent\textbf{C. The single sum.}
Since $BJ_u/N_u\le\Lambda$ and $B/N_u\to0$, summing and passing
to the limit in the Riemann sum yields
\[
 \lim_{u\to\infty}
 \frac{\sum_{j=0}^{J_u-1}\pk*{\mathcal E_u(D_j)}}{\pk*{X(0)>ub+a}N_u}
 =\frac{\cH(Z_c;[0,B])}{B} I_\Lambda,\qquad
 I_\Lambda=\int_0^\Lambda e^{-f_c(x)} dx.
\]

\medskip
\noindent\textbf{D. The double sum.}
Each $D_j$ is the union of the $B$ intervals $Q_{u,i}$ with
$jB\le i<(j+1)B$. For each displacement $g\in\mathbb Z$,
\eqref{eq:239} bounds the number of pairs $i,i+g$ in distinct
full blocks by $J_uB\min(1,|g|/B)$. Using \eqref{eq:129}, we obtain
\[
 \frac{\sum_{0\le j<j'<J_u}
 \pk*{\mathcal E_u(D_j)\cap\mathcal E_u(D_{j'})}}{\pk*{X(0)>ub+a}N_u}
 \le\frac{C\Lambda}{B}\sum_{g\in\mathbb Z}|g|e^{-\eta|g|^\alpha}
 \le\frac{C_\Lambda}{B}.
\]
By Bonferroni's inequality and the bound on the remaining interval we obtain
\[
 \frac{\cH(Z_c;[0,B])}{B} I_\Lambda-\frac{C_\Lambda}{B}
 \le\liminf_{u\to\infty} R_u(\Lambda)
 \le\limsup_{u\to\infty} R_u(\Lambda)
 \le\frac{\cH(Z_c;[0,B])}{B} I_\Lambda.
\]
The upper bound is finite for $B=1$ and the gap between the
outer bounds is $C_\Lambda/B$. Hence $R_u(\Lambda)$ has a finite limit.
Since $I_\Lambda>0$, the same inequalities imply convergence of
$\cH(Z_c;[0,B])/B$ along the integers to this limit divided by
$I_\Lambda$. Monotonicity of the numerator between consecutive
integers proves existence of $\cH_{V,c}$ for real block lengths.

Under \eqref{eq:225}, $d_c\ne\bm0$ is possible only for
$\alpha=2$ and $\kappa=0$, in which case $w_I^\top d_c=0$.
Thus $w_I^\top Z_c=w_I^\top Z_0$, and the lattice argument
in \Cref{lem:11} yields $\cH(Z_c;[0,B])\ge c_1 B$ for $B\ge1$.
Hence $\cH_{V,c}>0$.

We have proved $R_u(\Lambda)\to\cH_{V,c}I_\Lambda$.
Letting $\Lambda\to\infty$ in step~\textbf{A} and using
$N_u=r_u u^{2/\alpha}$ yields
\[
 \frac{\pk*{\mathcal E_u([0,T])}}{\pk*{X(0)>ub+a}}
 \sim \cH_{V,c}r_u u^{2/\alpha}\int_0^\infty e^{-f_c(x)} dx.
\]
For $f_c(x)=a_0x^\beta$ the integral is
$a_0^{-1/\beta}\Gamma(1+1/\beta)$, and for $f_c(x)=-\kappa x$ with
$\kappa<0$ it is $1/(-\kappa)$. For $\beta=2$ the integrand is
$e^{-a_0x^2+\kappa x}$. Since $d_c=\bm0$ for $\alpha<2$, we have
$\cH_{V,c}=\cH_V$ in the first, second and fourth cases of
\eqref{eq:58}. This proves all remaining cases.
\end{proof}

\subsection{Proofs for the location and excess}
\label{app:location}

\begin{proof}[{Proof of \Cref{cor:face-location,cor:passage}}]
\noindent\textit{A change of level.}
For fixed $y\ge0$ set
$\mathcal E_u^y(D)=\{\exists t\in D:uY_u(t)>y\}$.
In \Cref{lem:21} replace $b_u$ by $b_u+y\theta/u^2$, with
$b_u\equiv b$ for \Cref{thm:face}. This adds
$y(C_u-{\Id_m})\theta_I=o(1)$ to \eqref{eq:115} and changes
$h_u$ by $O(u^{-1})$, uniformly on the rescaled block.
Thus the limit in \eqref{eq:210} is unchanged. At the reference
point, \eqref{eq:101} yields an extra factor
$e^{-y w_I^\top\theta_I}=e^{-\lambda y}$ in the asymptotics,
by taking the ratio of the two Gaussian densities.
Hence replacing $\mathcal E_u$ by $\mathcal E_u^y$ multiplies the
leading terms in \eqref{eq:132}, \eqref{eq:138} and \eqref{eq:240}
by $e^{-\lambda y}$, uniformly on the same compact sets.
The upper bounds at $y=0$ apply by inclusion.

\medskip
\noindent\textit{Summation over blocks.}
For \Cref{cor:face-location} with $l>0$ set $U_u=\pi_u(\widehat t_u)$,
and for \Cref{cor:passage}\textup{(i)} set $U_u=\tau_u/r_u$.
For a bounded continuous function $\psi$, weight the indicators
of $\mathcal E_u^y(D_{r,x})$ and $\mathcal E_u^y(D_j)$ in the two
single sums by $\psi(r,x)$ and $\psi(x_j)$, respectively.

On $\{M_u>0\}$ compare the weighted sum with
$\psi(U_u)\ind_{\{uM_u>y\}}$. If precisely one full block has an
excursion at the original level and there is none in the remainder,
the closure of the excursion set lies in that block. The error is
then bounded by the oscillation of $\psi$ on the projected block,
which tends uniformly to zero for fixed $B$ and cutoffs.
If $j\ge2$ full blocks have excursions, the error is at most
$(j+1)\|\psi\|_\infty\le3\binom j2\|\psi\|_\infty$.
In the remaining case there is an excursion outside the full blocks
and the error is at most $2\|\psi\|_\infty$.

By the double sums in step~\textbf{D}, the strip estimates,
\eqref{eq:178} and \Cref{lem:12}, the conditional mean absolute
error vanishes on taking successive upper limits in $u$, $B$ and
the localisation cutoffs, in this order.
The weighted Riemann sums therefore yield
\[
 \lim_{u\to\infty}
 \E*{\psi(U_u)\ind_{\{uM_u>y\}}\mid M_u>0}
 =e^{-\lambda y}\E*{\psi(U)},
\]
where $U$ has density \eqref{eq:face-location} in the first case
and density proportional to $e^{-f_c(x)}$ on $\R_+$ in the second.
These limits for all $\psi$ and $y\ge0$ determine the joint law.
For $l=0$ the projection is a singleton and the change of level in
\Cref{lem:7} together with \eqref{eq:178} suffices.

\medskip
\noindent\textit{A single block.}
In \Cref{cor:passage}\textup{(ii)} we have $\delta_u=r_u$.
For $0\le x\le \Lambda<\infty$ consider
$\mathcal E_u^0([0,xr_u])\cap\mathcal E_u^y([0,\Lambda r_u])$.
As in the proof of \eqref{eq:240}, we condition on
$X_I(0)=ub_I+a_I-v/u$. The limiting conditions on $I$ are
$S_x(Z_c,v)>0$ and $S_\Lambda(Z_c,v)>y$ for the same path and the
same $v$. Both events require $\zeta_K>h$ and hence the single
factor $c_K(h)$ cancels upon division by $\pk*{X(0)>ub+a}$.
For fixed $f$, translating $v$ by $t\theta_I$ decreases both suprema
by $t$. Thus both boundaries are null by Fubini's theorem and
the bound for the original block permits dominated convergence.
Using \eqref{eq:31} as in the proof of \eqref{eq:116}, we obtain
\[
 \lim_{u\to\infty}
 \frac{\pk*{\mathcal E_u^0([0,xr_u])\cap\mathcal E_u^y([0,\Lambda r_u])}}
      {\pk*{X(0)>ub+a}}
 =\mathcal P_c\mathbb Q\{S_x>0,S_\Lambda>y\}.
\]
At fixed $x$, $\{\tau_u\le xr_u\}$ and $\mathcal E_u^0([0,xr_u])$
can differ only if $Y_u(xr_u)=0$, a null event. The same argument
under $\mathbb Q$ uses $\mathbb Q\{S_x=0\}=0$.
Letting $\Lambda\to\infty$ and applying \Cref{lem:12} and \eqref{eq:58},
we obtain the asserted joint limit.

Substituting $v'=v+y\theta_I$ in \eqref{eq:excursion-law} yields
\[
 \mathbb Q\{S_x>0,S_\infty>y\}
 =e^{-\lambda y}\mathbb Q\{S_x>-y\}.
\]
Letting $x\to\infty$ yields $\mathbb Q\{S_\infty>y\}=e^{-\lambda y}$
and hence the first identity in \eqref{eq:passage-excess}.
For a related spectral representation of multivariate generalised
Pareto distributions see Theorem~7 of \cite{RSW2018}.
The remaining identities follow from \eqref{eq:221} and $Z_c(0)=\bm0$.

For fixed $x$ the same translation leaves the difference
$D_x=S_\infty-S_x$ unchanged. Thus for any Borel set $A$ we have
\[
 \mathbb Q\{D_x\in A,S_\infty>y\}
 =e^{-\lambda y}\mathbb Q\{D_x\in A\}.
\]
Consequently $D_x$ and $S_\infty$ are independent under $\mathbb Q$ and
\[
 \pk*{\tau\le x\mid E_\lambda>y}
 =\mathbb E_{\mathbb Q}\bigl[e^{-\lambda(D_x-y)_+}\bigr].
\]
For $y>0$ this exceeds its value at zero whenever
$\mathbb Q\{D_x>0\}>0$, equivalently $\pk*{\tau\le x}<1$.
Taking $x=0$ shows that independence requires
$\pk*{\tau=0}=1/\mathcal P_c=1$. The converse is immediate.
Finally, the orthant $v<\bm0$ contributes one to $\mathcal P_c$,
and any path with a positive coordinate at some time adds a set of
positive volume outside this orthant, as in case \textit{(iii)} for a corner.
\end{proof}
\section{Proofs for the expectation representations}\label{app:4}
\subsection{The path measure}

\begin{proof}[Proof of \Cref{prop:2}]
Set $\rho(t)=\sum_{j=1}^\nu |t_j|^{\alpha_j}$ and $v(t)=w^\top S(t)w$.
By homogeneity of $S$ and compactness of $\{t\in\R^\nu:\rho(t)=1\}$,
there are constants $C,c>0$ such that
\[
 \E*{\|\mathcal Y(t)-\mathcal Y(s)\|^2}
 =2\tr S(t-s)\le C\rho(t-s),\qquad v(t)\ge c\rho(t).
\]
Near zero, $\rho(t)\le\nu\|t\|^{\min_{1\le j\le\nu}\alpha_j}$. Gaussian moment
bounds and Kolmogorov's continuity theorem \cite{AW2009} therefore
imply that $\mathcal Y$ has a continuous version.

Write $W(t)=w^\top\mathcal Y(t)$. Since $\Var(W(h))=2v(h)$ and
$D^\top w=\bm0$, the random variable $e^{w^\top G(h)}=e^{W(h)-v(h)}$
has mean one. Under the probability measure with this density,
the Gaussian increment $G(t+h)-G(h)$ has mean
\[
 -(S(t+h)-S(h))w-Dt+(R(t+h,h)-R(h,h))w=-S(t)w-Dt.
\]
Its covariance at $t,s$ is unchanged by tilting and equals
\[
 R(t+h,s+h)-R(t+h,h)-R(h,s+h)+R(h,h)=R(t,s).
\]
By path continuity, for every nonnegative Borel functional $\Phi$ on
$\cC$ we obtain
\begin{equation}\label{eq:169}
 \E*{e^{w^\top G(h)}\Phi(\theta_h G-G(h))}=\E*{\Phi(G)}.
\end{equation}
Applying Tonelli's theorem in \eqref{eq:86}, substituting $y=x-G(h)$
and using \eqref{eq:169}, we obtain
\[
 \mu(\theta_h^{-1}A)
 =a_w\int_{\R^m}e^{w^\top y}
 \E*{e^{w^\top G(h)}\ind_A(\theta_h G-G(h)-y)} dy
 =\mu(A).
\]
In the integral for $\mu(A+y)$ the substitution $z=x+y$ yields
$\mu(A+y)=e^{-w^\top y}\mu(A)$. Shift invariance requires $D^\top w=\bm0$
since for arbitrary $D$ we have
$\mu(\theta_h^{-1}A_0)=\E*{e^{w^\top G(h)}}=e^{-w^\top Dh}$.

For $M_i=\sup_{t\in K_i}G_i(t)$, $1\le i\le m$, integration in \eqref{eq:86} yields
\[
 \mu\bigl\{f:\sup_{t\in K_i}f_i(t)>y_i,\quad 1\le i\le m\bigr\}
 =\E*{e^{\sum_{i=1}^m w_i(M_i-y_i)}}<\infty
\]
by H\"older's inequality and the exponential moment bound in
\Cref{fact:2}. Taking $K_i=\{0\}$ and $y_i=-n$ for $1\le i\le m$ and
letting $n\to\infty$ proves $\sigma$-finiteness.
Since $G(0)=\bm0$, restricting $\mu$ to $A_0$ amounts to integrating
over $x<\bm0$. There $a_w e^{w^\top x}$ is the density of $-E$,
which proves \eqref{eq:89}.

By \eqref{eq:84}, the fields $W(\lambda^{1/\alpha}t)$ and
$\sqrt\lambda W(t)$, $t\in\R^\nu$, have the same law.
Tonelli's theorem and \Cref{fact:2} therefore yield
\[
 \E*{\sum_{n=0}^\infty 2^{-n}
       \sup_{\substack{t\in\R^\nu\\2^n\le\rho(t)\le2^{n+1}}}|W(t)|}
 =\E*{\sup_{\substack{t\in\R^\nu\\1\le\rho(t)\le2}}|W(t)|}\sum_{n=0}^\infty 2^{-n/2}<\infty.
\]
It follows that $W(t)=o(\rho(t))$ almost surely as $\rho(t)\to\infty$
and hence for all sufficiently large $\rho(t)$ we have
\[
 w^\top G(t)=W(t)-v(t)\le -c\rho(t)/2.
\]
Consequently $0<\cS(G)<\infty$ and, simultaneously for all $x\in\R^m$,
$\cD(G-x)\subseteq\{t:w^\top G(t)>w^\top x\}$ is bounded.
Taking $x=-E$ yields $J(U)<\infty$, while $U(0)=E>\bm0$ and
continuity imply $J(U)>0$.
\end{proof}

\subsection{A common averaging argument}

\begin{proof}[Proof of \Cref{thm:8}]
For every nonnegative Borel functional $\Phi$ vanishing on paths
with $\cD(f)=\varnothing$ we have
\begin{equation}\label{eq:170}
 \int_{\cC}\Phi(f)\mu(df)
 =\E*{\frac{1}{J(U)}\int_{\R^\nu}\Phi(\theta_h U) dh}.
\end{equation}
Indeed, by \Cref{prop:2}, for $\mu$-almost every $f$ with
$\cD(f)\ne\varnothing$ this set is open and bounded. Thus
$0<J(f)<\infty$ and
\[
 1=\frac{1}{J(f)}\int_{\R^\nu}\ind_{A_0}(\theta_h f) dh .
\]
Insert this identity on the left of \eqref{eq:170}. By Tonelli's
theorem and shift invariance of $\mu$ and $J$, the integral equals
\[
 \int_{A_0}\frac{1}{J(f)}\int_{\R^\nu}\Phi(\theta_{-h}f) dh \mu(df).
\]
Now apply \eqref{eq:89} and replace $h$ by $-h$. Joint measurability
follows from continuity of the shift.

\medskip
\noindent\textit{Averaging over translations.}
By \eqref{eq:92} and \eqref{eq:170} we have
\[
 H_{\Gamma,L}(T)=\E*{\frac{N_T(U)}{J(U)}},\qquad
 N_T(f)=\int_{\R^\nu}\ind_{A_{Q_T}}(\theta_h f) dh .
\]
By \eqref{eq:90} and \eqref{eq:91}, $N_T(f)=0$ off $A_\infty$.
For $f\in A_\infty$ with $\cD(f)$ bounded, choose $n$ so large that
$f\in A_{[-n,n]^\nu}$ and $\cD(f)\subseteq[-n,n]^\nu$.
Then $\theta_h f\in A_{Q_T}$ whenever $h+Q_T$ contains $[-n,n]^\nu$,
and by \eqref{eq:92} only if $h+Q_T$ meets that cube. Hence we obtain
\[
 (T-2n)_+^\nu\le N_T(f)\le(T+2n)^\nu .
\]
It follows that $N_T(U)/T^\nu\to\ind_{\{U\in A_\infty\}}$ almost surely.

Set $B=\{f:\cD(f)\cap Q_1\ne\varnothing\}$ and
$b(f)=\int_{\R^\nu}\ind_B(\theta_h f) dh$. Covering $Q_T$ by
$\lceil T\rceil^\nu$ translates of $Q_1$ and using \eqref{eq:92},
we obtain for $T\ge1$
\[
 \frac{N_T(U)}{T^\nu J(U)}\le 2^\nu\frac{b(U)}{J(U)},\qquad
 \E*{\frac{b(U)}{J(U)}}=\mu(B)<\infty
\]
by \eqref{eq:170} and \Cref{prop:2}. Dominated convergence proves
the first representation in \eqref{eq:95}. The positivity criterion
follows since $0<J(U)<\infty$ almost surely.

\medskip
\noindent\textit{Conditional expectation.}
Set $r(f)=\mathcal R_{\Gamma,L}(f)/\cS(f)$, with $r(f)=0$ if
$\cS(f)=\infty$. This defines a Borel function on $\cC$ with values
in $[0,\infty]$. By shift invariance of $A_\infty$ and a change of
variable in \eqref{eq:93}, both $\mathcal R_{\Gamma,L}$ and $\cS$
are shift-invariant and both are multiplied by $e^{w^\top y}$ when
$f$ is replaced by $f+y$. In particular,
$r(\theta_h U)=r(G-x)=\xi$ for all $h\in\R^\nu$ and $x\in\R^m$.

For $f\in\cC$ set
\[
 \Phi(f)=\ind_{A_\infty}(f)\frac{e^{w^\top f(0)}}{\cS(f)}.
\]
Since $G(0)=\bm0$, we have almost surely
\[
 a_w\int_{\R^m}e^{w^\top x}\Phi(G-x) dx=\xi,\qquad
 \int_{\R^\nu}\Phi(\theta_h U) dh=\ind_{A_\infty}(U).
\]
Thus \eqref{eq:86} and \eqref{eq:170} yield
$\E*{\xi}=\E*{\eta}<\infty$. Applying the same identities to
$f\mapsto g(r(f))\Phi(f)$ for any bounded nonnegative Borel
function $g$ on $[0,\infty]$, we obtain
\[
 \E*{\xi g(\xi)}=\E*{\eta g(\xi)},
\]
which proves $\E*{\eta\mid\xi}=\xi$ for the original pair.

\medskip
\noindent\textit{Moments and variances.}
Since $U(0)>\bm0$, every $h\in-Q_1$ contributes to $b(U)$ and
hence $b(U)\ge1$. With $B$ as above set
\[
 F(G)=\exp\left(\sum_{i=1}^m w_i\sup_{t\in Q_1}G_i(t)\right).
\]
For the same $g$, applying \eqref{eq:170} to
$f\mapsto\ind_B(f)g(r(f))$ yields
\[
 \E*{\xi g(\xi)}
 \le \E*{\frac{b(U)}{J(U)}g(\xi)}
 =\int_B g(r(f))\mu(df)
 \le \E*{F(G)g(\xi)} .
\]
Indeed, $G-x\in B$ implies $x_i<\sup_{t\in Q_1}G_i(t)$ for
$1\le i\le m$, and the last bound follows by integration in
\eqref{eq:86}. Thus $\xi\le\E*{F(G)\mid\xi}$ almost surely.
For $p\ge1$, conditional Jensen's inequality, H\"older's inequality
and \Cref{fact:2} imply
\[
 \E*{\xi^p}\le\E*{F(G)^p}<\infty.
\]
This proves \eqref{eq:constants-DY-moments}, since integrability of
$\xi$ suffices for $0<p<1$.

It remains to prove strictness when $\Var(\eta)<\infty$. In this
case the conditional identity yields
\[
 \Var(\eta)-\Var(\xi)=\E*{(\eta-\xi)^2}.
\]
For every integer $n\ge1$, continuity of $G$ and the independent
exponential shifts imply that almost surely
\[
 \pk*{\eta\le(2n)^{-\nu}\mid G}
 \ge\pk*{[-n,n]^\nu\subseteq\cD(U)\mid G}>0 .
\]
If $\eta=\xi$ almost surely, then $\xi$, being $G$-measurable,
would satisfy $\xi\le(2n)^{-\nu}$ almost surely for every $n$.
This would imply $\cH_{\Gamma,L}=\E*{\xi}=0$.
\end{proof}

\subsection{The Brownian sojourn time}\label{app:constants-moments}

Take $m=\nu=1$, $w=1$, $D=0$ and $S(t)=|t|$.
Then $U(t)=\sqrt2 B(t)-|t|+E$, where the two halves of
the two-sided standard Brownian motion $B$ are independent
and $E$ is standard exponential.
Given $E=x$, $J(U)$ is the sum of two independent copies
of the positive occupation time of $x+\sqrt2 B(t)-t$,
$t\ge0$. For $\lambda>0$ define
\[
 f_\lambda(x)=\E*{\exp\left(-\lambda\int_0^\infty
        \ind_{\{x+\sqrt2 B(t)-t>0\}}dt\right)}.
\]
For $x\ge0$, the strong Markov property at the first hitting time
of zero, together with the occupation-time transform in
Lemmas~1 and~2 of \cite{Imhof1986Occupation}, yields
\[
 f_\lambda(x)=\frac{e^{-rx}}{1+r},\qquad
 r=\frac{\sqrt{1+4\lambda}-1}{2}.
\]
Integrating over $E$, we obtain
\[
 \E*{e^{-\lambda J(U)}}
 =\int_0^\infty e^{-x} f_\lambda(x)^2dx
 =\frac{1}{(1+r)^2(1+2r)}
 \sim\frac{1}{2\lambda^{3/2}},\qquad\lambda\to\infty.
\]
For $p>0$ Tonelli's theorem yields
\[
 \E*{J(U)^{-p}}
 =\frac{1}{\Gamma(p)}\int_0^\infty
       \lambda^{p-1}\E*{e^{-\lambda J(U)}}d\lambda.
\]
Thus $\E*{J(U)^{-p}}<\infty$ if and only if $p<3/2$.
For $0<p<3/2$, the change of variable $\lambda=r(r+1)$
yields
\[
 \E*{J(U)^{-p}}
 =\frac{1}{\Gamma(p)}\int_0^\infty
            r^{p-1}(1+r)^{p-3}dr
 =\frac{\Gamma(3-2p)}{\Gamma(3-p)}.
\]
In particular, $\E*{J(U)^{-1}}=1$, as expected from $\cH_1=1$.
For $p=2$ the integral diverges and hence $J(U)^{-1}$ has infinite variance.
For the distribution of $J(U)$ in the Brownian case, see also \cite{Berman1992,DHM2024Berman}.
\section{Proof of Theorem~\ref{thm:PS-zero}}\label{app:PS-zero}

Throughout this appendix $0<\alpha<1$. We first compare a stationary
Gaussian process on dyadic grids with a Gaussian vector indexed by
the leaves of a binary tree. This yields \eqref{eq:bound-small-fbm}
and the asymptotics of $\cH_\alpha(T_2)$ at $T_2=(2/\alpha)^{1/\alpha}$.
For the lower bound on the whole line, we compare $\cH_\alpha(LT_c)$
with $L\cH_\alpha(T_2)$ for $c>2$ and let $L\to\infty$.

\subsection{A Gaussian comparison on finite trees}

We use a finite version of the tree comparison in Sections~2 and~3
of the unrefereed note \cite{SmallFBM}. We shall need an exponential
moment of the maximum and a lower bound for its mean.

Fix an integer $p\ge2$ and $0<r<1$, and set $\sigma=\sqrt{(1-r^2)/2}$.
Starting with $Y_0\sim N(0,1/2)$, we form the Gaussian vector $Y_n$
by concatenating the $p$ blocks
\[
 \sigma N_i\bm1+rY_{n-1}^{(i)},\qquad 0\le i<p,
\]
where the $N_i$ are standard normal, the $Y_{n-1}^{(i)}$ are copies
of $Y_{n-1}$ and all these variables and vectors are independent.
Index the coordinates by the successive choices of blocks.
Each coordinate has variance $1/2$. If two indices first differ
at step $k+1$, the first $k$ shifts cancel and the remaining
coordinates are independent, each multiplied by $r^k$. Thus the
variance of the difference is $r^{2k}$.

Write $L_n$ for the largest coordinate of $Y_n$. Choosing the block
with the largest $N_i$ yields
\[
 \E*{L_n}\ge\sigma\E*{\max_{0\le i<p}N_i}+r\E*{L_{n-1}}.
\]
Iterating this inequality and letting $n\to\infty$, we obtain
\begin{equation}\label{PS-tree-mean}
 \liminf_{n\to\infty}\E*{L_n}
 \ge\frac{\sigma}{1-r}\E*{\max_{0\le i<p}N_i}.
\end{equation}

For $p=2$ and $t>0$ set $K_n(t)=e^{-t^2/4}\E*{e^{tL_n}}$.
For $n\ge1$, $e^{tL_n}$ is the maximum of two independent copies of
$Z=e^{t(\sigma N+rL_{n-1})}$, where $N$ is standard normal and
independent of $L_{n-1}$. Since the distribution function $F$ of
$Z$ is continuous, $F(Z)$ is uniform on $[0,1]$. Applying H\"older's
inequality with exponents $1/r$ and $1/(1-r)$, we obtain
\begin{align*}
 K_n(t)&=2e^{-t^2/4}\E*{ZF(Z)}\\
 &\le 2e^{-t^2/4}\bigl(\E*{Z^{1/r}}\bigr)^r
       \bigl(\E*{F(Z)^{1/(1-r)}}\bigr)^{1-r}\\
 &=2\left(\frac{1-r}{2-r}\right)^{1-r}
       e^{(1-r)t^2/(4r)}K_{n-1}(t)^r.
\end{align*}
Since $K_0(t)=1$, iteration yields
\begin{equation}\label{PS-tree-exp}
 K_n(t)\le
 \left(\frac{1-r}{2-r}
 \exp\left(\frac{\ln 2}{1-r}+\frac{t^2}{4r}\right)\right)^{1-r^n}.
\end{equation}

For $M_\alpha=\E*{\sup_{0\le t\le1}B_{\alpha/2}(t)}$ we need only
\begin{equation}\label{PS-smallH}
 \liminf_{\alpha\downarrow0}\sqrt\alpha M_\alpha\ge2.
\end{equation}
Indeed, take $p\ge2$, $r=(2p)^{-\alpha/2}$ and associate each
index $(i_1,\ldots,i_n)$ with the point $\sum_{j=1}^n2i_j(2p)^{-j}$.
If two indices first differ at step $k+1$, the distance is at least
$(2p)^{-k-1}$, since we retain every other subinterval.
The increment variance of $B_{\alpha/2}$ is thus at least $r^{2k+2}$.
The Sudakov--Fernique inequality (Theorem~2.2.3 of \cite{AT2007})
applied to $rY_n$ and $B_{\alpha/2}$ on this grid implies
$M_\alpha\ge r\E*{L_n}$. Letting first $n\to\infty$ and then
$\alpha\downarrow0$, we obtain from \eqref{PS-tree-mean}
\[
 \liminf_{\alpha\downarrow0}\sqrt\alpha M_\alpha
 \ge\sqrt{\frac{2}{\ln(2p)}}\E*{\max_{0\le i<p}N_i}
 \longrightarrow2,\qquad p\to\infty,
\]
by the usual asymptotics for the maximum of independent standard
normal variables.

\subsection{A stationary representation and two estimates}

\paragraph{A change of measure.}
For a centred continuous Gaussian process $G$, set
$W(t)=G(t)-\Var(G(t))/2$ and let $d\mathbb P_s=e^{W(s)}d\mathbb P$.
By Lemma~6.1 and Example~6.2 of \cite{Hashorva2018PS}, under
$\mathbb P_s$ the process $W(s+t)-W(s)$ has the same law as
\begin{equation}\label{PS-tilt}
 G(s+t)-G(s)-\tfrac12\Var\big(G(s+t)-G(s)\big)
\end{equation}
under $\mathbb P$. In particular, for a compact interval $I$ and $s\in I$ we have
\[
 \E*{\sup_{t\in I}e^{W(t)}}=\E*{\sup_{t\in I}e^{G(t)-G(s)-\tfrac12\Var(G(t)-G(s))}}.
\]
The expectation on the left depends only on the variogram
$\Var(G(t)-G(v))$, $t,v\in I$, since this determines the covariance
of the increments from $s$. See also Theorem~10 and
Proposition~11 of \cite{KSD2009PS}.
For the infimum in \eqref{eq:5} see also (3) of \cite{DHN}.

\paragraph{A stationary representation.}
Let \(X_\alpha\) be a centred stationary Gaussian process with continuous sample paths and covariance
\[
 \E*{X_\alpha(x)X_\alpha(y)}=(1-|x-y|^\alpha)_+,\qquad x,y\in\R .
\]
This covariance is positive definite by Theorem~1 of \cite{Polya1949PS}, since $(1-|x|^\alpha)_+$ is continuous, even, convex on $[0,\infty)$, equals one at zero and vanishes for $|x|\ge1$.

For \(T>0\) and \(x,y\in[0,1]\) we have
\[
 \Var\big(T^{\alpha/2}(X_\alpha(x)-X_\alpha(y))\big)
 =2T^\alpha |x-y|^\alpha
 =\Var\big(\sqrt2(B_{\alpha/2}(Tx)-B_{\alpha/2}(Ty))\big).
\]
Since the variograms coincide on $[0,1]$ and $\Var X_\alpha(x)=1$, we obtain
\begin{align}\label{PS-stationary}
 \cH_\alpha(T)
 &=\E*{\sup_{0\le x\le1}e^{T^{\alpha/2}X_\alpha(x)-T^\alpha/2}}\notag\\
 &=e^{-T^\alpha/2}\E*{e^{T^{\alpha/2}\sup_{0\le x\le1}X_\alpha(x)}}.
\end{align}

For \(c\ge2\) set
\[
 T_c=\left(\frac{c}{\alpha}\right)^{1/\alpha}.
\]
The following two estimates reduce the proof of \Cref{thm:PS-zero}
to the study of \(\cH_\alpha\) at the single horizon \(T_2\).

\begin{lemma}\label{PS-finite}
We have
\begin{equation}\label{PS-finegoal}
 \lim_{\alpha\downarrow0}\alpha\ln \cH_\alpha(T_2)=3.
\end{equation}
\end{lemma}

\begin{lemma}\label{PS-infinite}
For each \(c>2\) there is a constant \(q_c>0\) such that for all
sufficiently small \(\alpha>0\) we have
\begin{equation}\label{PS-sandwich}
 q_c\frac{\cH_\alpha(T_2)}{T_c}\le\cH_\alpha\le\frac{\cH_\alpha(T_2)}{T_2}.
\end{equation}
\end{lemma}

\subsection{Proof of Lemma~\ref{PS-finite}}
\pushQED{\qed}
\noindent\textit{Upper bound.}
Take $p=2$, $r=2^{-\alpha/2}$ and associate each index
$(i_1,\ldots,i_n)$ with the point $\sum_{j=1}^n i_j2^{-j}$ of
the dyadic grid. Points whose indices first differ at step $k+1$
are at most $2^{-k}$ apart. On this grid $X_\alpha/\sqrt2$ and
$Y_n$ have common marginal variance $1/2$, and the increment
variance of the former is at most $2^{-k\alpha}=r^{2k}$.
By Slepian's inequality its maximum is stochastically dominated
by $L_n$. The grids are increasing with dense union in $[0,1]$.
Taking $t=\sqrt2 T^{\alpha/2}$, we have $e^{-t^2/4}=e^{-T^\alpha/2}$.
By \eqref{PS-stationary} and monotone convergence,
$\cH_\alpha(T)\le\liminf_{n\to\infty}K_n(t)$. Hence \eqref{PS-tree-exp}
yields
\begin{equation}\label{PS-expbound}
 \cH_\alpha(T)
 \le\frac{1-r}{2-r}
 \exp\left(\frac{\ln2}{1-r}+\frac{T^\alpha}{2r}\right).
\end{equation}
Taking $x=\alpha\ln2/2$ and $r=e^{-x}$, we obtain
\[
 \cH_\alpha(T_2)\le\frac{1-r}{2-r}
 \exp\left(\frac{1}{\alpha}\left(\frac{2x}{1-r}+e^x\right)\right).
\]
For $0<x<1/2$, the bounds $1+x+x^2/2\le e^x\le1+x+x^2$ imply
\[
 \frac{2x}{1-r}=2x+\frac{2x}{e^x-1}
 \le 2x+\frac{2}{1+x/2}\le 2+x+x^2/2.
\]
Also $(1-r)/(2-r)\le x/(1+x)$ and
$3x^2/(2\alpha)=3x\ln2/4\le 2x/3\le\ln(1+x)$. It follows that
\[
 \cH_\alpha(T_2)
 \le \frac{x}{1+x}e^{3/\alpha+2x/\alpha+3x^2/(2\alpha)}
 \le (\alpha\ln 2)e^{3/\alpha}.
\]
Division by $T_2$ and subadditivity prove \eqref{eq:bound-small-fbm}.

\medskip
\noindent\textit{Lower bound.}
By the variogram calculation preceding \eqref{PS-stationary},
$X_\alpha-X_\alpha(0)$ has the law of $\sqrt2 B_{\alpha/2}$ on
$[0,1]$. Thus $\E*{\sup_{0\le t\le1}X_\alpha(t)}=\sqrt2 M_\alpha$.
Applying Jensen's inequality to \eqref{PS-stationary} and using
the upper bound just proved yields
\[
 2\sqrt\alpha M_\alpha-1
 \le\alpha\ln\cH_\alpha(T_2)
 \le 3+\alpha\ln(\alpha\ln2).
\]
By \eqref{PS-smallH} this proves \eqref{PS-finegoal} and also
$\lim_{\alpha\downarrow0}\sqrt\alpha M_\alpha=2$.\popQED

\subsection{Proof of Lemma~\ref{PS-infinite}}
\pushQED{\qed}
Fix $c>2$. Independently of $X_\alpha$, let $Y$ be a continuous
centred Gaussian process with stationary increments, \(Y(0)=0\), and
\begin{equation}\label{PS-logvar}
 \Var(Y(x))=2c\int_{-\infty}^0\min(1,e^s|x|) ds
 =\begin{cases}2c|x|,& |x|\le1,\\ 2c(1+\ln|x|),&|x|\ge1.\end{cases}
\end{equation}
Indeed, for a standard two-sided Brownian motion $B$ the Slepian
process $S(x)=B(x+1)-B(x)$ has covariance $(1-|x-y|)_+$.
Integrating the covariances
of $S(e^s x)-S(0)$ against $c ds$ on $(-\infty,0]$ defines the
covariance of $Y$. Continuity follows from the local increment bound
in \eqref{PS-logvar}.

\paragraph{Comparison of increment variances.}
Take $\alpha$ so small that $(c-2)/\alpha\ge c$. For all $d\ge0$ we have
\begin{equation}\label{PS-compare}
 T_c^\alpha d^\alpha
 \ge T_2^\alpha\min(d^\alpha,1)+\tfrac12\Var Y(d).
\end{equation}
For $d\le1$ this follows from $(c-2)d^\alpha/\alpha\ge cd$.
For $d\ge1$ use $d^\alpha\ge1+\alpha\ln d$ to obtain
\[
 T_c^\alpha d^\alpha-T_2^\alpha
 \ge (c-2)/\alpha+c\ln d\ge c(1+\ln d).
\]

Set $V(x)=Y(x)-\Var Y(x)/2$. By independence, the right-hand side
of \eqref{PS-compare} at $d=|x-y|$ is half the increment variance
of $T_2^{\alpha/2}X_\alpha+Y$ at $x,y$. Hence for $L>1$,
\Cref{prop:PS-comparison} yields
\begin{equation}\label{PS-product}
 \cH_\alpha(LT_c)
 \ge \E*{\sup_{0\le x\le L}
 e^{T_2^{\alpha/2}X_\alpha(x)-T_2^\alpha/2+V(x)}}.
\end{equation}

\paragraph{Localisation on the integers.}
We show that for some integer $A\ge2$ we have
\begin{equation}\label{PS-local}
 \pk*{V(j)<0\text{ for all }j\in\mathbb Z\text{ with }|j|\ge A}>0.
\end{equation}
For an integer $R\ge2$ let $I_R=[R,2R)\cap\mathbb Z$.
By \eqref{PS-logvar}, $\Var(Y(j)-Y(k))\le2c(1+\ln R)$ for
$j,k\in I_R$. Comparing with $R$ independent centred normal
variables of variance $c(1+\ln R)$, we obtain by the
Sudakov--Fernique inequality
\[
 \E*{\max_{j\in I_R}Y(j)}
 \le\sqrt{2c(1+\ln R)\ln R}\le\sqrt{2c}\ln R+C.
\]
For $j\in I_R$ we have $c\ln R\le\Var Y(j)/2\le c(1+\ln(2R))$.
Since $c>\sqrt{2c}$, the Borell--TIS inequality yields for some
$\eta>0$ and all large $R$
\[
 \pk*{\max_{j\in I_R}V(j)\ge0}
 \le\exp\left(-\frac{((c-\sqrt{2c})\ln R-C)^2}
                       {4c(1+\ln(2R))}\right)
 \le R^{-\eta}.
\]
Taking $R=2^n$ and using reflection symmetry, we see that the
probability of $V(j)\ge0$ for some integer $|j|\ge2^m$ is at most
$2\sum_{n=m}^\infty 2^{-\eta n}$ for all large $m$. This proves
\eqref{PS-local} with $A=2^m$ for sufficiently large $m$.

\paragraph{A lower bound proportional to the interval length.}
For $u\in A\mathbb Z\cap[0,L-1]$ let $\mathcal E(u)$ be the event
that $V$ attains its unique maximum on $A\mathbb Z$ at $u$.
These events are pairwise disjoint and $\pk*{\mathcal E(0)}>0$
by \eqref{PS-local}, since $V(0)=0$.

By independence, stationarity of $X_\alpha$ and \eqref{PS-stationary}
we obtain
\[
 \E*{\sup_{u\le x\le u+1}
 e^{T_2^{\alpha/2}X_\alpha(x)-T_2^\alpha/2+V(x)}\,\middle|\,Y}
 \ge e^{\inf_{0\le v\le1}V(u+v)}\cH_\alpha(T_2).
\]
Under the measure with density $e^{V(u)}$, the process
$V(u+v)-V(u)$ has the law of $V(v)$ by \eqref{PS-tilt}. Hence we have
\[
 \E*{\ind_{\mathcal E(u)}e^{\inf_{0\le v\le1}V(u+v)}}
 =\E*{\ind_{\mathcal E(0)}e^{\inf_{0\le v\le1}V(v)}}
 =:Aq_c>0
\]
by continuity of $V$. Here $q_c$ is independent of $\alpha$. Applying the conditional bound on the disjoint events
$\mathcal E(kA)$ for $k=0,\ldots,\lfloor(L-1)/A\rfloor$ in
\eqref{PS-product} yields
\[
 \cH_\alpha(LT_c)
 \ge \left(\left\lfloor\frac{L-1}{A}\right\rfloor+1\right)
 Aq_c\cH_\alpha(T_2)
 \ge (L-1)q_c\cH_\alpha(T_2).
\]
Dividing by $LT_c$ and letting $L\to\infty$ yields the lower bound
in \eqref{PS-sandwich}. The upper bound follows from subadditivity.\popQED

\subsection{Proof of Theorem~\ref{thm:PS-zero}}
\pushQED{\qed}
Raising \eqref{PS-sandwich} to the power \(\alpha\) and using
\(T_c^\alpha=c/\alpha\), we obtain
\[
 \frac{q_c^\alpha}{c}\cH_\alpha(T_2)^\alpha
 \le \frac{\cH_\alpha^\alpha}{\alpha}
 \le \frac12\cH_\alpha(T_2)^\alpha .
\]
For each fixed $c>2$, $\lim_{\alpha\downarrow0} q_c^\alpha=1$.
Hence \eqref{PS-finegoal} yields
\[
 \frac{e^3}{c}
 \le\liminf_{\alpha\downarrow0}\frac{\cH_\alpha^\alpha}{\alpha}
 \le\limsup_{\alpha\downarrow0}\frac{\cH_\alpha^\alpha}{\alpha}
 \le\frac{e^3}{2}.
\]
Letting $c\downarrow2$ and using
$\lim_{\alpha\downarrow0}\alpha\Gamma(1/\alpha)^\alpha=e^{-1}$
by Stirling's formula, we obtain \eqref{eq:PS-zero}.\popQED
\section{Proof of Theorem~\ref{thm:PS-first}}\label{app:PS-brownian}
\pushQED{\qed}
We first show that for $T\ge1$ and $1/2\le\alpha\le3/2$ we have
\begin{equation}\label{eq:PS-lip}
 \left|\cH_\alpha(T)-\cH_1(T)-T(\cH_\alpha-\cH_1)\right|
 \le C|\alpha-1|.
\end{equation}
The factor $|\alpha-1|$ is essential since we shall divide by
$T|\alpha-1|$. For each fixed $T$, the derivative $\cH'_1(T)$
exists by Theorem~3.2 of \cite{BDR2022PS}. Thus \eqref{eq:PS-lip} implies
\[
 \limsup_{\alpha\to1}
 \left|\frac{\cH_\alpha-\cH_1}{\alpha-1}
             -\frac{\cH'_1(T)}{T}\right|\le\frac CT .
\]
It therefore suffices to prove \eqref{eq:PS-lip} and to show that
$\lim_{T\to\infty}\cH'_1(T)/T=-\gamma_{\rm E}$.

\subsection{Interchange of the limits}
For $0<\ell\le1$ and $0\le y\le\infty$ set
\[
 D_\alpha(y,\ell)=
 \left(\sup_{-\ell\le t\le0}e^{W_\alpha(t)}
             -\sup_{0\le t\le y}e^{W_\alpha(t)}\right)_+ .
\]
For $y<\infty$, stationarity of the increments of $B_{\alpha/2}$
and \eqref{PS-tilt} yield
\[
 \cH_\alpha(y+\ell)-\cH_\alpha(y)=\E*{D_\alpha(y,\ell)} .
\]
As $y\to\infty$ the random variable $D_\alpha(y,\ell)$ decreases to $D_\alpha(\infty,\ell)$
and is bounded by the integrable random variable
$\sup_{-1\le t\le0}e^{W_\alpha(t)}$. Dominated convergence
and Ces\`aro averaging therefore yield
\[
 \E*{D_\alpha(\infty,\ell)}
 =\lim_{n\to\infty}\frac1n\sum_{k=0}^{n-1}\E*{D_\alpha(k\ell,\ell)}
 =\lim_{n\to\infty}\frac{\cH_\alpha(n\ell)-1}{n}
 =\ell\cH_\alpha .
\]
Consequently, we obtain
\begin{equation}\label{eq:PS-increment}
 \cH_\alpha(y+\ell)-\cH_\alpha(y)-\ell\cH_\alpha
 =\E*{D_\alpha(y,\ell)-D_\alpha(\infty,\ell)} .
\end{equation}

\paragraph{Localisation of the maxima.}
For $\beta\in[1/2,3/2]$ we construct $B_{\beta/2}$ from the same
two-sided Brownian motion using the normalised Mandelbrot--van Ness
field in Section~4 of \cite{BDR2022PS}. On $[-1,\infty)$ we may take
the increment of that field from $1$ to $1+t$. Translation of the
driving white noise preserves the joint law of the increments for
all $\beta$.

Let $R$ be the larger of the two leftmost maximisers of $W_\alpha$
and $W_1$ on $[0,\infty)$. Applying Proposition~5.1(ii) of \cite{BDR2022PS}
with drift coefficient $1/\sqrt2$ and lower Hurst index $1/4$, we obtain
\begin{equation}\label{eq:PS-R}
 \pk*{R>x}\le C e^{-c\sqrt x},\qquad x\ge0,
\end{equation}
uniformly in $\alpha\in[1/2,3/2]$.
For $\beta=\alpha,1$ and every $0\le y\le\infty$ we have
\[
 \sup_{0\le t\le y}W_\beta(t)=\sup_{0\le t\le y\wedge R}W_\beta(t).
\]
In particular, $D_\beta(y,\ell)=D_\beta(\infty,\ell)$ on $\{R\le y\}$.

\paragraph{Dependence on $\alpha$.}
By Propositions~4.1--4.3 and Remark~4.6 of \cite{BDR2022PS},
$B_H(t)$ and its Hurst derivative $\dot B_H(t)$ are jointly continuous
in $H$ and $t$. In particular we have
\[
 \partial_\beta W_\beta(t)
 =\tfrac1{\sqrt2}\dot B_{\beta/2}(t)-|t|^\beta\ln|t|,
 \qquad \partial_\beta W_\beta(0)=0 .
\]
Set
\[
 M=\sup_{\substack{1/2\le\beta\le3/2\\-1\le t\le0}}e^{W_\beta(t)},\qquad
 V_n=\sup_{\substack{1/2\le\beta\le3/2\\-1\le t\le n+1}}|\partial_\beta W_\beta(t)|,
 \qquad n=0,1,\ldots .
\]
By Fernique's theorem $\E*{M^4}<\infty$. Moreover,
$\E*{V_n^4}\le C(n+2)^8$. Indeed, the increments of $\dot B_{\beta/2}$
are stationary jointly in $\beta$, as follows by taking difference
quotients. Hence the triangle inequality in $L^4$ yields
\[
 \left\|\sup_{\substack{1/2\le\beta\le3/2\\-1\le t\le n+1}}|\dot B_{\beta/2}(t)|\right\|_4
 \le (n+2)\left\|\sup_{\substack{1/2\le\beta\le3/2\\0\le t\le1}}
                  |\dot B_{\beta/2}(t)|\right\|_4 .
\]
The last norm is finite by Fernique's theorem,
and $|t|^\beta|\ln|t||\le C(n+2)^2$ for $0<|t|\le n+1$.

Using $(e^x-e^z)_+=e^x-e^{\min(x,z)}$ in the definition of
$D_\beta$, we see that both exponentials are bounded by $M$.
On $\{R<n+1\}$ both suprema can be taken over subsets of $[-1,n+1]$.
By the mean value theorem, for every $0\le y\le\infty$ we have
on this event
\[
 |D_\alpha(y,\ell)-D_1(y,\ell)|\le 2M V_n|\alpha-1|.
\]
Subtract \eqref{eq:PS-increment} at $1$ from the same identity at
$\alpha$ and sum over the unit intervals in $[0,T]$ and the final
shorter interval, if any. On $\{n\le R<n+1\}$ only intervals
with left endpoint $y<R$ contribute, at most $n+1$ in all.
Since $\cH_\alpha(0)=\cH_1(0)=1$, H\"older's inequality yields
\begin{align*}
 &\left|\cH_\alpha(T)-\cH_1(T)-T(\cH_\alpha-\cH_1)\right|\\
 &\quad\le4|\alpha-1|\sum_{n=0}^\infty
       (n+1)\|M\|_4\|V_n\|_4\pk*{R\ge n}^{1/2}
 \le C|\alpha-1|
\end{align*}
by \eqref{eq:PS-R}. This proves \eqref{eq:PS-lip}.

\subsection{Evaluation of the limit of the derivatives}
Let $p(t,y;T)$ be the joint density of the time and the value of the
maximum of $B_{1/2}(s)-s/\sqrt2$ over $[0,T]$.
Integrating the joint density of the maximum, its location and the
endpoint value in \cite{Shepp1979} over the endpoint value, we obtain
for $0<t<T$ and $y>0$ (see also Formula~2.1.13.4 of \cite{BorodinSalminen2002})
\[
 p(t,y;T)=\sqrt2\frac yt\varphi_t(y+t/\sqrt2)K(T-t),
 \qquad K(s)=\Phi(\sqrt{s/2})+\frac{e^{-s/4}}{\sqrt{\pi s}},
\]
where $\varphi_t$ is the $N(0,t)$ density, $\varphi=\varphi_1$, and $\Phi$
is the standard normal distribution function. Completing the square yields
\[
 e^{\sqrt2 y}p(t,y;T)=\sqrt2\frac yt\varphi_t(y-t/\sqrt2)K(T-t).
\]
After changing from differentiation with respect to the Hurst index to
differentiation with respect to $\alpha$, we obtain from (3.2) of \cite{BDR2022PS}
\begin{equation}\label{eq:PS-B-conv}
 \cH'_1(T)=\int_0^T K(T-t)A(t) dt,
\end{equation}
where we set
\begin{equation}\label{eq:PS-B-At}
 A(t)=\int_0^\infty \frac yt\varphi_t(y-t/\sqrt2)
 \bigl((y-t/\sqrt2)\ln t+y-I(t,y)\bigr) dy .
\end{equation}

For $I(t,y)$, Proposition~2.1 of \cite{BDR2022PS} yields
\[
 I(t,y)=\frac{2t}{y}\int_0^\infty
 \frac{G(qy/\sqrt t)}{q(1+q^2)^2} dq,\qquad
 G(z)=\int_0^\infty x^2\bigl(\varphi(x-z)-\varphi(x+z)\bigr) dx .
\]

\paragraph{The Bessel bridge integral.}
Let \(Z\) be standard normal. We first show that for \(t,y>0\) we have
\begin{equation}\label{eq:PS-B-bridge}
 I(t,y)=y+\frac ty\E*{\ln\left(1+\frac{y^2}{tZ^2}\right)}.
\end{equation}
For \(z>0\), shifting the variable in each Gaussian integral yields
\[
 G(z)=1+z^2-2\int_z^\infty (x-z)^2\varphi(x) dx .
\]
Using \(\varphi'(x)=-x\varphi(x)\) and integrating by parts, we find
\begin{align*}
 G(z)&=(1+z^2)(2\Phi(z)-1)+2z\varphi(z),\\
 \E*{\min\left(1,\frac{z^2}{Z^2}\right)}
 &=2\Phi(z)-1+2z^2\int_z^\infty\frac{\varphi(x)}{x^2} dx\\
 &=2\Phi(z)-1+2z\varphi(z)-2z^2(1-\Phi(z))=G(z)-z^2 .
\end{align*}
Substituting \(r=q^2\) and using Tonelli's theorem, we obtain
\[
 I(t,y)=\frac ty\int_0^\infty
 \frac{r y^2/t+\E*{\min(1,r y^2/(tZ^2))}}{r(1+r)^2} dr .
\]
The first term yields \(y\). For \(b>0\) the remaining integral is
\begin{align*}
 \int_0^\infty\frac{\min(1,br)}{r(1+r)^2} dr
 &=b\int_0^{1/b}\frac{dr}{(1+r)^2}
  +\int_{1/b}^\infty\frac{dr}{r(1+r)^2}\\
 &=\frac{b}{1+b}+\left[\ln\frac{r}{1+r}+\frac{1}{1+r}\right]_{1/b}^\infty
 =\ln(1+b).
\end{align*}
Taking \(b=y^2/(tZ^2)\) proves \eqref{eq:PS-B-bridge}.

\paragraph{Cancellation of the logarithms.}
Since \(\varphi_t'(y-t/\sqrt2)=-(y-t/\sqrt2)\varphi_t(y-t/\sqrt2)/t\), we have
\[
 \int_0^\infty \frac yt(y-t/\sqrt2)\varphi_t(y-t/\sqrt2) dy
 =-\int_0^\infty y\varphi_t'(y-t/\sqrt2) dy=\Phi(\sqrt{t/2}).
\]
Let \(X\) be standard normal, independent of \(Z\), and set
\(Y_t=t/\sqrt2+\sqrt t X\). Substituting \eqref{eq:PS-B-bridge} in \eqref{eq:PS-B-At}
and using \(\pk*{Y_t>0}=\Phi(\sqrt{t/2})\), we obtain
\begin{align}
 A(t)&=\Phi(\sqrt{t/2})\ln t-
 \E*{\ind_{\{Y_t>0\}}\ln\left(1+\frac{Y_t^2}{tZ^2}\right)}
 \notag\\
 &=\E*{\ind_{\{Y_t>0\}}
 \left(\ln Z^2-\ln\left((1/\sqrt2+X/\sqrt t)^2+Z^2/t\right)\right)}.
 \label{eq:PS-B-cancel}
\end{align}

For completeness, the integral in \eqref{eq:PS-B-At} with the absolute
value taken inside is bounded by $C_T(1+|\ln t|)$ for $0<t\le T$.
Indeed, after \eqref{eq:PS-B-bridge} the first term is bounded in
absolute mean by $\E*{(|X|+\sqrt{T/2})|X|}|\ln t|$, and the
logarithm in the first line of \eqref{eq:PS-B-cancel} is at most
$\ln(1+(|X|+\sqrt{T/2})^2)+\ln^- Z^2$.

\paragraph{The limit of \(A(t)\).}
Set $L_t=(1/\sqrt2+X/\sqrt t)^2+Z^2/t$. For $t>0$ we have almost surely
\[
 \frac{Z^2}{2(X^2+Z^2)}\le L_t\le 1+\frac{2X^2+Z^2}{t}.
\]
For the lower bound we apply Cauchy--Schwarz to
$Z/\sqrt2=Z(1/\sqrt2+X/\sqrt t)-XZ/\sqrt t$. Hence we have
\[
 |\ln L_t|\le\ln\bigl(2(1+X^2+Z^2)\bigr)+\ln^- Z^2+\ln^- t .
\]
Since $\E*{|\ln Z^2|}<\infty$, this yields $|A(t)|\le C+\ln^- t$
for $t>0$ and an integrable bound in \eqref{eq:PS-B-cancel} for $t\ge1$.
Since $\lim_{t\to\infty}Y_t/t=1/\sqrt2$ and $\lim_{t\to\infty}L_t=1/2$ almost surely, dominated
convergence yields
\[
 \lim_{t\to\infty} A(t)=\E*{\ln Z^2}+\ln2=-\gamma_{\rm E} .
\]
To see the last equality, we use
\[
 \E*{|Z|^{2u}}=\frac{2^u\Gamma(u+1/2)}{\sqrt\pi},\qquad u>-1/2.
\]
Differentiation at zero is justified by finiteness of the moments on
both sides of zero. Writing \(\psi=\Gamma'/\Gamma\), we obtain
\[
 \E*{\ln Z^2}=\ln 2+\psi(1/2)
 =\psi(1)-\ln 2=-\gamma_{\rm E}-\ln 2.
\]
The second equality follows from the duplication formula for \(\Gamma\).
The term $-\ln2$ thus cancels with $\ln2$.

\paragraph{Averaging over the time of the maximum.}
We have $\lim_{s\to\infty}K(s)=1$ and $0<K(s)\le1+1/\sqrt{\pi s}$.
In \eqref{eq:PS-B-conv} we set \(t=Tu\). For \(T\ge1\) and \(0<u<1\) we have
\[
 |K(T(1-u))A(Tu)|\le C(1+(1-u)^{-1/2})(1+|\ln u|).
\]
The right-hand side is integrable on \((0,1)\). Dominated convergence therefore yields
\[
 \lim_{T\to\infty}\frac{\cH'_1(T)}T
 =\lim_{T\to\infty}\int_0^1 K(T(1-u))A(Tu) du
 =-\gamma_{\rm E} .
\]
Together with \eqref{eq:PS-lip} this proves \Cref{thm:PS-first}.\popQED
\section*{Acknowledgements}
K. D\k{e}bicki and T. Rolski were partially supported by the National
Science Centre, Poland, Grant No.\ 2024/55/B/ST1/01062 (2025--2028).

\section*{Declaration on the use of artificial intelligence}
This survey is based primarily on the authors' drafts and recent
developments in the literature. The authors made extensive use of
OpenAI Astra~6.3 in writing and revising the manuscript, simplifying
proofs and refining the assumptions of several results. In particular,
Astra~6.3 contributed substantially to the derivations concerning the
classical Pickands constant. The authors used Fable~5.2 for independent
checks of the main derivations in recent versions of the manuscript.
The authors take full responsibility for the content of the survey.


\end{document}